\documentclass[letterpaper,11pt,reqno]{amsart} 
\usepackage[portrait,margin=1in]{geometry}
\usepackage{tikz}
\usetikzlibrary{arrows.meta,calc,positioning,decorations.pathreplacing}
\usetikzlibrary{decorations.pathmorphing}
\usepackage{graphicx}
\usepackage{booktabs,tabularx}
\usepackage{systeme}
\usepackage{mathrsfs,xfrac} 
\usepackage[colorlinks=true,linkcolor=blue,citecolor=blue,urlcolor=blue]{hyperref} 
\usepackage{amsmath,amssymb,amsthm,amsfonts,amsbsy,latexsym,dsfont,color} 
\usepackage[foot]{amsaddr}
\usepackage{enumitem}

\usepackage[utf8]{inputenc}
\usepackage[english]{babel}
\usepackage{comment}

\usepackage[textsize=tiny]{todonotes}
\usepackage{regexpatch}
\makeatletter
\xpatchcmd{\@todo}{\setkeys{todonotes}{#1}}{\setkeys{todonotes}{inline,#1}}{}{}
\makeatother

\newenvironment{enumeratei}{\begin{enumerate}[label=\textup{(\roman*)},leftmargin=2em,itemsep=1ex]}{\end{enumerate}}

\newtheorem{thm}{Theorem}[section]

\newtheorem{lem}[thm]{Lemma}

\newtheorem{cor}[thm]{Corollary}
\newtheorem{prop}[thm]{Proposition}

\theoremstyle{definition}

\newtheorem{rem}[thm]{Remark}

\renewcommand{\le}{\leqslant} 
\renewcommand{\ge}{\geqslant}

\newcommand{\ra}{\rangle}
\newcommand{\la}{\langle}

\newcommand{\ind}{\mathds{1}}
\newcommand{\eps}{\varepsilon}

\newcommand{\norm}[1]{\left\Vert#1\right\Vert}
\newcommand{\abs}[1]{\left\vert#1\right\vert}

\let\ga=\alpha  \let\gc=\gamma \let\gd=\delta 
    \let\gk=\kappa \let\gl=\lambda        \let\go=\omega   \let\gs=\sigma  \let\gth=\vartheta
  \let\gz=\zeta
 \let\gD=\Delta  \let\gL=\Lambda

\newcommand{\cA}{\mathcal{A}}\newcommand{\cB}{\mathcal{B}}\newcommand{\cC}{\mathcal{C}}
\newcommand{\cE}{\mathcal{E}}\newcommand{\cF}{\mathcal{F}}
\newcommand{\cG}{\mathcal{G}}\newcommand{\cH}{\mathcal{H}}
\newcommand{\cJ}{\mathcal{J}}

\newcommand{\cP}{\mathcal{P}}
\newcommand{\cS}{\mathcal{S}}\newcommand{\cU}{\mathcal{U}}
\newcommand{\cV}{\mathcal{V}}
  
\newcommand{\vB}{\mathbf{B}}
\newcommand{\vD}{\mathbf{D}}

\newcommand{\mvzero}{\boldsymbol{0}}

\newcommand{\mve}{\boldsymbol{e}}

\newcommand{\mvm}{\boldsymbol{m}}

\newcommand{\mvq}{\boldsymbol{q}}
\newcommand{\mvu}{\boldsymbol{u}}\newcommand{\mvv}{\boldsymbol{v}}
\newcommand{\mvw}{\boldsymbol{w}}\newcommand{\mvx}{\boldsymbol{x}}\newcommand{\mvy}{\boldsymbol{y}}
\newcommand{\mvz}{\boldsymbol{z}}

\newcommand{\mvpi}{\boldsymbol{\pi}}

\newcommand{\fC}{\mathfrak{C}}

\newcommand{\fI}{\mathfrak{I}}

\newcommand{\fa}{\mathfrak{a}}
\newcommand{\fb}{\mathfrak{b}}

\newcommand{\fp}{\mathfrak{p}}
\newcommand{\fq}{\mathfrak{q}}

\newcommand{\dN}{\mathds{N}}

\newcommand{\dQ}{\mathds{Q}}\newcommand{\dR}{\mathds{R}}

\newcommand{\dZ}{\mathds{Z}} 

\newcommand{\sE}{\mathscr{E}}

\DeclareMathOperator{\E}{\mathds{E}}
\DeclareMathOperator{\pr}{\mathds{P}}

\newcommand{\cost}{\mathrm{cost}}

\newcommand{\Bad}{\mathsf{Bad}}

\definecolor{ILRcolIH}{RGB}{253,219,199}
\definecolor{ILRcolIE}{RGB}{209,229,240}
\definecolor{ILRcolIVH}{RGB}{244,165,130}
\definecolor{ILRcolIVE}{RGB}{146,197,222}
\definecolor{ILRcolVH}{RGB}{214,96,77}
\definecolor{ILRcolVE}{RGB}{67,147,195}
\definecolor{ILRcolII}{RGB}{232,205,145}
\definecolor{ILRcolIII}{RGB}{186,213,186}
\definecolor{ILRphaseI}{RGB}{231,238,245}
\definecolor{ILRphaseII}{RGB}{210,224,238}
\definecolor{ILRphaseIII}{RGB}{184,207,227}
\definecolor{ILRphaseIV}{RGB}{145,182,213}
\definecolor{ILRphaseV}{RGB}{98,148,194}

\definecolor{ILRbdHub}{RGB}{178,24,43}
\definecolor{ILRbdEdge}{RGB}{33,102,172}
\tikzset{
	ILRbdnum/.style={circle,draw=black,fill=white,line width=0.5pt,inner sep=0.6pt,
		minimum size=10pt,font=\scriptsize,text=black},
	ILRbddiamond/.style={rectangle,rotate=45,draw=none,fill=black,inner sep=0pt,minimum size=5pt},
	ILRbddot/.style={circle,draw=none,fill=black,inner sep=0pt,minimum size=5.4pt},
	ILRbdcirc/.style={circle,draw=black,fill=white,line width=0.7pt,inner sep=0pt,minimum size=5pt}
}
\DeclareRobustCommand{\bdmark}[1]{\tikz[baseline=(ILRbdn.base)]\node[ILRbdnum] (ILRbdn) {#1};}
\DeclareRobustCommand{\ILRbdDiamond}{\tikz[baseline=-0.6ex]\node[ILRbddiamond] {};}
\DeclareRobustCommand{\ILRbdDot}{\tikz[baseline=-0.6ex]\node[ILRbddot] {};}
\DeclareRobustCommand{\ILRbdCirc}{\tikz[baseline=-0.6ex]\node[ILRbdcirc] {};}

\newcommand{\ILRFPPBoundaryDiagram}{%
\begin{tikzpicture}[
    x=2.5cm,
    y=1.2cm,
    >=Latex,
    line join=round,
    line cap=round,
    font=\scriptsize,
    baseline=(current bounding box.center)
]
\def\Xmax{3.45}
\def\Ymax{4.00}
\def\xOne{0.25}
\def\xTwo{0.50}
\def\xThree{0.6666667}

\fill[ILRcolIH]   (0,0) rectangle (1,\Ymax);
\fill[ILRcolIE]   (1,0) rectangle (\Xmax,1);
\fill[ILRcolIII]  (1,1) rectangle (\Xmax,2);
\fill[ILRcolIVE]  (1,2) rectangle (\Xmax,3);
\fill[ILRcolVE]   (1,3) rectangle (\Xmax,\Ymax);

\fill[ILRcolII]
  (2,1)
  -- plot[domain=2:\xTwo, samples=240, variable=\t] (\t,{2/\t})
  -- (\xOne,\Ymax)
  -- plot[domain=\xOne:1, samples=220, variable=\t] (\t,{1/\t})
  -- (2,1) -- cycle;

\fill[ILRcolIVH]
  (1,2)
  -- plot[domain=1:\xTwo, samples=220, variable=\t] (\t,{2/\t})
  -- (\xThree,\Ymax)
  -- plot[domain=\xThree:1, samples=220, variable=\t] (\t,{1+2/\t})
  -- cycle;

\fill[ILRcolVH]
  (\xThree,\Ymax) -- (1,\Ymax)
  -- plot[domain=1:\xThree, samples=220, variable=\t] (\t,{1+2/\t})
  -- cycle;

\begin{scope}
\clip (0,0) rectangle (\Xmax,\Ymax);
\draw[line width=0.75pt] (1,0) -- (1,1);
\draw[line width=0.75pt] (1,2) -- (1,\Ymax);
\draw[line width=0.75pt] (1,3) -- (\Xmax,3);
\draw[line width=0.75pt] plot[domain=\xThree:1, samples=220, variable=\t] (\t,{1+2/\t});
\draw[white,line width=0.95pt,line cap=butt,dash pattern=on 2.4pt off 2.4pt,dash phase=2.4pt]
  (1,3) -- (\Xmax,3);
\draw[white,line width=0.95pt,line cap=butt,dash pattern=on 2.4pt off 2.4pt,dash phase=2.4pt]
  plot[domain=1:\xThree, samples=120, variable=\t] (\t,{1+2/\t});
\draw[ILRbdHub,line width=1.7pt] plot[domain=\xOne:1, samples=220, variable=\t] (\t,{1/\t});
\draw[ILRbdHub,line width=1.7pt] plot[domain=\xTwo:2, samples=240, variable=\t] (\t,{2/\t});
\draw[ILRbdEdge,line width=1.7pt] (1,1) -- (\Xmax,1);
\draw[ILRbdEdge,line width=1.7pt] (1,2) -- (\Xmax,2);
\end{scope}

\draw[line width=0.95pt,-{Latex[length=2.8mm]}] (0,0) -- (\Xmax+0.08,0);
\draw[line width=0.95pt,-{Latex[length=2.8mm]}] (0,0) -- (0,\Ymax+0.05);
\draw[line width=0.95pt] (0,\Ymax) -- (\Xmax,\Ymax) -- (\Xmax,0);

\foreach \yy/\lab in {1/$\dfrac{d}{\theta}$,2/$\dfrac{2d}{\theta}$,3/$1+\dfrac{2d}{\theta}$}{
  \draw[line width=0.55pt] (-0.03,\yy) -- (0.03,\yy);
  \node[left=7pt] at (0,\yy) {\lab};
}
\foreach \xx/\lab in {1/$\theta$,2/$2\theta$,3/$3\theta$}{
  \draw[line width=0.55pt] (\xx,0.03) -- (\xx,-0.03);
  \node[below=2pt] at (\xx,0) {\lab};
}
\node[below left=1pt] at (0,0) {$0$};

\node[font=\normalsize] at (3.43,-0.24) {$\gamma$};
\node[font=\normalsize] at (-0.14,3.88) {$\alpha$};

\node[font=\small] at (0.55,0.62) {$\mathrm{I}_{\mathrm{H}}$};
\node[font=\small] at (0.72,1.98) {$\mathrm{II}$};
\node[font=\small] at (0.86,2.88) {$\mathrm{IV}_{\mathrm{H}}$};
\node[font=\small] at (0.86,3.72) {$\mathrm{V}_{\mathrm{H}}$};
\node[font=\small] at (2.43,0.48) {$\mathrm{I}_{\mathrm{E}}$};
\node[font=\small] at (2.38,1.48) {$\mathrm{III}$};
\node[font=\small] at (2.43,2.48) {$\mathrm{IV}_{\mathrm{E}}$};
\node[font=\small] at (2.43,3.50) {$\mathrm{V}_{\mathrm{E}}$};

\node[ILRbddiamond] at (1,1) {};
\node[ILRbddot] at (1,2) {};
\node[ILRbdcirc] at (2,1) {};

\node[ILRbdnum] at (0.4,2.5) {1};
\node[ILRbdnum] at (1.5,1) {2};
\node[ILRbdnum] at (2.9,1) {3};
\node[ILRbdnum] at (1.25,1.6) {4};
\node[ILRbdnum] at (1.75,2) {5};
\node[ILRbdnum] at (1.75,3) {6};
\end{tikzpicture}%
}

\begin{document}
\title[ILRFPP]{
	Phase transitions for inhomogeneous long-range first-passage percolation in a random vertex environment}
\author[Chatterjee]{Shirshendu Chatterjee$^\dagger$}
\author[Dey]{Partha S.~Dey$^\star$}
\author[Kim]{Daecheol Kim$^\ddagger$}

\address{$^\dagger$Department of Mathematics, The City College of New York, New York, New York 10031}
\address{$^{\star,\ddagger}$Department of Mathematics, University of Illinois Urbana-Champaign, Urbana, Illinois 61801}
\email{$^\dagger$shirshendu@ccny.cuny.edu, $^\star$psdey@illinois.edu, $^\ddagger$dk43@illinois.edu}
\date{}
\subjclass[2020]{Primary: 60K35; Secondary: 60K37, 82B43, 05C80.}
\keywords{First-passage percolation, long-range percolation, scale-free percolation, phase transition, multiscale analysis, shape theorem.}

\begin{abstract}
	We study the inhomogeneous long-range first-passage percolation model on the complete graph over $\dZ^d$ with edge costs $\norm{\mvx-\mvy}^\ga\go_{\mvx,\mvy}/(V_{\mvx}V_{\mvy})$. The independent vertex weights have upper-tail exponent $\gc$, and the independent edge noises have lower-tail exponent $\theta$ at zero. We prove lower bounds matching the passage time upper bounds from~\cite{CDK26upper} throughout the open polylogarithmic and sublinear polynomial regimes. In the linear regime, we show that a deterministic time constant exists without any positive moment assumption on the edge noise or inverse moment assumption on the vertex weights. The shape theorem holds in probability if and only if $\pr(V\le u)=o(u^d)$ as $u\downarrow0$, and almost surely if and only if $\E(V^{-d})<\infty$. We also derive incident-edge criteria at the escape boundaries, logarithmic passage times at the pure-power hub-critical boundary, and passage times of order $\exp(\Theta_{\pr}(\sqrt{\log n}))$ at the edge-critical boundary under additional assumptions. As a consequence, we obtain the sharp polylogarithmic chemical-distance exponent for lattice scale-free percolation with finite-variance degrees, together with finite-box diameter lower bounds.
\end{abstract}

\maketitle
\setcounter{tocdepth}1\tableofcontents

\section{Introduction}\label{sec:intro}

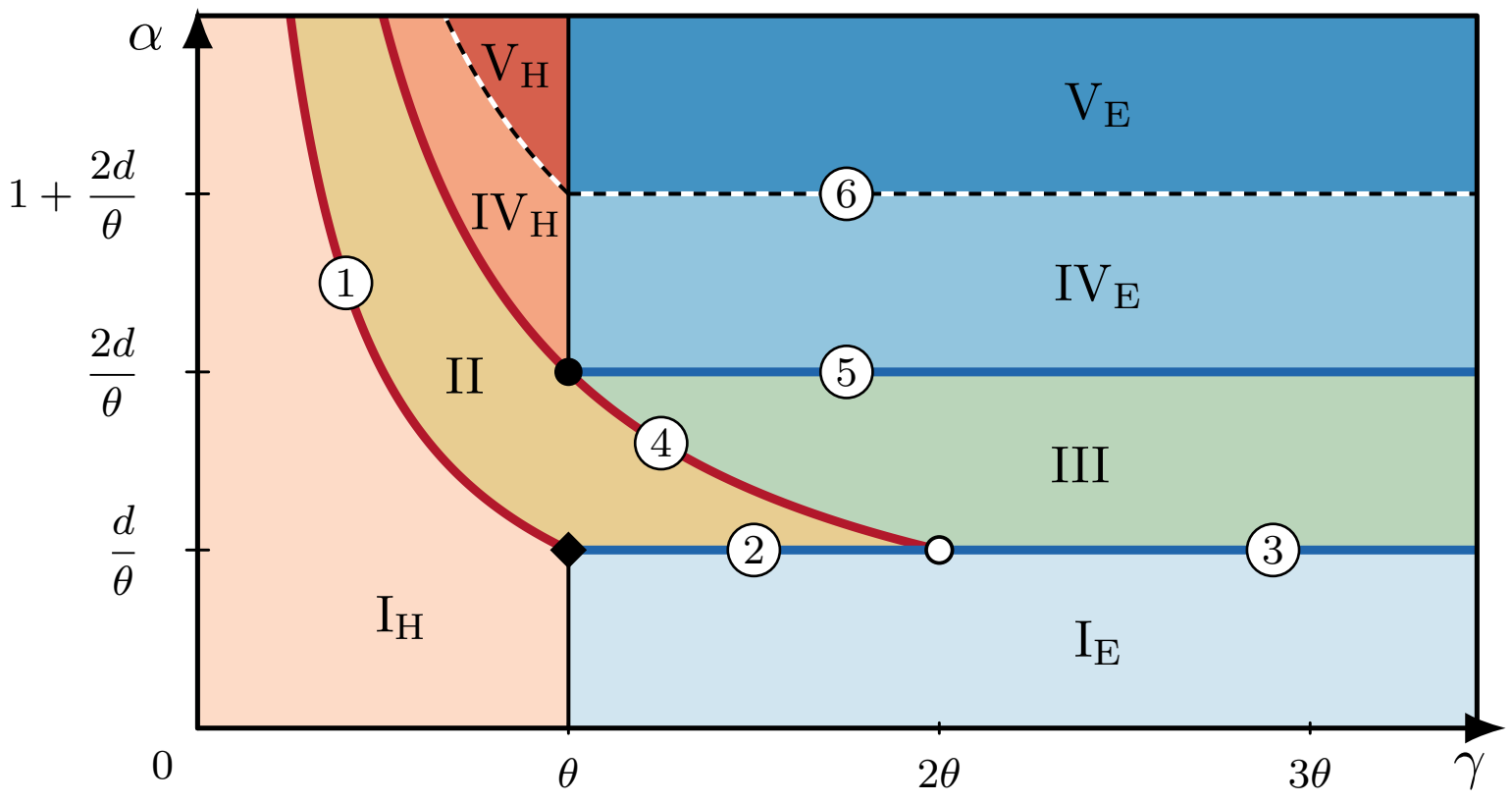
\begin{figure}[!hbtp]
	\centering
	\ILRFPPBoundaryDiagram\hfill
	\begin{minipage}[c]{0.36\linewidth}
		\footnotesize\renewcommand{\arraystretch}{1.12}%
		\begin{tabular}{@{}c@{\hspace{4pt}}>{\raggedright\arraybackslash}p{\dimexpr\linewidth-15pt\relax}@{}}
			\bdmark{1} & $\ga\gc=d$:\newline
				$T_n=0$ or $\Theta_{\pr}(1)$, as $\fb_{\mathrm H}=\infty$ or $<\infty$\\
			\bdmark{2} & $\ga\theta=d$, $\theta<\gc<2\theta$:\newline
				$T_n=0$ or $\Theta_{\pr}(1)$, as $\fb_{\mathrm E}=\infty$ or $<\infty$\\
			\bdmark{3} & $\ga\theta=d$, $\E(V^{2\theta+\eta})<\infty$:\newline
				$T_n=(\log n)^{1+o_{\pr}(1)}$ if $\fb_{\mathrm E}<\infty$\\
			\bdmark{4} & $\ga\gc=2d$, $\gc<2\theta$:\newline
				$T_n=\Theta_{\pr}(\log n)$ for pure power laws\\
			\bdmark{5} & $\ga\theta=2d$, $\gc>\theta$:\newline
				$T_n=\exp\big(\Theta_{\pr}(\sqrt{\log n})\big)$\\
			\bdmark{6} & $\ga=1+2d/(\gc\wedge\theta)$: not treated\\[3pt]
			\ILRbdDiamond & $\gc=\theta$, $\ga=d/\theta$: Corollary~\ref{cor:bd-escape-tie}\\
			\ILRbdDot & $\gc=\theta$, $\ga=2d/\theta$: as \bdmark{4}\\
			\ILRbdCirc & $\gc=2\theta$, $\ga=d/\theta$: not treated
		\end{tabular}
	\end{minipage}
	\caption{Schematic phase diagram in the $(\gc,\ga)$-plane for fixed $d,\theta$. The hub boundaries $\ga\gc\in\{d,2d\}$ (\bdmark{1}, \bdmark{4}) are drawn in red and the edge boundaries $\ga\theta\in\{d,2d\}$ (\bdmark{2}, \bdmark{3}, \bdmark{5}) in blue; the dashed boundary \bdmark{6} between the sublinear and linear regimes is not treated. The integrals $\fb_{\mathrm H}$ and $\fb_{\mathrm E}$ are defined in~\eqref{eq:bd-IH} and~\eqref{eq:bd-IE}, and the hypotheses of each estimate are listed in Table~\ref{tab:boundary-summary}. In Theorem~\ref{thm:boundary-main}, boundaries \bdmark{1} and \bdmark{2} fall under part~(i), and \bdmark{3}, \bdmark{4}, \bdmark{5} under parts~(ii)--(iv).}
	\label{fig:bd-map}
\end{figure}

Long-range first-passage percolation describes spatial growth on a lattice when long jumps are available at a distance-dependent cost~\cite{ChatterjeeDey2013LRFPP}. We consider the inhomogeneous model introduced in~\cite{CDK26upper}, in which random vertex weights rescale all incident edge costs and independent edge noises affect individual connections. A large vertex weight reduces both the cost of entering a vertex and the cost of leaving it, whereas an unusually small noise benefits only one edge.
The competition between these mechanisms and the spatial penalty produces the eight-region phase diagram shown in Figure~\ref{fig:bd-map}. 

The companion paper~\cite{CDK26upper} constructs fast paths and establishes passage time upper bounds throughout this diagram, together with matching results in the instantaneous and tight phases. Here, we prove lower bounds for the unrestricted passage metric for the remaining regimes. Such bounds must control every possible path, including excursions through exceptional vertices far from the endpoints. The main difficulty is that a large vertex weight simultaneously reduces several edge costs, so incident edges remain dependent after the vertex environment is averaged out. Our estimates account for this dependence and yield the matching passage time exponents in the open polylogarithmic and sublinear polynomial regions specified below. For the motivation and numerical results, we refer to~\cite{CDK26upper}.

In the linear regime, the rescaled passage time in each fixed direction converges in probability to a deterministic norm. This conclusion requires neither a positive moment of $\go$ nor an inverse moment of $V$. Small vertex weights may, however, delay entry into individual vertices. Theorem~\ref{thm:shape} gives necessary and sufficient conditions for the inner and outer shape inclusions in probability and almost surely. We also obtain estimates on several phase boundaries. Theorem~\ref{thm:combined-main} summarizes the results in the open regimes.

\subsection{Model}\label{ssec:model}
Fix an integer $d\ge1$. Let $\sE:=\{\la\mvx\mvy\ra:\mvx,\mvy\in\dZ^d,\ \mvx\ne\mvy\}$ be the set of unordered pairs of distinct vertices. The vertex weights $(V_{\mvx})_{\mvx\in\dZ^d}$ are i.i.d.~copies of $V$, and the edge noises $(\go_e)_{e\in\sE}$ are i.i.d.~copies of $\go$, independently of the vertex weights. We assume that
$\pr(0<V<\infty)=\pr(0<\go<\infty)=1$.
Throughout the paper, we use the $\ell_\infty$ norm $\norm{\mvx}:=\max_{1\le i\le d}|x_i|$. By the equivalence of the $\ell_1$ and $\ell_\infty$ norms in finite dimensions, the passage time bounds in the companion paper~\cite{CDK26upper} apply here up to constant factors. 

For $\ga>0$, define the edge weights
\begin{align}\label{eq:def-W}
	W_{\mvx,\mvy}:=\norm{\mvx-\mvy}^\ga\cdot 
	\frac{\go_{\mvx,\mvy}}{V_{\mvx}V_{\mvy}},
	\quad \mvx\ne\mvy.
\end{align}
In this article, for all geometric estimates we use the $\ell_\infty$ norm. A path $\mvpi=\la\mvx_0\mvx_1\cdots\mvx_N\ra$ is a finite self-avoiding vertex sequence with length $\abs{\mvpi}=N$. The cost of a path is $W_{\mvpi}:=\sum_{i=1}^NW_{\mvx_{i-1},\mvx_i}$, with the empty sum equal to zero. We also write $W(\mvpi)$ for this sum. Let $\cP_{\mvu,\mvv}$ be the set of such paths from $\mvu$ to $\mvv$. We define the first-passage time between two vertices $\mvu,\mvv$, the growth ball at time $t$ from $\mvu$, and the growth ball from the origin, respectively, by
\begin{align}\label{eq:def-T}
	T(\mvu,\mvv)
	:=\inf_{\mvpi\in\cP_{\mvu,\mvv}}W_{\mvpi},
	\quad
	\vB_t(\mvu):=\{\mvv:T(\mvu,\mvv)\le t\},
	\text{ and } \vB_t:=\vB_t(\mvzero).
\end{align}

For a finite set $\gL\subset\dZ^d$, the restricted passage time $T_\gL(\mvu,\mvv)$ uses only paths contained in $\gL$. Note that, for endpoints in $\gL$, its infimum is a minimum over finitely many paths.
We write $B_\infty(\mvu,r):=(\mvu+[-r,r]^d)\cap\dZ^d$.
We also write
\begin{align*}
	\vD_t & :=\sup\{\norm{\mvx-\mvy}:\mvx,\mvy\in\vB_t\},
	\quad
	\overline{\vB}_t:=\bigcup_{\mvx\in\vB_t} (\mvx+[-1/2,1/2]^d)
\end{align*}
for the diameter and the solid version of the growth ball $\vB_t$ at time $t$.
For a fixed $\mvx\in\dR^d\setminus\{\mvzero\}$, let
$T_n:=T(\mvzero,\lceil n\mvx\rceil)$, with the ceiling taken coordinatewise. We use $X_n=O_{\pr}(a_n)$ to mean that $(X_n/a_n)$ is tight, and $X_n=\Theta_{\pr}(a_n)$ to mean that both $(X_n/a_n)$ and $(a_n/X_n)$ are tight. We use $X_n=a_n^{\beta+o_{\pr}(1)}$ for convergence of $\log X_n/\log a_n$ to $\beta$ in probability, with $a_n\to\infty$. The letters $c,C$ denote positive finite constants that may change from line to line.

\subsection{Main results}\label{ssec:main-results}
The phase diagram is organized by the hub and edge scales $q_{\mathrm H}:=d/\gc$ and $q_{\mathrm E}:=d/\theta$. We write $q:=q_{\mathrm H}\vee q_{\mathrm E}$. For $d<p<2d$, define
\begin{align}\label{eq:Delta-p}
	\gD(p):={\log2}/{\log(2d/p)}.
\end{align}

The first theorem combines the upper bounds of~\cite{CDK26upper} with the lower bounds and the time-constant norm proved here. The precise parameter restrictions are part of its statement; estimates on phase boundaries are given separately in Section~\ref{sec:boundary}.

\begin{thm}[Main Result I -- Phase Transitions]\label{thm:combined-main}
	Assume the logarithmic tail assumptions
	\begin{align}\label{eq:log-tail-assumptions}
		\lim_{v\to\infty}\frac{\log\pr(V>v)}{\log v}=-\gc,
		\quad
		\lim_{u\downarrow0}\frac{\log\pr(\go\le u)}{\log u}=\theta,
		\quad \gc,\theta>0,
	\end{align}
	together with the moment condition
	\begin{align}\label{eq:upper-moment-assumption}
		\E(\go^\zeta)<\infty\text{ for some }\zeta>0.
	\end{align}
	Fix $\mvx\in\dR^d\setminus\{\mvzero\}$ and let $T_n:=T(\mvzero,\lceil n\mvx\rceil)$.
	\begin{enumeratei}
		\item If $\ga<q$, then $T_n=0$ almost surely.
		\item If $q<\ga<(2q_{\mathrm H})\vee q_{\mathrm E}$, then $T_n=\Theta_{\pr}(1)$.
		\item If $(2q_{\mathrm H})\vee q_{\mathrm E}<\ga<2q_{\mathrm E}$, then
		\begin{align*}
			\frac{\log T_n}{\log\log n}
			\xrightarrow{\pr}\gD(\ga\theta).
		\end{align*}
		\item If $2q<\ga<2q+1$, then
		\begin{align*}
			\frac{\log T_n}{\log n}\xrightarrow{\pr}\ga-2q.
		\end{align*}
		\item If $\ga>2q+1$, then there is a deterministic norm $\nu$ on $\dR^d$ such that
		\begin{align*}
			\frac{T_n}{n}\xrightarrow{\pr}\nu(\mvx)>0.
		\end{align*}
	\end{enumeratei}
\end{thm}

\begin{proof}
Assertion (i) follows from~\cite[Theorems~2.1 and~3.1]{CDK26upper}, and assertion (ii) follows from~\cite[Theorems~2.4 and~2.6]{CDK26upper}. For (iii), combine~\cite[Theorem~3.3]{CDK26upper} with Theorem~\ref{thm:III-lb} and Remark~\ref{rem:tail-perturbation}. For (iv), use~\cite[Theorems~2.9 and~3.5 and Remark~3.4]{CDK26upper}, Theorem~\ref{thm:IV-LB}, and Remarks~\ref{rem:equal-tail-exponents} and~\ref{rem:tail-perturbation}. Assertion (v) follows from Theorem~\ref{thm:shape} and Remark~\ref{rem:tail-perturbation}.
\end{proof}

The common hypotheses in this combined theorem are stronger than those  needed for several individual conclusions. In particular, assertion~(v) and the lower bounds in assertions~(iii)--(iv) require no positive moment of $\go$.
The separate results below make these weaker hypotheses explicit. Section~\ref{sec:bdry} summarizes the additional results on selected phase boundaries. For the proofs in the open regimes, we use the one-sided working assumptions
\begin{align}
	\pr(V>v)      & \le C_Vv^{-\gc},\quad v\ge1,
	\label{eq:V-as}                                          \\
	\pr(\go\le u) & \le C_{\go}(1\wedge u^\theta),\quad u>0,
	\label{eq:go-as}
\end{align}
where $C_V,C_{\go}<\infty$.

\begin{thm}[Regime III]\label{thm:III-lb}
	Assume~\eqref{eq:V-as},~\eqref{eq:go-as}, and $d<\ga\theta<2d,\ \ga\gc>2d$. For every $\eps>0$, there is a constant $c_\eps>0$ such that, almost surely,
	\begin{align*}
		T(\mvzero,\mvx)\ge
		c_\eps\big(\log\norm{\mvx}\big)^{\gD(\ga\theta)-\eps}
	\end{align*}
	for all sufficiently distant $\mvx\in\dZ^d$.
\end{thm}

The spatially uniform estimate also controls the diameter.
\begin{cor}[Diameter in Regime III]\label{cor:diameter-III}
	Assume the hypotheses of Theorem~\ref{thm:III-lb}. For every $\eps>0$, almost surely,
	\begin{align}\label{eq:diameter-III-upper}
		\vD_t\le\exp(t^{1/\gD(\ga\theta)+\eps})
		\text{ for all sufficiently large }t.
	\end{align}
	Assume, in addition, that $\E(\go^\zeta)<\infty$ for some $\zeta>0$ and
	\begin{align*}
		\lim_{u\downarrow0}\frac{\log\pr(\go\le u)}{\log u}=\theta.
	\end{align*}
	Then, for every $\eps>0$,
	\begin{align}\label{eq:diameter-III-window}
		\pr\bigl(
		\exp\{t^{1/\gD(\ga\theta)-\eps}\}
		\le\vD_t\le
		\exp\{t^{1/\gD(\ga\theta)+\eps}\}
		\bigr)\to1
		\text{ as }t\to\infty.
	\end{align}
	Consequently,
	\begin{align}\label{eq:diameter-III-limit}
		\frac{\log\log\vD_t}{\log t}
		\xrightarrow{\pr}\frac{1}{\gD(\ga\theta)} \text{ as }t\to\infty.
	\end{align}
\end{cor}

We next give the lower bounds in the sublinear polynomial passage time regimes.
\begin{thm}[Regimes $\mathrm{IV}_{\mathrm E}$ and $\mathrm{IV}_{\mathrm H}$]
	\label{thm:IV-LB}
	Assume~\eqref{eq:V-as},~\eqref{eq:go-as}.
	\begin{enumeratei}
		\item \textnormal{(Regime~$\mathrm{IV}_{\mathrm E}$).} Suppose $\gc>\theta$ and $2d/\theta<\ga<2d/\theta+1$. For every $\eps\in(0,\ga-2d/\theta)$, there are $c,C,K>0$ such that
		\begin{align}\label{eq:IVE-main}
			\pr\Big(\exists~\mvx\in\dZ^d:\norm{\mvx}\ge n,
			T(\mvzero,\mvx)\le c n^{\ga-2d/\theta-\eps}\Big)\le Cn^{-K}
		\end{align}
		for all sufficiently large integers $n$.
		\item \textnormal{(Regime~$\mathrm{IV}_{\mathrm H}$).} Suppose $\gc<\theta$ and $2d/\gc<\ga<2d/\gc+1$. For every $\eps\in(0,\ga-2d/\gc)$, there are $c,C,K>0$ such that
		\begin{align}\label{eq:IVH-main}
			\pr\Big(\exists~\mvx\in\dZ^d:\norm{\mvx}\ge n,
			T(\mvzero,\mvx)\le c n^{\ga-2d/\gc-\eps}\Big)\le Cn^{-K}
		\end{align}
		for all sufficiently large integers $n$.
	\end{enumeratei}
	In each case the constants are independent of the endpoint and of $n$. The positive exponent $K$ may depend on $\eps$.
\end{thm}

The following corollary follows by combining Theorem~\ref{thm:IV-LB} and the upper bound results from~\cite{CDK26upper}.
\begin{cor}[Diameter in Regime IV]\label{cor:diameter-IV}
	Assume the hypotheses of Theorem~\ref{thm:IV-LB}, and define $\gd := \ga - {2d}/(\gc\wedge\theta) \in (0,1)$. For every $\eps>0$, almost surely, we have
	\begin{align}\label{eq:diameter-IV-upper}
		\vD_t \le t^{1/\gd+\eps} \text{ for all sufficiently large } t.
	\end{align}
	Assume, in addition, that $\E(\go^\zeta) < \infty$ for some $\zeta > 0$ and that
	\begin{align*}
		\lim_{u\downarrow 0}\frac{\log\pr(\go\le u)}{\log u} = \theta \text{ in Regime } \mathrm{IV}_{\mathrm E}, \qquad \lim_{v\to\infty}\frac{\log\pr(V>v)}{\log v} = -\gc \text{ in Regime } \mathrm{IV}_{\mathrm H}.
	\end{align*}
	Then, for every $\eps>0$,
	\begin{align}\label{eq:diameter-IV-window}
		\pr\big(t^{1/\gd-\eps} \le \vD_t \le t^{1/\gd+\eps}\big) \to 1,
	\end{align}
	and consequently,
	\begin{align}\label{eq:diameter-IV-limit}
		\frac{\log\vD_t}{\log t} \xrightarrow{\pr} \frac{1}{\gd} \text{ as } t\to\infty.
	\end{align}
\end{cor}

Now, we focus on the linear growth regimes.
\begin{thm}[Regimes $\mathrm{V}_{\mathrm E}$ and $\mathrm{V}_{\mathrm H}$]
	\label{thm:V-LB}
	Assume~\eqref{eq:V-as},~\eqref{eq:go-as} and one of the following.
	\begin{enumeratei}
		\item \textnormal{(Regime~$\mathrm{V}_{\mathrm E}$).} $\gc>\theta$ and $\ga\theta>2d+\theta$, or
		\item \textnormal{(Regime~$\mathrm{V}_{\mathrm H}$).} $\gc<\theta$ and $\ga\gc>2d+\gc$.
	\end{enumeratei}
	For every $0<\gk_2<(\ga-1)(\gc\wedge\theta)-2d$, there are $c,C>0$ such that
	\begin{align}\label{eq:V-main}
		\pr\Big(\exists~\mvx\in\dZ^d:\norm{\mvx}\ge n,
		T(\mvzero,\mvx)\le cn\Big)\le Cn^{-\gk_2},\quad n\ge1.
	\end{align}
	Consequently, some deterministic $c_->0$ satisfies, almost surely,
	\begin{align}\label{eq:V-as-main}
		T(\mvzero,\mvx)\ge c_-\norm{\mvx}
		\text{ for all sufficiently distant }\mvx.
	\end{align}
\end{thm}

For the proofs in Regimes IV and V, we use an exponent $\gth>0$ satisfying
\begin{align}\label{eq:gth-input}
	\E(V^\gth)<\infty,
	\quad
	\pr(\go\le u)\le C_\gth(1\wedge u^\gth),\quad u>0.
\end{align}
Under the working assumptions,~\eqref{eq:gth-input} holds whenever $0<\gth<\gc$ and $\gth\le\theta$, as shown in Lemma~\ref{lem:tail-moments}. In particular, we can set $\gth=\theta$ if $\gc>\theta$.  If $\gc<\theta$, we fix $\gth<\gc$, which avoids requiring $\E(V^\gc)<\infty$.

\begin{rem}[Equal tail exponents]\label{rem:equal-tail-exponents}
	The lower bounds in Theorems~\ref{thm:IV-LB} and~\ref{thm:V-LB} also hold when $\gc=\theta$. For any $\eps$ or $\gk_2$ in the respective statements, choose $\gth<\gc=\theta$ sufficiently close to $\gc$. Then~\eqref{eq:gth-input} holds, and Proposition~\ref{prop:IV-V-exit} gives the corresponding bounds.
\end{rem}

We next consider the shape of the growth ball in Regime~V.

\begin{thm}[Main Result II -- Shape Theorem]\label{thm:shape}
    Assume~\eqref{eq:V-as}--\eqref{eq:go-as} and $\ga>1+2d/(\gc\wedge\theta)$.
    There exists a deterministic norm $\nu$ on $\dR^d$ such that, for each $\mvx\in\dR^d$,
    \begin{align}\label{eq:shape-ray-main}
        \frac{T(\mvzero,\lceil n\mvx\rceil)}{n}
        \xrightarrow{\pr}\nu(\mvx).
    \end{align}
    Write $B_\nu:=\{\mvy\in\dR^d:\nu(\mvy)\le1\}$ and set
    \begin{align*}
        U_n&:=\frac1n\max_{\mvx\in B_\infty(\mvzero,n)}
        \abs{T(\mvzero,\mvx)-\nu(\mvx)},\\
        \cS_t(\eps)&:=\big\{(1-\eps)tB_\nu\subseteq\overline{\vB}_t
        \subseteq(1+\eps)tB_\nu\big\},\quad 0<\eps<1.
    \end{align*}
    The following three conditions are equivalent.
    \begin{enumerate}[label=\textup{(\roman*)},leftmargin=2.8em]
        \item\label{eq:shape-small-tail} $\pr(V\le u)=o(u^d)$ as $u\downarrow0$.
        \item\label{eq:shape-uniform-main} $U_n\xrightarrow{\pr}0$ as $n\to\infty$.
        \item\label{eq:shape-main} For every $\eps\in(0,1)$, $\pr(\cS_t(\eps))\to1$ as $t\to\infty$.
    \end{enumerate}
    For almost-sure convergence, the following three conditions are equivalent.
    \begin{enumerate}[label=\textup{(\roman*)},leftmargin=2.8em,start=4]
        \item\label{it:shape-moment} $\E(V^{-d})<\infty$.
        \item\label{it:shape-uniform-as} $U_n\to0$ almost surely as $n\to\infty$.
        \item\label{it:shape-inclusions-as} Almost surely, for every $\eps>0$ there exists a
        $t_0>0$ such that $\cS_t(\eps)$ holds for all $t\ge t_0$.
    \end{enumerate}
\end{thm}

\begin{rem}[Hausdorff convergence]\label{rem:shape-Hausdorff}
    For nonempty compact sets $A,B\subset\dR^d$, define the \emph{Hausdorff} distance as
    \begin{align*}
        d_{\mathrm H}(A,B):=\max\biggl\{
            \sup_{\mvx\in A}\inf_{\mvy\in B}\norm{\mvx-\mvy},\,
            \sup_{\mvy\in B}\inf_{\mvx\in A}\norm{\mvx-\mvy}
        \biggr\}.
    \end{align*}
    Under the hypotheses of Theorem~\ref{thm:shape}, no additional assumption on the lower tail of $V$ is needed for the outer inclusion or for Hausdorff convergence. Almost surely, for every $\eps>0$, we have
    \begin{align*}
        \overline{\vB}_t\subseteq(1+\eps)tB_\nu
        \text{ for all sufficiently large }t,\qquad
        d_{\mathrm H}\bigl(t^{-1}\overline{\vB}_t,B_\nu\bigr)\to 0
        \text{ as }t\to\infty.
    \end{align*}

    Fix $\eta\in(0,1)$ and $a>0$ with $\pr(V>a)>0$. For the outer inclusion, consider vertices $\mvx$ outside $B_\infty(\mvzero,n)$ with $T(\mvzero,\mvx)<(1-\eta)\nu(\mvx)$. If any exist, select the first one reached. The event that a given vertex is selected is increasing in its weight, since any path passing through $\mvx$ must reach $\mvx$ before reaching any subsequent vertex. By positive association in each $V_{\mvx}$, the probability of finding such a vertex is at most $\pr(V>a)^{-1}$ times the probability of finding one with weight greater than $a$. Vertices of weight greater than $a$ are their own reference vertices, so the latter probability goes to zero by~\eqref{eq:shape-reference-comparison} and~\eqref{eq:shape-reference-uniform} as $n\to\infty$.

    Given the outer inclusion, Hausdorff convergence reduces to
    \begin{align*}
        \sup_{\mvy\in tB_\nu}\inf_{\mvx\in\vB_t}\norm{\mvy-\mvx}=o(t)
        \text{ a.s.}
    \end{align*}
    By~\eqref{eq:shape-reference-sublinear} and~\eqref{eq:shape-reference-uniform-ball}, each $\mvy\in(1-\eta)tB_\nu$ lies within $o(t)$ of a vertex of weight greater than $a$ reached by time $(1-\eta)t+o(t)$, uniformly in $\mvy$. Letting $\eta\downarrow0$ gives the estimate.
    Of the two inclusions in $\cS_t(\eps)$, only the inner one requires control of the lower tail of $V$. Every lattice point $\mvx$ in $(1-\eps)tB_\nu$ must be reached, and the cost of each possible last edge contains the factor $V_{\mvx}^{-1}$.
\end{rem}

\begin{rem}[Logarithmic tail assumptions]\label{rem:tail-perturbation}
	Under~\eqref{eq:log-tail-assumptions}, the bounds~\eqref{eq:V-as}--\eqref{eq:go-as} hold with any $0<\widetilde\gc<\gc$ and $0<\widetilde\theta<\theta$ in place of $\gc$ and $\theta$. In each open regime, these perturbed exponents can be chosen close enough to $\gc$ and $\theta$ to preserve all strict parameter inequalities. In Regimes III and IV, the continuity of $\gD(\ga\theta)$ and $\ga-2d/(\gc\wedge\theta)$ absorbs the exponent shift into the prescribed $\eps$-loss. In Regime V, the perturbation preserves any fixed strict inequality $\gk_2<(\ga-1)(\gc\wedge\theta)-2d$. Consequently, Theorems~\ref{thm:III-lb},~\ref{thm:IV-LB},~\ref{thm:V-LB}, and~\ref{thm:shape} remain valid under~\eqref{eq:log-tail-assumptions} with the original exponents $\gc,\theta$ and their stated additional hypotheses.
\end{rem}

\subsubsection{Boundary estimates}\label{sec:bdry}
The following theorem gives boundary estimates. Its assumptions are stated separately from~\eqref{eq:V-as}--\eqref{eq:go-as}. 

\begin{thm}[Main Result III -- Boundary Analysis]\label{thm:boundary-main}
Assume~\eqref{eq:upper-moment-assumption}. Fix $\mvx\in\dR^d\setminus\{\mvzero\}$ and let $T_n:=T(\mvzero,\lceil n\mvx\rceil)$.
\begin{enumeratei}
\item\label{boundary-i} Suppose $\ga\gc<2d$ and $\pr(V>v)= v^{-\gc}L_V(v)$ as $v\to\infty$, where $L_V$ is positive and slowly varying at infinity. If
\begin{align*}
\E(V^{d/\ga})<\infty \text{ and } \E(\go^{-d/\ga})<\infty,
\end{align*}
then $T_n=\Theta_{\pr}(1)$. If either moment is infinite, then $T(\mvu,\mvv)=0$ a.s. for every $\mvu,\mvv\in\dZ^d$.
\item\label{boundary-ii} Suppose $\ga\theta=d$, $\E(V^{2\theta+\eta})<\infty$ for some $\eta>0$, and $\pr(\go\le u)= u^\theta L_{\go}(1/u)$ as $u\downarrow0$, where $L_{\go}$ is positive and slowly varying at infinity. If $\E(\go^{-\theta})<\infty$, then
\begin{align*}
\frac{\log T_n}{\log\log n}\xrightarrow{\pr}1.
\end{align*}
If $\E(\go^{-\theta})=\infty$, then almost surely $\vD_t=\infty$ for every $t>0$.
\item\label{boundary-iii} Suppose $\ga\gc=2d$, $\gc<2\theta$, $\pr(V>v)\asymp v^{-\gc}$ as $v\to\infty$, and~\eqref{eq:go-as} holds. Then
\begin{align*}
T_n=\Theta_{\pr}(\log n).
\end{align*}
\item\label{boundary-iv} Suppose $\ga\theta=2d$ and $\E(V^p)<\infty$ for some $p>\theta$. Assume that, for some $B\ge0$ and constants $c,C>0$,
\begin{align*}
cu^\theta(\log(e/u))^{-B}\le\pr(\go\le u)\le Cu^\theta
\end{align*}
for all sufficiently small $u>0$. Then there are constants $0<c_0<C_0<\infty$ such that
\begin{align*}
\pr\left(e^{c_0\sqrt{\log n}}\le T_n\le e^{C_0\sqrt{\log n}}\right)\to1.
\end{align*}
There are also constants $0<c_1<C_1<\infty$ such that
\begin{align*}
\pr\left(e^{c_1(\log t)^2}\le\vD_t\le e^{C_1(\log t)^2}\right)\to1\text{ as }t\to\infty.
\end{align*}
\end{enumeratei}
\end{thm}

\begin{proof}
Part~\ref{boundary-i} follows from Corollary~\ref{cor:bd-pure-power} and Theorem~\ref{thm:bd-escape}. Part~\ref{boundary-ii} follows from Remark~\ref{rem:bd-pure-integrals} and Corollary~\ref{cor:bd-edge-escape-log}. Parts~\ref{boundary-iii} and~\ref{boundary-iv} follow from Corollaries~\ref{cor:bd-hub-critical-match} and~\ref{cor:bd-edge-2d-match}, respectively.
\end{proof}

At $\ga\gc=d$, the moment conditions in part~\ref{boundary-i} are $\E V^\gc<\infty$ and $\E \go^{-\gc}<\infty$. At $\ga\theta=d$ with $\theta<\gc<2\theta$, the vertex moment in that part is finite, so the criterion reduces to $\E\go^{-\theta}<\infty$. Part~\ref{boundary-iii} includes $\gc=\theta$, where the two critical boundaries meet. Slowly varying corrections and the scope of the critical estimates are discussed in Section~\ref{sec:boundary}.

\subsection{Consequences for scale-free percolation}\label{ssec:sfp-consequences}
Scale-free percolation on $\dZ^d$ was introduced by Deijfen, van der Hofstad, and Hooghiemstra~\cite{DeijfenHofstadHooghiemstra2011SFP}. In this section, we use the parametrization of Lakis, Lengler, Petrova, and Schiller~\cite{LLPS2024}. Let $a>1$, $\tau>2$, and $\gl>0$, and let $(w_{\mvx})_{\mvx\in\dZ^d}$ be independent Pareto weights with
\begin{align}\label{eq:sfp-vertex-tail}
    \pr(w_{\mvx}>u)=u^{-(\tau-1)},\quad u\ge1.
\end{align}
Conditional on these weights, let $G$ have independent edges with either of the connection probabilities
\begin{align}\label{eq:sfp-kernels}
    p_{\mvx,\mvy}
    =1-\exp\!\left(-\gl\left(
      {w_{\mvx}w_{\mvy}}/{\norm{\mvx-\mvy}^d}
    \right)^a\right)
    \quad\text{or}\quad
    p_{\mvx,\mvy}
    =1\wedge\gl\left(
      {w_{\mvx}w_{\mvy}}/{\norm{\mvx-\mvy}^d}
    \right)^a.
\end{align}
We also allow all nearest-neighbor lattice edges to be added deterministically. Write $d_G$ for chemical distance, with value $\infty$ for disconnected pairs, and, for $1<a<2$, put
\begin{align}\label{eq:sfp-Delta}
    \Delta_a:=\gD(ad)=\frac{\log2}{\log(2/a)}.
\end{align}

\begin{cor}[Chemical-distance lower bounds]\label{cor:sfp-distances}
    For either graph in~\eqref{eq:sfp-kernels}, with or without deterministic nearest-neighbor edges, the following statements hold almost surely for all sufficiently distant $\mvx\in\dZ^d$. All constants below are deterministic and positive.
    \begin{enumeratei}
        \item If $1<a<2$ and $\tau>3$, then, for every $\eps>0$,
        \begin{align}\label{eq:sfp-polylog-lower}
            d_G(\mvzero,\mvx)\ge
            c_\eps\bigl(\log\norm{\mvx}\bigr)^{\Delta_a-\eps}.
        \end{align}
        \item If $\tau=3$ and $a>1$, then
        \begin{align}\label{eq:sfp-critical-degree-lower}
            d_G(\mvzero,\mvx)\ge c\log(2+\norm{\mvx}).
        \end{align}
        \item If $a=2$ and $\tau>3$, then
        \begin{align}\label{eq:sfp-critical-spatial-lower}
            d_G(\mvzero,\mvx)\ge
            \exp\!\bigl(c\sqrt{\log(2+\norm{\mvx})}\bigr).
        \end{align}
        \item If $a>2$ and $\tau>3$, then
        \begin{align}\label{eq:sfp-linear-lower}
            d_G(\mvzero,\mvx)\ge c\norm{\mvx}.
        \end{align}
    \end{enumeratei}
\end{cor}

\begin{proof}
    We give a coupling that also covers the capped kernel and the deterministic nearest-neighbor edges. For any $\theta>0$, define
    \begin{align}\label{eq:sfp-coupling-parameters}
        \ga=\frac{ad}{\theta},\quad
        V_{\mvx}=w_{\mvx}^{a/\theta},\quad
        \gc=\frac{(\tau-1)\theta}{a},\quad
        b=\bigl(1\vee\gl\bigr)^{1/\theta},
    \end{align}
    and take independent edge noises with distribution
    $\pr(\go\le u)=1\wedge u^\theta$, $u>0$. These variables satisfy~\eqref{eq:V-as}--\eqref{eq:go-as}. The threshold graph $G_b=\{e:W_e\le b\}$ has conditional edge probabilities
    \begin{align*}
        1\wedge(1\vee\gl)\left(
        {w_{\mvx}w_{\mvy}}/{\norm{\mvx-\mvy}^d}
        \right)^a.
    \end{align*}
    It contains every nearest-neighbor edge and, using the same independent edge uniforms, dominates both graphs in~\eqref{eq:sfp-kernels}, including their nearest-neighbor augmentations. Consequently, on this coupling,
    \begin{align}\label{eq:sfp-metric-transfer}
        T(\mvu,\mvv)\le b\cdot d_{G_b}(\mvu,\mvv)
        \le b\cdot d_G(\mvu,\mvv).
    \end{align}
    Since $\ga\theta=ad$ and $\ga\gc=d(\tau-1)$, part~\textup{(i)} follows from Theorem~\ref{thm:III-lb}. If $\tau=3$, then $\ga\gc=2d$ and $\gc=2\theta/a<2\theta$. Theorem~\ref{thm:bd-hub-critical-lower}, with pure-power spatial cost, proves part~\textup{(ii)}. If $a=2$ and $\tau>3$, then $\ga\theta=2d$ and $\gc>\theta$. Proposition~\ref{prop:bd-edge-critical-lower} gives part~\textup{(iii)}, after decreasing its constant to absorb $b$.  For part~\textup{(iv)}, the noise exponent in~\eqref{eq:sfp-coupling-parameters} may be chosen freely while the target graph $G$ stays fixed. Put $m:=a\wedge(\tau-1)>2$ and choose
    \begin{align*}
        0<\theta<ad\left(1-2/m\right).
    \end{align*}
    Then $\gc\wedge\theta=\theta m/a$ and
    $\ga>1+2d/(\gc\wedge\theta)$. Theorem~\ref{thm:V-LB}, together with Remark~\ref{rem:equal-tail-exponents} when $\gc=\theta$, and~\eqref{eq:sfp-metric-transfer} prove the linear bound.
\end{proof}

For $1<a<2$ and $\tau>3$, both kernels in~\eqref{eq:sfp-kernels} satisfy
\begin{align}\label{eq:sfp-sharp-exponent}
    \frac{\log d_G(\mvzero,\mvx)}{\log\log\norm{\mvx}}
    \xrightarrow{\pr}\Delta_a
    \text{ as }\norm{\mvx}\to\infty.
\end{align}
Here we assume that all nearest-neighbor edges are present. The lower bound follows from~\eqref{eq:sfp-polylog-lower}. Since $w_{\mvx}\ge1$, both models dominate independent long-range percolation with exponent $ad$ and all nearest-neighbor edges. The upper bound therefore follows from~\cite[Theorem~1.1]{Biskup2011Diameter}. Thus~\eqref{eq:sfp-sharp-exponent} establishes the SFP exponent conjecture in~\cite[Appendix~A]{LLPS2024} throughout $1<a<2$, $\tau>3$. 

\begin{cor}[Spatial and chemical diameters]\label{cor:sfp-diameters}
    Suppose $1<a<2$ and $\tau>3$, and write
    \begin{align*}
        B_G(\mvzero,k)&:=\{\mvx:d_G(\mvzero,\mvx)\le k\},
        &\Lambda_n&:=B_\infty(\mvzero,n),
        &G_n&:=G[\Lambda_n].
    \end{align*}
        We write $\operatorname{diam}$ for diameter in the $\ell_\infty$ norm. The chemical diameter $\operatorname{Diam}_{\mathrm{chem}}$ of a finite connected graph is the maximum chemical distance between two of its vertices. For every $\eps>0$, the following statements hold.
    \begin{enumeratei}
        \item Almost surely, for all sufficiently large integers $k$,
        \begin{align}\label{eq:sfp-ball-spread}
            \operatorname{diam} B_G(\mvzero,k)
            \le\exp\!\bigl(k^{1/\Delta_a+\eps}\bigr).
        \end{align}
        \item If all nearest-neighbor edges are present, then, almost surely, for all sufficiently large integers $n$,
        \begin{align}\label{eq:sfp-box-diameter}
            \operatorname{Diam}_{\mathrm{chem}}(G_n)
            \ge c_\eps(\log n)^{\Delta_a-\eps}.
        \end{align}
        \item With or without nearest-neighbor edges, for every fixed $\rho>0$ there is a $c_{\eps,\rho}>0$ such that
        \begin{align}\label{eq:sfp-component-diameter}
            \pr\Bigl(\exists~\text{component }C\text{ of }G_n:
            |C|\ge\rho n^d,\quad
            \operatorname{Diam}_{\mathrm{chem}}(C)
            <c_{\eps,\rho}(\log n)^{\Delta_a-\eps}\Bigr)
            \to 0.
        \end{align}
    \end{enumeratei}
\end{cor}

\begin{proof}
    Inverting the spatially uniform bound~\eqref{eq:sfp-polylog-lower}, with an exponent loss smaller than $\eps$, and comparing radius with diameter proves~\textup{(i)}. For~\textup{(ii)}, use $\mvzero,n\mve_1\in\Lambda_n$ and $d_{G_n}(\mvzero,n\mve_1)\ge d_G(\mvzero,n\mve_1)$; nearest-neighbor edges ensure that $G_n$ is connected.
    For~\textup{(iii)}, choose $\kappa>0$ so small that every $\ell_\infty$ ball of radius $\kappa n$ contains fewer than $\rho n^d$ lattice vertices for all large $n$. Put $s_n:=c_{\eps,\rho}(\log n)^{\Delta_a-\eps}$. The rooted estimate~\eqref{eq:sfp-polylog-lower}, applied with a smaller exponent loss than $\eps$ and with $c_{\eps,\rho}$ sufficiently small, implies
    \begin{align*}
        p_n:=\pr\bigl(\exists~\mvx:\norm{\mvx}\ge\kappa n,
                    \ d_G(\mvzero,\mvx)<s_n\bigr)\to 0.
    \end{align*}
    By stationarity, the expected number of vertices $\mvv\in\Lambda_n$ for which there exists $\mvu\in\dZ^d$ with $\norm{\mvu-\mvv}\ge\kappa n$ and $d_G(\mvu,\mvv)<s_n$ is $|\Lambda_n|p_n=o(n^d)$.

    Suppose that a component $C$ of $G_n$ satisfies $|C|\ge\rho n^d$ and $\operatorname{Diam}_{\mathrm{chem}}(C)<s_n$. By the choice of $\kappa$, for each $\mvv\in C$ there exists $\mvu\in C$ with $\norm{\mvu-\mvv}\ge\kappa n$. For this pair,
    \begin{align*}
        d_G(\mvu,\mvv)\le d_{G_n}(\mvu,\mvv)=d_C(\mvu,\mvv)
        \le\operatorname{Diam}_{\mathrm{chem}}(C)<s_n.
    \end{align*}
    Thus every vertex of $C$ is counted. Markov's inequality gives~\eqref{eq:sfp-component-diameter}.
\end{proof}

\subsection{Main difficulties and proof ideas}\label{ssec:proof-ideas}
For passage time lower bounds we need to control every path simultaneously. A large vertex weight reduces the costs of all incident edges. Moreover, edge costs are conditionally independent given the vertex weights but become correlated once the vertex weights are integrated out. Consequently, even edge-disjoint paths sharing a vertex share a random discount factor, and single-edge marginal bounds cannot be multiplied directly along a path. Throughout the proofs, we work at the level of the underlying vertex and edge coordinates to isolate events to which independence or disjoint occurrence can be applied. 

\begin{rem}[A bound for a single edge]\label{rem:one-edge-regimes}
	Under~\eqref{eq:V-as}--\eqref{eq:go-as}, if $0<\eta\le\theta$ and $\E(V^\eta)<\infty$, conditioning on the endpoint weights gives
	$
		\pr(W_{\mvu,\mvv}\le t)
		\le C(\E V^\eta)^2t^\eta
		\norm{\mvu-\mvv}^{-\ga\eta}.
	$
	When $\ga>d/(\gc\wedge\theta)$, choosing $d/\ga<\eta<\gc\wedge\theta$ and setting $\tau_0:=\inf_{\mvx\ne\mvzero}W_{\mvzero,\mvx}$, every nonempty path from the origin has cost at least $\tau_0$. A union bound over $\mvx\ne\mvzero$ yields
	\begin{align*}
		\sup_{\mvx\ne\mvzero}\pr\big(T(\mvzero,\mvx)\le t\big)
		\le\pr(\tau_0\le t)\le Ct^\eta,\quad t>0,
	\end{align*}
	which provides the order-one lower bound in Regime~II~\cite[Theorem~2.6]{CDK26upper}. In Regimes~IV and~V, the same single-edge estimate controls long edges at successive spatial scales, with $\gth=\theta$ in the edge-dominated regime and $\gth<\gc$ in the hub-dominated regime.
\end{rem}

\subsubsection{Regime III}
We split a self-avoiding path at a long edge. The joining vertex weights also enter the subpath probabilities, so we condition on the endpoint weights before applying the BKR inequality to the disjoint occurrence of the two subpaths. We truncate the joining weights at levels determined by the subpath bounds and control the contribution of larger weights by the probability of reaching such vertices. This permits integration under $\ga\gc>2d$. In the spatial sum, we retain the constraint that the two subpath costs have sum at most the original time budget. The resulting self-bounding inequality yields Theorem~\ref{thm:III-lb}.

\subsubsection{Regimes IV and V}
In Regime~IV, a direct continuation of the long-edge self-bounding argument yields polynomial volume growth but loses a power of time in the passage time exponent: a path of at most $m$ edges reaching distance $R$ is only guaranteed to contain an edge of length at least $R/m$, and taking $m$ of order $t$ introduces an extra power of $t$ in the bridge estimate (Section~\ref{ssec:IV-self-bounding-comparison}). To obtain the sharp polynomial and linear bounds, we instead control crossings of deterministic boxes via the multiscale methods of~\cite{ChatterjeeDey2013LRFPP,KLLS2024}. A fast crossing of a parent box either uses a long edge of small cost or forces fast crossings of two disjoint child boxes. Because each child event depends only on the vertex weights and edge noises internal to its box, their probabilities factor for each deterministic pair of child boxes prior to summing over candidate pairs. At the linear scale of Regime~V, the polynomial exponent gap vanishes, so we track a sequence of local lower-bound coefficients for passage time per unit distance whose multiplicative losses across scales have a positive infinite product. Stopping an unrestricted path at its first exit from a ball then transfers these local box estimates to global passage times.

\subsubsection{The linear shape}
We assign to each lattice point a nearby vertex whose weight exceeds a fixed threshold. Passage times between these reference vertices satisfy a uniform almost-sure limit by subadditivity and a local passage time estimate. The cost of reaching the reference vertex from $\mvx$ is at most $K_{\mvx}/V_{\mvx}$, where $K_{\mvx}$ is independent of $V_{\mvx}$ and has moments of all positive orders. For the converse, we bound the cost of the last edge into $\mvx$ from below. Counting vertices with large entrance costs in a single box gives the criterion for convergence in probability. Counting them over a growing collection of lattice shells gives the criterion for almost-sure convergence.

\subsubsection{Phase boundaries}
At the phase boundaries, exponent perturbations are unavailable and slowly varying factors can affect the growth order. On the escape boundaries $\ga\gc=d$ and $\ga\theta=d$, we examine whether the probabilities of cheap incident edges are summable. Divergence gives cheap edges to arbitrarily large distances. At the critical hub boundary $\ga\gc=2d$, a Laplace transform comparison reduces the passage time lower bound to a component-radius estimate for an auxiliary random graph, which we control via a record-weight path decomposition based on~\cite[Section~2]{GLM2021}. The exponent from Regime III diverges as $\ga\theta\uparrow2d$. At $\ga\theta=2d$ with $\gc>\theta$, a refinement of the same self-bounding argument and a binary path construction give the bounds in Theorem~\ref{thm:boundary-main}.

Here, we should mention that our estimates do not determine the order of the passage time at $\ga=1+2q$. For a box of diameter $R$, consider the event that it contains an edge of length comparable to $R$ and cost less than $\eps R$, where $\eps>0$ is fixed and small. At this boundary, the union bound over pairs of vertices no longer shows that the probability of this event tends to zero as $R\to\infty$.

\subsection{Related work}\label{ssec:related_work}
In this section, we briefly review known results from the literature and their connection to the results proved in this paper.

\subsubsection{First-passage percolation and shape theorems}
Hammersley and Welsh~\cite{HammersleyWelsh1965} introduced first-passage percolation and its subadditive formulation. Richardson~\cite{Richardson1973} proved a shape theorem for a class of random growth processes. In nearest-neighbor first-passage percolation on $\dZ^d$, $d\ge2$, with i.i.d.~positive and finite edge passage times, let $Y$ denote the minimum of the passage times of the $2d$ edges incident to the origin. The almost-sure shape theorem holds if and only if $\E(Y^d)<\infty$~\cite{CoxDurrett1981,Kesten1986}. Boivin~\cite{Boivin1990} proved a shape theorem for stationary ergodic passage times under a moment assumption. Cerf and Th\'eret~\cite{CerfTheret2016} proved a weak shape theorem without moment assumptions when the probability that an edge has finite passage time exceeds the bond percolation threshold.
Under the hypotheses of Theorem~\ref{thm:shape}, the infimum of the costs of edges incident to $\mvx$ is $R_{\mvx}/V_{\mvx}$, where $R_{\mvx}$ is almost surely positive and independent of $V_{\mvx}$ by Lemma~\ref{lem:shape-resistance}. This infimum has a finite $d$-th moment if and only if $\E(V^{-d})<\infty$. Indeed, since $R_{\mvx}/V_{\mvx}\le T(\mvx,\mvx+\mve_1)$, sufficiency follows from~\eqref{eq:shape-fixed-moment}. Necessity follows from independence. Thus the almost-sure criterion in Theorem~\ref{thm:shape} has the same form as in the nearest-neighbor model, although the incident edge costs are dependent.

\subsubsection{Long-range first-passage percolation}
For $V\equiv1$ and exponential edge noises, Chatterjee and Dey~\cite{ChatterjeeDey2013LRFPP} proved instantaneous growth for $\ga<d$, polylogarithmic passage times with exponent $\gD(\ga)$ for $d<\ga<2d$, sublinear polynomial passage times with exponent $\ga-2d$ for $2d<\ga<2d+1$, and linear growth for $\ga>2d+1$. At $\ga=2d$, they obtained bounds on the scale $\exp(\Theta_{\pr}(\sqrt{\log n}))$. In dimension one, Chatterjee and Dey~\cite{CD2026linear} established Gaussian fluctuations for $\ga>1+3/\theta$ and stable fluctuations for $1+2/\theta<\ga<1+3/\theta$ under the corresponding tail assumptions. Related questions on spatial propagation arise in the study of epidemics and long-range dispersal~\cite{Mol72,HF14}.
Under the hypotheses of Theorem~\ref{thm:combined-main}, combining the upper bounds in~\cite{CDK26upper} with Theorem~\ref{thm:III-lb} gives the exponent $\gD(\ga\theta)$ throughout the region $d<\ga\theta<2d$ and $\ga\gc>2d$. In Regime~IV, the exponent $\ga-2d/(\gc\wedge\theta)$ depends on the smaller of the two tail exponents. A comparison with the homogeneous model gives a lower bound when $V$ is bounded above. For unbounded $V$, removing vertices with weights above a fixed cutoff can only increase passage times and hence does not yield the required lower bound.

\subsubsection{Long-range percolation}
For independent long-range percolation with connection probabilities $r^{-s+o(1)}$ at distance $r$ and $d<s<2d$, Biskup~\cite{Biskup2004Chemical} identified $\gD(s)$ as the exponent of the chemical distance on the infinite cluster. The same exponent governs the chemical diameter of the graph induced by a finite box when all nearest-neighbor edges are present~\cite{Biskup2011Diameter}. Biskup and Lin~\cite{BiskupLin2017Sharp} obtained bounds that are sharp up to constant factors for the lattice model, and Biskup and Krieger~\cite{BiskupKrieger2021Oscillations} studied oscillations in the leading factor for chemical distances between typical pairs of vertices. For critical kernels with $s=2d$, polynomial growth of chemical distances was proved by Ding and Sly~\cite{DingSly2013Critical} in dimension one and by B\"aumler~\cite{Baeumler2022CriticalAllD} in all dimensions. For $s>2d$, Berger~\cite{Berger2004LowerBound} proved a linear lower bound, and B\"aumler~\cite{Baeumler2026Shape} proved a shape theorem on the supercritical cluster. L\"uchtrath~\cite{Luechtrath2026} gave sufficient conditions for a linear lower bound in spatial random graphs with dependent edges.

\subsubsection{Scale-free percolation}
Deijfen, van der Hofstad, and Hooghiemstra~\cite{DeijfenHofstadHooghiemstra2011SFP} related the tail of the degree distribution to the growth of chemical distances. See also~\cite{DHW2015,HHJ17} for the geometry of the supercritical cluster. In the notation of Section~\ref{ssec:sfp-consequences}, fix $1<a<2$ and $\tau>3$. For the exponential kernel with $\gl>\gl_c$, Hao and Heydenreich~\cite{HaoHeydenreich2023} proved that, conditional on both endpoints belonging to the infinite cluster, $d_G(\mvzero,\mvx)\ge(\log\norm{\mvx})^{\Delta_{\min\{a,(\tau-1)/2\}}-\eps}$ with high probability for every $\eps>0$.

For the capped kernel with deterministic nearest-neighbor edges, Lakis et al.~\cite[Corollaries~2 and~3]{LLPS2024} obtained lower bounds of order
\begin{align*}
    (\log\norm{\mvx})^{\Delta_{\min\{a,\tau-2-\eta\}}}
    &\quad\text{for chemical distance},\\
    (\log\norm{\mvx})^{\Delta_{\min\{a,(\tau-1)/2\}-\eta}}
    &\quad\text{for passage time with i.i.d.~$\mathrm{Exp}(1)$ edge costs}.
\end{align*}
Both bounds hold with high probability for every sufficiently small $\eta>0$. As $\eta\downarrow0$, the first exponent is eventually equal to $\Delta_a$ if $a<\tau-2$ and increases to $\Delta_{\tau-2}$ if $a\ge\tau-2$.

For $\tau-2<a<2$, Hao and Heydenreich~\cite{HaoHeydenreich2023} proposed an upper bound with exponent $\Delta_{\tau-2}<\Delta_a$. Lakis et al.~\cite[Appendix~A]{LLPS2024} identified a gap in the proof and conjectured that the chemical-distance exponent is $\Delta_a$ throughout the range $1<a<2$, $\tau>3$. By stochastic domination,~\eqref{eq:sfp-polylog-lower} also holds for the Euclidean norm. With all nearest-neighbor edges present, the upper and lower bounds yield the conjectured exponent for both kernels, as shown in~\eqref{eq:sfp-sharp-exponent}.

Up to the choice of norm, the auxiliary complete graph in~\cite[Section~3]{LLPS2024} has edge costs of the form~\eqref{eq:def-W} with $\go\sim\mathrm{Exp}(1)$ and $\ga=ad$. By~\eqref{eq:sfp-vertex-tail} and~\eqref{eq:sfp-coupling-parameters} with $\theta=1$,
\begin{align*}
    V_{\mvx}=w_{\mvx}^a,\text{ and }
    \pr(V>v)=\pr(w_{\mvx}>v^{1/a})=v^{-(\tau-1)/a}=v^{-\gc} \text{ for } v\ge1.
\end{align*}
The path estimate in~\cite[Lemma~8]{LLPS2024} assumes $2a<\tau-1$, equivalently $\gc>2$. Theorem~\ref{thm:III-lb} also applies when $2d/\ga<\gc\le2$, in which case $\E(V^2)=\E(w_{\mvx}^{2a})=\infty$.

\subsubsection{Passage times on finite graphs}
Janson~\cite{Janson1999OneTwoThree} determined the first-order asymptotics of the typical distance, flooding time, and diameter of the complete graph with i.i.d.~exponential edge weights. van der Hofstad and Lodewijks~\cite{vdHL24} obtained the corresponding asymptotics on the $d$-dimensional torus for $0<\ga<d$.
Chatterjee and Dey~\cite{CD13Cylinders} proved a central limit theorem for the first-passage time on thin cylinders of the form $[0,n]\times[-h_n,h_n]^{d-1}$ under appropriate conditions for $h_n$.
For spread-out graphs on the line with fixed range $\ell$, Dey and Kim~\cite{DK26a} established Gaussian or stable limits for passage times depending on the upper tail of the edge weights. For spread-out cycles with i.i.d.~Weibull edge weights and $\ell\to\infty$, they identified a transition at $\ell\asymp n/\log n$ in the order of the mean passage time between vertices at macroscopic distances~\cite{DK26b}.
Under suitable assumptions on the associated symmetric Markov kernel (that includes the $0<\alpha<d$ case), Dey and Kim~\cite{DK26c} proved a joint limit theorem for the passage time and hopcount on finite graphs with independent Weibull edge weights. Their result applies to spread-out cycles with $\ell/n\to\gl\in(0,1/2)$ and to the torus version of~\eqref{eq:def-W} with $V\equiv1$, Weibull edge noises, and $\ga\theta<d$.

\subsubsection{Passage times on random graphs}
 For passage times and hopcounts on sparse random graphs, see~\cite{BhamidiHofstadHooghiemstra2012Universality} for the configuration model and~\cite{KolossvaryKomjathy2012IRGFPP} for inhomogeneous random graphs. On spatial graphs, van der Hofstad and Komj\'athy~\cite{HofstadKomjathy2017ExplosionSFP} studied explosion and weighted distances in scale-free percolation. Komj\'athy and Lodewijks~\cite{KomjathyLodewijks2018ExplosionGIRGHRG} studied explosion in geometric inhomogeneous and hyperbolic random graphs. Komj\'athy, Lapinskas, and Lengler~\cite{KomjathyLapinskasLengler2021Penalising} studied how a penalty on transmission through high-degree vertices affects explosion. For a model in which each existing edge $\{\mvx,\mvy\}$ has cost $L_{\mvx,\mvy}(w_{\mvx}w_{\mvy})^\mu$, Komj\'athy, Lapinskas, Lengler, and Schaller~\cite{KLLS2026,KLLS2024} obtained polylogarithmic upper bounds and identified polynomial and linear growth regimes as the penalty exponent $\mu$ varies. The lower bounds in~\cite{KLLS2024} rely on estimates for long edges of small cost and a multiscale analysis of box crossings. We use a related argument in Section~\ref{sec:IV-V-LB}. In our model, every edge is present, and increasing the weight of a vertex decreases the costs of all edges incident to that vertex.

\subsection{Organization}
In Section~\ref{ssec:pre-estimates} we prove some preliminary estimates. Section~\ref{sec:III-LB} develops the conditional passage time profiles and proves the Regime III lower bound in Theorem~\ref{thm:III-lb}. Section~\ref{sec:IV-V-LB} proves the lower bounds in Regimes~IV and~V presented in Theorems~\ref{thm:IV-LB} and~\ref{thm:V-LB}, respectively. Section~\ref{sec:shape-linear} proves the shape theorem stated in Theorem~\ref{thm:shape}. Finally, Section~\ref{sec:boundary} treats the phase boundary analysis presented in Theorem~\ref{thm:boundary-main}. 

\subsection*{Declaration on the use of AI}
The mathematical results and proofs presented in this paper were developed by the authors. In reviewing drafts of the manuscript, the authors used Google Gemini 4 to help identify potential errors in the mathematical arguments, check the consistency of notation and grammar, and improve readability of the exposition. ChatGPT was used to assist in locating relevant literature and creating figures with TikZ.
The authors critically evaluated the suggestions provided by these tools, independently verified the mathematical arguments and references, and take full responsibility for the entire content of the manuscript.

\section{Preliminary estimates}\label{ssec:pre-estimates}
We collect several lemmas used throughout the paper.

\begin{lem}\label{lem:tail-moments}
	Assume~\eqref{eq:V-as}--\eqref{eq:go-as}. Then the following statements hold.
	\begin{enumeratei}
		\item For every $0<a<\gc$, $\E(V^a)<\infty$.
		\item For every $0<a\le\theta$ and $u>0$, $\pr(\go\le u)\le C_{\go}(1\wedge u^a)$.
	\end{enumeratei}
	Consequently,~\eqref{eq:gth-input} holds whenever $0<\gth<\gc$ and $\gth\le\theta$.
\end{lem}

\begin{proof}
	The layer-cake formula and~\eqref{eq:V-as} give
	\begin{align*}
		\E(V^a)
		=a\int_0^\infty v^{a-1}\pr(V>v)\,dv
		\le a\int_0^1v^{a-1}\,dv
		+aC_V\int_1^\infty v^{a-1-\gc}\,dv
		=1+\frac{aC_V}{\gc-a}.
	\end{align*}
	For $0<u\le1$, $u^\theta\le u^a$ when $a\le\theta$. This completes the proof.
\end{proof}

\begin{lem}[One-edge estimate]\label{lem:one-edge}
	Suppose $\gth>0$ satisfies~\eqref{eq:gth-input}. For $\mvu\ne\mvv$ and $t>0$,
	\begin{align}\label{eq:one-edge}
		\pr(W_{\mvu,\mvv}\le t)
		\le Ct^\gth\norm{\mvu-\mvv}^{-\ga\gth}.
	\end{align}
	If $\ga\gth>d$, then for every finite $\gL\subset\dZ^d$ and $r\ge1$,
	\begin{align}\label{eq:one-edge-sum}
		\pr\Big(\exists~\mvu\in\gL,\ \mvv\in\dZ^d:
		\norm{\mvu-\mvv}\ge r,\ W_{\mvu,\mvv}\le t\Big)
		\le C\abs{\gL}t^\gth r^{d-\ga\gth}.
	\end{align}
	The second endpoint in~\eqref{eq:one-edge-sum} is unrestricted.
\end{lem}

\begin{proof}
	Condition on $V_{\mvu},V_{\mvv}$. The edge noise is independent of these weights, so
	\begin{align*}
		\pr(W_{\mvu,\mvv}\le t\mid V_{\mvu},V_{\mvv})
		 & \le C_\gth
		\big(t\norm{\mvu-\mvv}^{-\ga}V_{\mvu}V_{\mvv}\big)^\gth.
	\end{align*}
	The two endpoint weights are independent. Taking expectations gives~\eqref{eq:one-edge} with $C=C_\gth(\E V^\gth)^2$. Summing~\eqref{eq:one-edge} over the endpoints gives~\eqref{eq:one-edge-sum}.
\end{proof}

\begin{lem}[Independent environments]
	\label{lem:internal-independence}
	For a finite vertex set $\gL$, let
	\begin{align*}
		\cF_{\gL}:=\sigma\big(V_{\mvx}:\mvx\in\gL;
		\ \go_{\mvx,\mvy}:\mvx,\mvy\in\gL,\ \mvx\ne\mvy\big).
	\end{align*}
	For any $\mvu,\mvv\in\gL$, the restricted passage time $T_{\gL}(\mvu,\mvv)$ is $\cF_{\gL}$-measurable. If $\gL_1$ and $\gL_2$ are disjoint finite vertex sets, then $\cF_{\gL_1}$ and $\cF_{\gL_2}$ are independent.
\end{lem}

\begin{proof}
	Since $\gL$ is finite, there are finitely many self-avoiding paths in $\gL$. The cost of each such path is measurable with respect to $\cF_{\gL}$, and so is their minimum $T_{\gL}(\mvu,\mvv)$. For disjoint $\gL_1$ and $\gL_2$, their vertex sets and internal edge sets are disjoint. Therefore, $\cF_{\gL_1}$ and $\cF_{\gL_2}$ are independent. Edges connecting $\gL_1$ and $\gL_2$ belong to neither $\cF_{\gL_1}$ nor $\cF_{\gL_2}$.
\end{proof}

This lemma is applied exclusively to deterministic pairs of boxes. To preserve independence, the joint probability of internal bad events is evaluated unconditionally, without conditioning on global features such as the absence of long edges or the choice of a minimizing path.

\begin{prop}[Finite balls and geodesics]\label{prop:finite-geodesics}
	Under~\eqref{eq:V-as}--\eqref{eq:go-as}, suppose that $\ga\theta>d$ and $\ga\gc>2d$.
	For $\mvx\in\dZ^d$ and $t\ge0$, let
	\begin{align*}
		N_t(\mvx):=\#\{\mvpi:\mvpi\text{ is a finite self-avoiding path
			                          starting at }\mvx,\ \abs{\mvpi}\ge1,\ W_{\mvpi}\le t\}.
	\end{align*}
	Then $\E N_t(\mvx)<\infty$.
	Almost surely, simultaneously for all $\mvx,\mvy\in\dZ^d$ and all $t\ge0$, $\vB_t(\mvx)$ is finite, and for $\mvx\ne\mvy$, the passage time $T(\mvx,\mvy)$ is positive and attained by a finite self-avoiding path. If the law of $\go$ is atomless, almost surely this path is unique for every pair of distinct vertices.
\end{prop}

\begin{proof}
	Choose $a$ with $d/\ga<a<\min\{\theta,\gc/2\}$. Then $\E V^{2a}<\infty$ by~\eqref{eq:V-as}. Integration by parts and~\eqref{eq:go-as} give
	\begin{align*}
		\E(e^{-s\go})
		=s\int_0^\infty e^{-su}\pr(\go\le u)\,du
		\le C_a s^{-a},\quad s>0,
	\end{align*}
	where $C_a:=C_\go\Gamma(a+1)$. For a self-avoiding path $\mvpi=\la\mvx_0\cdots\mvx_m\ra$, conditioning on its vertex weights and applying the exponential Markov inequality gives
	\begin{align}\label{eq:pre-path-laplace}
		\pr(W_{\mvpi}\le t)
		\le e^{st}(C_as^{-a})^m
			                      (\E V^a)^2(\E V^{2a})^{m-1}
		\prod_{i=1}^m\norm{\mvx_i-\mvx_{i-1}}^{-\ga a}.
	\end{align}
	Each internal vertex contributes a factor $\E V^{2a}$. Since $(\E V^a)^2\le\E V^{2a}$ and $\ga a>d$, summing over all nonzero increments after dropping the self-avoidance restriction gives
	\begin{align}\label{eq:pre-path-count}
		\E N_{t,m}(\mvx)\le e^{st}\rho_s^m,\quad
		\rho_s:=C_as^{-a}\E(V^{2a})
		\sum_{\mvz\ne\mvzero}\norm{\mvz}^{-\ga a},
	\end{align}
	where $N_{t,m}(\mvx)$ counts the $m$-edge self-avoiding paths from $\mvx$ of cost at most $t$. Choose $s$ sufficiently large so that $\rho_s\le1/2$. Then
	\begin{align*}
		\E N_t(\mvx)=\sum_{m\ge1}\E N_{t,m}(\mvx)
		\le e^{st}{\rho_s}/(1-\rho_s)<\infty.
	\end{align*}

	By countability of $\dZ^d\times\dN$ and monotonicity in $t$, almost surely $N_t(\mvx)<\infty$ for all $\mvx\in\dZ^d$ and finite $t\ge0$. On this event, for any $\mvx\ne\mvy$, the family of paths from $\mvx$ to $\mvy$ with cost at most $W_{\mvx,\mvy}$ is finite and nonempty. Hence $T(\mvx,\mvy)$ is positive and attained by a finite self-avoiding path. Consequently, $\abs{\vB_t(\mvx)}\le1+N_t(\mvx)<\infty$. If the law of $\go$ is atomless, fix two distinct self-avoiding paths with the same endpoints and an edge belonging to exactly one of them. Conditional on all vertex weights and all other edge noises, equality of the two path costs forces the remaining edge noise to take one prescribed value, an event of probability zero. A union bound over the countably many pairs of paths proves simultaneous uniqueness for all pairs of distinct vertices.
\end{proof}

\section{Regime III: polylogarithmic lower bound for passage times}\label{sec:III-LB}

Throughout this section, we assume that
\begin{align}\label{eq:III-time-param}
	d<\ga\theta\le2d \text{ and } \ga\gc>2d.
\end{align}
Replacing $V$ by $V\vee1$ decreases passage times and preserves~\eqref{eq:V-as}, so we work with $V\ge1$. We prove the lower bound by estimating passage time probabilities with the vertex weights at both endpoints fixed. Conditional on the vertex weights,~\eqref{eq:go-as} gives, for distinct vertices $\mvu,\mvv$,
\begin{align}\label{eq:III-one-edge}
	\pr(W_{\mvu,\mvv}\le t\mid V)
	\le1\wedge C_{\go}t^\theta(V_{\mvu}V_{\mvv})^\theta
	\norm{\mvu-\mvv}^{-\ga\theta},\quad t\ge1.
\end{align}
For fixed endpoint vertex weights $u,v\ge1$, summing this bound gives
\begin{align}\label{eq:III-one-edge-sum}
	\sum_{\mvz\ne\mvzero}
	\bigl(1\wedge C_{\go}t^\theta(uv)^\theta
	\norm{\mvz}^{-\ga\theta}\bigr)
	\le Ct^{d/\ga}(uv)^{d/\ga},\quad t,u,v\ge1.
\end{align}
In a sum over all self-avoiding paths of a given length from a fixed vertex, we can use~\eqref{eq:III-one-edge-sum} for each edge before integrating the vertex weights. Each internal vertex then contributes two factors of $V^{d/\ga}$, giving the moment $\E(V^{2d/\ga})$, which is finite by~\eqref{eq:III-time-param}. If we use~\eqref{eq:III-one-edge} with $1\wedge$ removed for one incident edge and sum over the other, the resulting bound instead involves $\E(V^{\theta+d/\ga})$, which need not be finite under our assumptions. Remark~\ref{rem:III-percolation} shows that, for Pareto vertex weights and Weibull edge noises, the passage time probability does not admit a bound of order $\norm{\mvx}^{-\ga\theta}$ when $2d<\ga\gc\le\ga\theta+d$.

A Laplace-transform estimate will control paths of cost at most $t$ with more than $k$ edges, where $k$ is chosen of order $1+t$. By loop erasure, it suffices to consider self-avoiding paths. Every such path from $\mvzero$ to $\mvx\ne\mvzero$ with at most $k$ edges contains an edge $\la\mvu\mvv\ra$ of length at least $\norm{\mvx}/k$. Removing this edge leaves two vertex-disjoint subpaths, from $\mvzero$ to $\mvu$ and from $\mvv$ to $\mvx$. If the original path has cost at most $t$, the costs of these subpaths have sum at most $t-W_{\mvu,\mvv}$.

When the first subpath is nonempty, the vertex weight $V_{\mvu}$ enters both its last edge and the joining edge. The same dependence occurs at $\mvv$. We therefore fix $V_{\mvzero}=w$ and $V_{\mvx}=w'$ and estimate the two subpaths for fixed values $V_{\mvu}=u$ and $V_{\mvv}=v$. Since $u,v$ also enter the joining-edge probability, we integrate them only after combining the three probability bounds. This requires estimates that retain both endpoint vertex weights and hold uniformly over their values. If a subpath is empty, the corresponding endpoint vertex weight of the joining edge is already fixed at $w$ or $w'$.

To avoid the higher moment $\E(V^{\theta+d/\ga})$, we treat large values of $u,v$ separately. If either vertex weight exceeds its truncation level, we bound the probability of reaching such a vertex from the corresponding original endpoint, dropping the requirements on the joining edge and the other subpath. If both vertex weights are at most their truncation levels, we use~\eqref{eq:III-one-edge}, including the bound of one. The two subpath bounds determine these levels.
Section~\ref{ssec:III-time-balls} introduces the conditional passage time probabilities and their growth bound. Section~\ref{ssec:III-self-bounding} derives a self-bounding inequality by decomposing paths at a long edge. Section~\ref{ssec:III-proof} proves Theorem~\ref{thm:III-lb}.

\subsection{Conditional passage time balls}\label{ssec:III-time-balls}
We estimate the probability of reaching a given vertex within time $t$ and the sum of these probabilities over all terminal vertices. The latter is needed when summing over the possible endpoints of the joining edge. The former is used to bound the probability of reaching any vertex outside a given ball.

Let $\mathsf P_V$ be the law of $V$. For distinct vertices $\mvu,\mvv$ and $u,v\ge1$, let $\pr_{\mvu,\mvv}^{u,v}$ be the law obtained by setting $V_{\mvu}=u$ and $V_{\mvv}=v$, with all other vertex weights and edge noises independent and unchanged. This definition applies even when $u,v$ lie outside the support of $\mathsf P_V$. Write $\E_{\mvu,\mvv}^{u,v}$ for the corresponding expectation, and $\pr_{\mvu}^u,\E_{\mvu}^u$ when only $V_{\mvu}=u$ is fixed. For $t\ge0$ and $w,w'\ge1$, define
\begin{align}\label{eq:III-Gamma}
	g_t(w,w';\mvx) & :=\pr_{\mvzero,\mvx}^{w,w'}\bigl(T(\mvzero,\mvx)\le t\bigr),\text{ for } \mvx\ne\mvzero,\quad\text{ \and }\quad
	\Gamma_t(w,w')  :=\sum_{\mvx\ne\mvzero}g_t(w,w';\mvx).
\end{align}
In the summand indexed by $\mvx$, the vertex weights fixed at $w,w'$ are those at $\mvzero,\mvx$. Integrating the second argument gives the expected ball size with the root vertex weight fixed
\begin{align*}
	1+\int\Gamma_t(w,w')\mathsf P_V(dw')=\E_{\mvzero}^w\abs{\vB_t}.
\end{align*}
For subpath time bounds $i,j\ge0$, the two spatial sums in the long-edge decomposition are $\Gamma_i(w,u)$ and $\Gamma_j(w',v)$. Their second arguments are the vertex weights at the joining edge, which are integrated together with the joining-edge probability.

The next lemma controls paths with many edges and gives the initial finite bound for the self-bounding argument.

\begin{lem}\label{lem:III-cheap-paths}
	There are constants $C,c<\infty$ such that, for $t\ge0$, integers $k\ge0$, and $w,w'\ge1$,
	\begin{align}\label{eq:III-cheap-paths}
		\sum_{\mvx\ne\mvzero}\ \sum_{\substack{\mvpi:\mvzero\to\mvx, \; \abs{\mvpi}>k}}
		\pr_{\mvzero,\mvx}^{w,w'}(W_{\mvpi}\le t)
		\le C(ww')^{d/\ga}e^{ct}2^{-k}.
	\end{align}
	The sums are over finite self-avoiding paths. In particular,
	\begin{align}\label{eq:III-initial-growth}
		\Gamma_t(w,w')\le C(ww')^{d/\ga}e^{ct}.
	\end{align}
	The constants depend only on the model parameters.
\end{lem}

\begin{proof}
	Integration by parts and~\eqref{eq:go-as} give $\E(e^{-s\go})\le1\wedge Cs^{-\theta}$ for $s>0$. As in~\eqref{eq:III-one-edge-sum}, splitting the spatial sum at radius $(uv/\gl)^{1/\ga}$ gives
	\begin{align}\label{eq:III-spatial-laplace}
		\sum_{\mvz\ne\mvzero}
		\E\exp\left(-{\gl\norm{\mvz}^\ga\go}/{(uv)}\right)
		\le C\gl^{-d/\ga}(uv)^{d/\ga},\quad \gl>0,\ u,v\ge1.
	\end{align}
	For a self-avoiding path of length $\ell$, condition on its vertex weights and use independence of the edge noises. Write the expectation over the internal vertex weights as an integral over $\ell-1$ independent copies of $V$. With these integration variables fixed, enlarge the sum over paths to all sequences of $\ell$ nonzero increments, and apply~\eqref{eq:III-spatial-laplace} to each increment. Each internal vertex contributes two factors of $V^{d/\ga}$, giving
	\begin{align*}
		\sum_{\mvx\ne\mvzero}\ \sum_{\substack{\mvpi:\mvzero\to\mvx,\;\abs{\mvpi}=\ell}}
		\E_{\mvzero,\mvx}^{w,w'}e^{-\gl W_{\mvpi}}
		\le (C\gl^{-d/\ga})^\ell(ww')^{d/\ga}
		\bigl(\E V^{2d/\ga}\bigr)^{\ell-1}.
	\end{align*}
	Since $\ga\gc>2d$, choose $\gl>0$ large so that $C\gl^{-d/\ga}\E(V^{2d/\ga})\le 1/2$. Markov's inequality gives
	\begin{align*}
		\sum_{\mvx\ne\mvzero}\ \sum_{\substack{\mvpi:\mvzero\to\mvx,\;\abs{\mvpi}>k}}
		\pr_{\mvzero,\mvx}^{w,w'}(W_{\mvpi}\le t)
		 & \le(ww')^{d/\ga}e^{\gl t}
		\sum_{\ell>k}(C\gl^{-d/\ga})^\ell
		\bigl(\E V^{2d/\ga}\bigr)^{\ell-1}                 \\
		 & \le(ww')^{d/\ga}e^{\gl t}\sum_{\ell>k}2^{-\ell}
		=(ww')^{d/\ga}e^{\gl t}2^{-k}.
	\end{align*}
	This proves~\eqref{eq:III-cheap-paths}. For each fixed pair of distinct endpoints and fixed endpoint vertex weights, the estimate with $k=0$ implies that almost surely only finitely many self-avoiding paths have cost below each integer level. Taking an integer above the direct-edge cost shows that the passage time is positive and attained. A union bound with $k=0$ then gives~\eqref{eq:III-initial-growth}.
\end{proof}

\begin{rem}\label{rem:III-percolation}
	Consider Pareto vertex weights $\pr(V>v)=v^{-\gc}$ for $v\ge1$ and Weibull edge noises $\pr(\go>t)=e^{-t^\theta}$ for $t\ge0$. Fix $t>0$ and set $R:=\norm{\mvx}$. Under $\pr_{\mvzero,\mvx}^{1,1}$, for each vertex $\mvz$ with $1\le r:=\norm{\mvz}\le R/2$, the event
	\begin{align*}
		\left\{V_{\mvz}\ge r^\ga,\ \go_{\mvzero,\mvz}\le t/2,\ \go_{\mvz,\mvx}\le(t/2)(2r/(3R))^\ga\right\}
	\end{align*}
	implies $W_{\mvzero,\mvz}+W_{\mvz,\mvx}\le t$. These events are independent for distinct $\mvz$ under $\pr_{\mvzero,\mvx}^{1,1}$, and their probabilities are bounded below by $c_tR^{-\ga\theta}r^{-\ga(\gc-\theta)}$. Since $\ga\theta>d$ and $\gc>\theta$, summing these lower bounds over $\mvz$ and using independence gives, for all sufficiently large $R$,
	\begin{align}\label{eq:III-two-edge-lb}
		g_t(1,1;\mvx)
		\ge c_tR^{-\ga\theta}\sum_{r=1}^{\lfloor R/2\rfloor}r^{d-1-\ga(\gc-\theta)}
		\ge
		\begin{cases}
			c_tR^{-(\ga\gc-d)},      & 2d<\ga\gc<\ga\theta+d, \\
			c_tR^{-\ga\theta}\log R, & \ga\gc=\ga\theta+d.
		\end{cases}
	\end{align}
	Thus, even for unit endpoint vertex weights, a bound of the form $g_t(1,1;\mvx)\le C_tR^{-\ga\theta}$ fails when $2d<\ga\gc\le\ga\theta+d$. Our proof therefore focuses on bounding the spatial sum $\Gamma_t$ without requiring a pointwise decay bound of order $\norm{\mvx}^{-\ga\theta}$ for $g_t$.
\end{rem}

For unit endpoint weights,~\eqref{eq:III-initial-growth} gives $\Gamma_t(1,1)\le Ce^{ct}$. We use the sum of the two subpath costs to improve this time dependence.
Choose
\begin{align}\label{eq:III-p-q}
	\max\{d,2d\theta/\gc\}<p<\ga\theta,\text{ and let } q_p:=1/\gD(p)\in(0,1).
\end{align}
Such a $p$ exists by~\eqref{eq:III-time-param}. Then $(d/p)2^{1-q_p}=1$. The inequality $p>2d\theta/\gc$ is used in the vertex-weight integrals, while $p<\ga\theta$ gives the strict inequality needed to close the growth estimate.

To motivate the choice of growth function, consider first $V\equiv1$ and a path of cost at most $t$. Suppose the two subpaths have time budgets $s$ and $t-s$, and their expected ball sizes are bounded by $e^{\varphi(s)}$ and $e^{\varphi(t-s)}$. Ignoring polynomial factors from the long-edge decomposition, the resulting bound for this division of time has the form
\begin{align*}
	1\wedge\bigl(e^{\varphi(s)+\varphi(t-s)}\norm{\mvx}^{-\ga\theta}\bigr).
\end{align*}
Summing over $\mvx$ as in~\eqref{eq:III-one-edge-sum} gives the exponential factor $\exp\{d(\varphi(s)+\varphi(t-s))/(\ga\theta)\}$. For $\varphi(t)=C_0t^{q_p}$, concavity gives
\begin{align*}
	\frac d{\ga\theta}\max_{0\le s\le t}\{\varphi(s)+\varphi(t-s)\}
	=\frac p{\ga\theta}\varphi(t)<\varphi(t),\quad t>0.
\end{align*}
Giving both subpaths time $t$ would yield the factor $2d/(\ga\theta)\ge1$ in place of $p/(\ga\theta)<1$. The division of the time budget is therefore needed to decrease the coefficient of $\varphi$.

For general vertex weights, we incorporate the factor $w^\theta$ in~\eqref{eq:III-one-edge} by a shift $r_w$ satisfying $\varphi(r_w)=\theta\log w$. We use the normalization $d/p$ so that the growth exponent for unit endpoint vertex weights is $\varphi(t)$. For $C_0>0$ to be chosen, define
\begin{align}\label{eq:III-phi-def}
	\varphi(t)   & :=C_0\cdot t^{q_p},\quad r_w=\varphi^{-1}(\theta\log w),\notag \\
	\Phi_t(w,w') & :=\frac d p\cdot \max_{0\le s\le t}
	\{\varphi(r_w+s)+\varphi(r_{w'}+t-s)\},\quad t\ge0.
\end{align}
The maximum accounts for all divisions of the time budget between the two subpaths, and the shifts account for their endpoint vertex weights. For unit endpoint vertex weights, $\Phi_t(1,1)=\varphi(t)$. 

\begin{thm}\label{thm:III-growth}
	For $C_0$ sufficiently large, uniformly over real $t\ge1$ and $w,w'\ge1$,
	\begin{align}\label{eq:III-growth}
		\Gamma_t(w,w')\le e^{\Phi_t(w,w')}.
	\end{align}
	Moreover, for $t\ge1$ and $R\ge2$,
	\begin{align}\label{eq:III-fpt-tail}
		\pr\bigl(\exists~\mvx:\norm{\mvx}\ge R,\ T(\mvzero,\mvx)\le t\bigr)
		\le Ce^{-t}
		+C(1+\log R)^2\exp\{C(1+t)^{q_p}\}R^{-d(\ga\theta/p-1)}.
	\end{align}
	The constants may depend on $p$ and the model parameters.
\end{thm}

The first bound is used in the long-edge decomposition. The resulting pointwise estimate for paths with at most $k$ edges, together with the estimate for longer paths, gives~\eqref{eq:III-fpt-tail}.\smallskip

\noindent\textbf{Deterministic profile estimates.} We record the properties of $\Phi_t$ used in the vertex-weight integrals and in the self-bounding inequality. For fixed $s\ge0$, the function
\begin{align*}
	a\mapsto\varphi(\varphi^{-1}(a)+s)=\bigl(a^{1/q_p}+\varphi(s)^{1/q_p}\bigr)^{q_p}
\end{align*}
is nondecreasing, convex, and $1$-Lipschitz on $[0,\infty)$. Thus $(a,b)\mapsto\Phi_t(e^{a/\theta},e^{b/\theta})$ is convex and nondecreasing, and is $d/p$-Lipschitz in each variable. These properties, concavity of $\varphi$, and $(d/p)2^{1-q_p}=1$ give
\begin{align}\label{eq:III-phi-bounds}
\begin{split}
    \max\left\{\varphi(t),\frac{\theta d}{p}\log(ww')\right\}
	& \le\Phi_t(w,w')\le\frac{\theta d}{p}\log(ww')+\varphi(t),\\
	\frac d p(\varphi(r_w+i)+\varphi(r_{w'}+j))
	& \le\Phi_{i+j}(w,w'),\quad i,j\ge0,\\
	\text{ and } \Phi_i(w,1) & \le\varphi(r_w+i).
    \end{split}
\end{align}
For the last inequality, concavity gives $\Phi_i(w,1)\le(2d/p)\varphi((r_w+i)/2)=\varphi(r_w+i)$. If the second endpoint vertex weight is $e^{\varphi(r_w+i)/\theta}$, the maximizing split is $s=i$, and
\begin{align}\label{eq:III-phi-eq}
	\Phi_i\bigl(w,e^{\varphi(r_w+i)/\theta}\bigr)=\frac{2d}{p}\varphi(r_w+i).
\end{align}
This identity specifies the vertex-weight scale used in the truncation argument. Assuming~\eqref{eq:III-growth} at time $i\ge1$, the tail bound~\eqref{eq:V-as} and the coordinatewise Lipschitz estimate give
\begin{align*}
	\int_{\{u:\,\varphi(r_w+i)\le\theta\log u<\varphi(r_w+i)+1\}}
	\Gamma_i(w,u)\mathsf P_V(du)
	\le C\exp\left\{\left(\frac{2d}{p}-\frac\gc\theta\right)\varphi(r_w+i)\right\}\le C.
\end{align*}
The integral is the expected number of vertices other than the root reached by time $i$ whose vertex weights lie in this interval. If $w=1$, the upper bound in the first line of~\eqref{eq:III-phi-bounds} would give the exponent $(1+d/p-\gc/\theta)\varphi(i)$, which may be positive. The joint dependence on both endpoint vertex weights in $\Phi_i$ is therefore needed in this integral.

For the weight integrals we also need the following deterministic envelope. Put $\eta:=\gc/\theta-d/p>0$ and $a_+:=\max\{a,0\}$. For $i\ge0$, $w\ge1$, and $z\ge0$,
\begin{align}\label{eq:III-H}
 \Phi_i(w,e^{z/\theta})-\frac\gc\theta z
 \le(\varphi(r_w+i)-z)_+-\eta(z-\varphi(r_w+i))_+.
\end{align}
Indeed, the left-hand side is convex in $z$, is at most $\varphi(r_w+i)$ at $z=0$, and equals $(2d/p-\gc/\theta)\varphi(r_w+i)\le0$ at $z=\varphi(r_w+i)$ by~\eqref{eq:III-phi-eq}. Convex interpolation bounds it by $\varphi(r_w+i)-z$ between these two points. Above the second point, the coordinatewise Lipschitz bound makes each increment over an interval of length $a$ at most $-\eta a$. This proves the envelope. The inequality $p>2d\theta/\gc$ is used in the nonpositive value at the truncation scale.

\subsection{The self-bounding inequality}\label{ssec:III-self-bounding}

Given a path of cost at most $n$, where $n\in\dN$, we assign its two subpaths integer time bounds $i,j\in\{1,\ldots,n\}$ with $i+j=n+1$.
To sum over the location of a subpath endpoint at the joining edge and then integrate its vertex weight, define
\begin{align}\label{eq:III-measure}
	\mu_i^w(du):=\gd_w(du)+\Gamma_i(w,u)\mathsf P_V(du).
\end{align}
For every Borel set $D\subseteq[1,\infty)$, Tonelli's theorem gives
\begin{align*}
	\mu_i^w(D)=\E_{\mvzero}^w\#\{\mvz:T(\mvzero,\mvz)\le i,\ V_{\mvz}\in D\}.
\end{align*}
Thus $\mu_i^w$ is the expected counting measure of vertex weights in the passage time ball. Here $\gd_w$ denotes the Dirac probability measure at $w$. This term accounts for the root, including the case of an empty subpath in the long-edge decomposition. Let $g_n^{(k)}(w,w';\mvx)$ be the probability under $\pr_{\mvzero,\mvx}^{w,w'}$ that a self-avoiding path from $\mvzero$ to $\mvx$ has cost at most $n$ and at most $k$ edges.

\begin{figure}[!htbp]
\centering
\begin{tikzpicture}[x=.96cm,y=.96cm,font=\footnotesize,line cap=round,line join=round,
    walk/.style={draw=blue!57!cyan!78!black,line width=1.1pt}]
\coordinate (O) at (0,0);
\coordinate (U) at (2.95,0);
\coordinate (V) at (7.95,0);
\coordinate (X) at (10.9,0);
\draw[walk] (O) -- (.38,.13) -- (.79,.04) -- (1.16,.28) -- (1.51,.21) -- (1.98,-.02) -- (2.36,.12) -- (2.67,.16) -- (U);
\draw[walk] (V) -- (8.37,.15) -- (8.72,.08) -- (9.12,.29) -- (9.46,.13) -- (9.81,.19) -- (10.21,-.02) -- (10.57,.13) -- (X);
\draw[red!72!black,line width=1.5pt] (U) .. controls (4.1,1.02) and (6.8,1.02) .. (V);
\foreach \P in {O,X} \fill (\P) circle (1.55pt);
\foreach \P in {U,V} \fill[red!72!black] (\P) circle (1.8pt);
\node[below=2pt] at (O) {$\mvzero$};
\node[below=2pt] at (U) {$\mvu$};
\node[below=2pt] at (V) {$\mvv$};
\node[below=2pt] at (X) {$\mvx$};
\node at (1.475,.72) {$T(\mvzero,\mvu)\le i$};
\node at (9.425,.72) {$T(\mvv,\mvx)\le j$};
\node at (5.45,.1) {$i+j=n+1$};
\end{tikzpicture}
\caption{Splitting a self-avoiding path of cost at most $n$ and at most $k$ edges. The red edge has length at least $\norm{\mvx}/k$. The two blue subpaths are vertex-disjoint. The time bounds also apply when either subpath is empty.}
\label{fig:III-long-edge}
\end{figure}
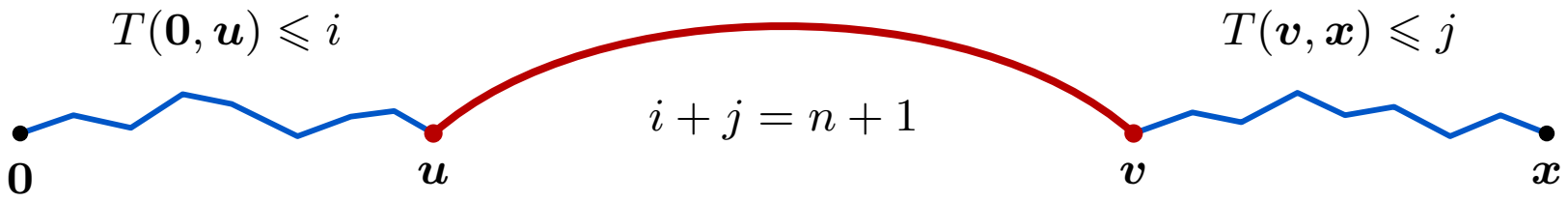

The next lemma bounds $g_n^{(k)}$ under the proposed growth bound and then sums over $\mvx$ to obtain a new bound for $\Gamma_n$, after the contribution of paths with more than $k$ edges is added. The exponent $h$ determines the spatial decay; its range ensures both spatial summability and integrability of the vertex weights. We use $h=\theta d/p$ in Regime III and keep $h$ fixed at the boundary $\ga\theta=2d$.
Figure~\ref{fig:III-long-edge} shows the decomposition used in the proof of Lemma~\ref{lem:III-self-bounding}.

\begin{lem}[Self-bounding estimate]\label{lem:III-self-bounding}
	Fix integers $n,k\ge1$ and a coefficient $C_0>0$. Suppose that~\eqref{eq:III-growth} holds with this coefficient at each integer time $1,\ldots,n$ for all $w,w'\ge1$. Choose
	\begin{align}\label{eq:III-h}
		\frac d\ga<h<\min\{\theta,\gc-\theta d/p\}.
	\end{align}
	Write $a_+:=\max\{a,0\}$ for the positive part of a real number $a$. For $\mvx\ne\mvzero$, define
	\begin{align}\label{eq:III-L}
		L:=\log\frac{\norm{\mvx}^{\ga\theta}}
		       {C_{\go}n^\theta k^{\ga\theta}}.
	\end{align}
	Then
	\begin{align}\label{eq:III-point}
		g_n^{(k)}(w,w';\mvx)
		 & \le Cn(1+L_+)^2
		\exp\left\{\frac{hp}{\theta d}\Phi_{n+1}(w,w')-\frac h\theta L\right\}, \\
		\sum_{\mvx\ne\mvzero}g_n^{(k)}(w,w';\mvx)
		 & \le Cn^{1+d/\ga}k^d(1+\Phi_{n+1}(w,w'))^2
		e^{p\Phi_{n+1}(w,w')/(\ga\theta)}.\label{eq:III-sum}
	\end{align}
\end{lem}
The constants in Lemma~\ref{lem:III-self-bounding} are independent of $C_0$. For fixed model parameters,
they can be chosen uniformly over admissible $p,h$ whenever
$p-d$, $\ga h-d$, $\theta-h$, and
$\gc-\theta d/p-h$ are bounded below by a fixed positive constant.
The right-hand side of~\eqref{eq:III-point} has spatial factor $\norm{\mvx}^{-\ga h}$ up to a logarithmic factor. Taking the minimum with one before summation gives the coefficient
\begin{align*}
	\frac d{\ga h}\frac{hp}{\theta d}=\frac p{\ga\theta}<1
\end{align*}
in~\eqref{eq:III-sum}. The cancellation of $h$ allows us to keep the spatial decay uniform as $p\uparrow2d$ in the boundary argument.

\begin{proof}[Proof of Lemma~\ref{lem:III-self-bounding}]
We enlarge $C_{\go}$ to at least one. This preserves~\eqref{eq:go-as} and makes the spatial cutoff $R_*$ below at least one.
	First restrict paths to a finite box $\gL$ containing $\mvzero,\mvx$. On the event defining $g_n^{(k)}$, choose a self-avoiding path of cost at most $n$ and at most $k$ edges, and an edge $\la\mvu\mvv\ra$ of length at least $\norm{\mvx}/k$. If the subpath from $\mvzero$ to $\mvu$ has cost $s$, set $i=\lfloor s\rfloor+1$ and $j=n+1-i$. Since the joining edge has positive cost, $s<n$ and the other subpath has cost at most $n-s\le j$. Thus the two vertex-disjoint subpaths have costs at most $i,j$, where $1\le i,j\le n$ and $i+j=n+1$.

	For each such pair $i,j$, take deterministic truncation levels $c_1,c_2\ge1$ and set
	\begin{align}\label{eq:III-bridge-terms}
		\fI_{i,j}:=\int_{[1,c_2]}\int_{[1,c_1]}
		(1\wedge(uv)^\theta e^{-L})\mu_i^w(du)\mu_j^{w'}(dv).
	\end{align}
	If $V_{\mvu}>c_1$, we retain only the subpath from $\mvzero$ to $\mvu$, which avoids $\mvx$. The probability of the corresponding event is bounded by
	\begin{align*}
		\pr_{\mvzero,\mvx}^{w,w'}\bigl(\exists~\mvu\in\gL\setminus\{\mvx\}:
		T_{\gL\setminus\{\mvx\}}(\mvzero,\mvu)\le i,V_{\mvu}>c_1\bigr) 
        \le\E_{\mvzero}^w\#\{\mvu:T(\mvzero,\mvu)\le i,V_{\mvu}>c_1\}=\mu_i^w((c_1,\infty)).
	\end{align*}
	The event on the left does not depend on $V_{\mvx}$. The case $V_{\mvv}>c_2$ gives $\mu_j^{w'}((c_2,\infty))$.

	For the case $V_{\mvu}\le c_1$ and $V_{\mvv}\le c_2$, first fix a pair $\mvu,\mvv$ with $\norm{\mvu-\mvv}\ge\norm{\mvx}/k$ such that $\mvzero,\mvu,\mvv,\mvx$ are distinct. Set their vertex weights to $w,u,v,w'$, respectively, and denote the resulting product law by $\pr^*$. Define
	\begin{align*}
		\cA_i:=\{T_{\gL\setminus\{\mvx,\mvv\}}(\mvzero,\mvu)\le i\},\quad
		\cB_j:=\{T_{\gL\setminus\{\mvzero,\mvu\}}(\mvx,\mvv)\le j\}.
	\end{align*}

	Under $\pr^*$, the remaining vertex weights and edge noises form a finite product space. A certificate for $\cA_i$ reveals the unpinned vertex weights on one witnessing path and its traversed edge noises; these values alone certify its cost bound. The second subpath gives a certificate for $\cB_j$ on disjoint coordinates, because the original path is self-avoiding and all four endpoint weights are pinned. Thus the disjoint occurrence $\cA_i\circ\cB_j$ holds. Neither event uses the joining-edge noise, so this disjoint occurrence is independent of that noise under $\pr^*$. Since $\cA_i$ avoids $\mvx,\mvv$, its probability is unchanged when the original laws at those vertices are restored; dropping the avoidance restriction then increases it to at most $g_i(w,u;\mvu)$. The same argument applies to $\cB_j$. The BKR inequality for measurable events in product spaces~\cite{AGH2018}, together with~\eqref{eq:III-one-edge}, therefore gives
	\begin{align*}
		\pr^*\bigl((\cA_i\circ\cB_j)\cap\{W_{\mvu,\mvv}\le n\}\bigr)
		 & =\pr^*(\cA_i\circ\cB_j)\pr^*(W_{\mvu,\mvv}\le n)                \\
		 & \le(1\wedge(uv)^\theta e^{-L})\pr^*(\cA_i)\pr^*(\cB_j)          \\
		 & \le(1\wedge(uv)^\theta e^{-L})g_i(w,u;\mvu)g_j(w',v;\mvv-\mvx).
	\end{align*}
	If $\mvu=\mvzero$, the first subpath is empty and $u=w$; if $\mvv=\mvx$, the second is empty and $v=w'$. These cases contribute the respective Dirac masses in~\eqref{eq:III-measure}. No other coincidences are possible on a self-avoiding path. Integrating $u,v$ and summing over the two endpoint locations gives the upper bound $\fI_{i,j}$. Summing over the time budgets and letting $\gL$ increase to $\dZ^d$ yields
	\begin{align}\label{eq:III-split}
		g_n^{(k)}(w,w';\mvx)\le\sum_{\substack{i+j=n+1,\ 1\le i,j\le n}}
		\{\fI_{i,j}+\mu_i^w((c_1,\infty))+\mu_j^{w'}((c_2,\infty))\}.
	\end{align}

	We now choose the truncation levels. By~\eqref{eq:III-phi-eq}, the expected counts in unit intervals of $\theta\log V$ starting at $\varphi(r_w+i)$ and $\varphi(r_{w'}+j)$ are bounded under the assumed growth estimate. For $L\ge\varphi(r_w+i)+\varphi(r_{w'}+j)$, put $\gd:=L-\varphi(r_w+i)-\varphi(r_{w'}+j)$ and set
	\begin{align}\label{eq:III-caps}
		c_1:=e^{(\varphi(r_w+i)+\gd)/\theta},\quad
		c_2:=e^{(\varphi(r_{w'}+j)+\gd)/\theta}.
	\end{align}
	Here $c_1$ truncates the vertex weight $u$ reached from $\mvzero$, and $c_2$ truncates $v$ reached from $\mvx$. Each logarithmic level exceeds its corresponding scale by $\gd$. The identities
	\begin{align*}
		c_1^\theta e^{\varphi(r_{w'}+j)}e^{-L}
		=c_2^\theta e^{\varphi(r_w+i)}e^{-L}=1
	\end{align*}
	place the joining-edge bound at one when one vertex weight is at its truncation level and the other is at its corresponding scale.

	Define $\eta:=\gc/\theta-d/p$ and apply the deterministic envelope~\eqref{eq:III-H}.
	For $z\ge0$, let $I_z=[e^{z/\theta},e^{(z+1)/\theta})$. The tail bound gives $\mathsf P_V(I_z)\le Ce^{-\gc z/\theta}$. Using the assumed growth bound and the Lipschitz estimate, we obtain
	\begin{align*}
		\int_{I_z}\Gamma_i(w,u)\mathsf P_V(du)\le C\exp\{\Phi_i(w,e^{z/\theta})-\gc z/\theta\}.
	\end{align*}
	Combining~\eqref{eq:III-H} with the contribution of the Dirac mass gives
	\begin{align*}
		\mu_i^w(I_z)
		\le C\exp\{(\varphi(r_w+i)-z)_+-\eta(z-\varphi(r_w+i))_+\}.
	\end{align*}
	For the Dirac mass, use $z\le\theta\log w\le\varphi(r_w+i)$ whenever $w\in I_z$. The same estimate holds for $\mu_j^{w'}$, with $\varphi(r_{w'}+j)$ in place of $\varphi(r_w+i)$.

	The two truncation levels ensure that the following inequality applies to every pair of logarithmic weight intervals in $\fI_{i,j}$. For $\gd\ge0$ and real $x,y\le\gd$, either $x,y\ge0$ or $x_++y_+\le\gd$. Thus
	\begin{align*}
		 & (-x)_++(-y)_+-\eta(x_++y_+)+\min\{0,x+y-\gd\} \\
		 & \qquad=-\eta(x_++y_+)-(\gd-x_+-y_+)_+
		\le-\min\{1,\eta\}\gd.
	\end{align*}
	Apply this with $x=a-\varphi(r_w+i)$ and $y=b-\varphi(r_{w'}+j)$. Partitioning the two truncated vertex-weight intervals into their intersections with $I_a,I_b$ gives
	\begin{align*}
		\fI_{i,j}
		 & \le e^2\sum_{a=0}^{\lfloor\theta\log c_1\rfloor}
		\sum_{b=0}^{\lfloor\theta\log c_2\rfloor}
		(1\wedge e^{a+b-L})\mu_i^w(I_a)\mu_j^{w'}(I_b)      
        \le C(1+L)^2e^{-\min\{1,\eta\}\gd}.
	\end{align*}
	The partition includes the truncation endpoints. For the tails,
	\begin{align*}
		\mu_i^w((c_1,\infty))
		 & \le\sum_{a\ge0}\mu_i^w(I_{\theta\log c_1+a})
		\le C\sum_{a\ge0}e^{-\eta(\gd+a)}
		\le Ce^{-\eta\gd}.
	\end{align*}
	The same estimate holds for $\mu_j^{w'}((c_2,\infty))$. Since $h/\theta<\min\{1,\eta\}$, we obtain
	\begin{align}\label{eq:III-integral-bound}
		\fI_{i,j}+\mu_i^w((c_1,\infty))+\mu_j^{w'}((c_2,\infty))
		\le C(1+L)^2
		e^{-(h/\theta)(L-\varphi(r_w+i)-\varphi(r_{w'}+j))}.
	\end{align}

	By~\eqref{eq:III-phi-bounds}, the sum of the two values of $\varphi$ is at most $(p/d)\Phi_{n+1}(w,w')$. Thus~\eqref{eq:III-split} proves~\eqref{eq:III-point} when $L\ge(p/d)\Phi_{n+1}(w,w')$. Below this value its exponential factor is at least one, so $g_n^{(k)}\le1$ gives the same conclusion.

	To sum over the terminal location, set
	\begin{align*}
		R_*:=k\bigl(C_{\go}n^\theta e^{(p/d)\Phi_{n+1}(w,w')}\bigr)^{1/(\ga\theta)}.
	\end{align*}
	Use $g_n^{(k)}\le1$ inside the ball of radius $R_*$ and~\eqref{eq:III-point} on the shells with radii $2^\ell R_*$. Since $\ga h>d$,
	\begin{align*}
		\sum_{\mvx\ne\mvzero}g_n^{(k)}(w,w';\mvx)
		 & \le CR_*^d
		+CnR_*^d\sum_{\ell\ge0}(1+\Phi_{n+1}(w,w')+\ell)^2
		                                           2^{-\ell(\ga h-d)} \\
		 & \le CnR_*^d(1+\Phi_{n+1}(w,w'))^2.
	\end{align*}
This proves~\eqref{eq:III-sum}. Uniformity uses only $e^{d/p}\le e$, the weight-tail factor $(1-e^{-\eta})^{-1}$, and the shell sum $\sum_{\ell\ge0}(1+\ell)^2 2^{-\ell(\ga h-d)}$, all bounded under the stated margins.
\end{proof}

\subsection{Proof of Theorem~\ref{thm:III-growth}}\label{ssec:III-proof}

The two integer time budgets in Lemma~\ref{lem:III-self-bounding} can equal $n$, so an induction on $n$ would not apply directly. Instead, we start from the exponential bound of Lemma~\ref{lem:III-cheap-paths} on a finite time interval and use the factor $p/(\ga\theta)<1$ to decrease the coefficient of $\varphi$ until it is independent of that interval.

\begin{proof}[Proof of Theorem~\ref{thm:III-growth}]
Write $\Phi_t^A$ for the function in~\eqref{eq:III-phi-def} with $C_0=A$, including the dependence of the shifts on $A$. The formula for $\varphi(\varphi^{-1}(a)+s)$ shows that $\Phi_t^A$ is nondecreasing in $A$ and that
\begin{align}\label{eq:III-coefficient-scaling}
	\Phi_t^{\gl A}(w,w') & \ge\gl\Phi_t^A(w,w'),\quad 0<\gl\le1,\notag \\
	\Phi_{n+1}^A(w,w')   & \le(1+1/n)^{q_p}\Phi_n^A(w,w'),\quad n\ge1.
\end{align}
	Fix an integer $N\ge1$. By~\eqref{eq:III-phi-bounds},
	\begin{align*}
		\Phi_n^A(w,w')-\frac d\ga\log(ww')
		\ge\left(1-\frac p{\ga\theta}\right)An^{q_p}.
	\end{align*}
	Together with~\eqref{eq:III-initial-growth}, this shows that, for sufficiently large $A$, the bounds $\Gamma_n(w,w')\le e^{\Phi_n^A(w,w')}$ hold simultaneously for $1\le n\le N$ and all $w,w'\ge1$. Fix such a coefficient $A$. We show that whenever $A\ge C_0$ for a suitable $C_0$ independent of $N$, the bounds also hold with a smaller coefficient $\rho A$, where $0<\rho<1$.

	Take $h=\theta d/p$, which satisfies~\eqref{eq:III-h}, and $k=\lceil C_1(1+n)\rceil$. Choose $C_1$ sufficiently large in Lemma~\ref{lem:III-cheap-paths}. Lemma~\ref{lem:III-self-bounding} then gives
	\begin{align}\label{eq:III-self-bounding}
		\Gamma_n(w,w')
		 & \le C(ww')^{d/\ga}e^{-n}
		+C(1+n)^C(1+\Phi_{n+1}^A(w,w'))^2
		e^{p\Phi_{n+1}^A(w,w')/(\ga\theta)}.
	\end{align}
	This bound holds for every $1\le n\le N$. The occurrence of $\Phi_{n+1}^A$ is due to rounding the two time budgets; the assumed bounds are used only at times at most $n$.

	Choose $\rho\in(p/(\ga\theta),1)$ and then $n_0$ so large that
	\begin{align*}
		\frac p{\ga\theta}(1+1/n_0)^{q_p}<\rho.
	\end{align*}
	For $n\ge n_0$,~\eqref{eq:III-coefficient-scaling} bounds the exponent in the second term of~\eqref{eq:III-self-bounding} by $(p/(\ga\theta))(1+1/n_0)^{q_p}\Phi_n^A(w,w')$. Since $\Phi_n^A(w,w')\ge An^{q_p}$ and $\Phi_{n+1}^A(w,w')\le2\Phi_n^A(w,w')$,
	\begin{align*}
		 & \frac{\log(2C)+C\log(1+n)+2\log(1+2\Phi_n^A(w,w'))}
		   {\Phi_n^A(w,w')}
		\le\frac{C_{q_p}}{A}
		+\sup_{z\ge A}\frac{2\log(1+2z)}z
		\to0
		\text{ as }A\to\infty.
	\end{align*}
	For $A$ sufficiently large, uniformly in $n,w,w'$, this ratio is smaller than $\rho-(p/(\ga\theta))(1+1/n_0)^{q_p}$. The second term is therefore at most $\tfrac12e^{\rho\Phi_n^A(w,w')}$. The first term is bounded in the same way using
	\begin{align*}
		\rho\Phi_n^A(w,w')-\frac d\ga\log(ww')
		\ge\left(\rho-\frac p{\ga\theta}\right)An^{q_p}.
	\end{align*}
	For $1\le n<n_0$, this inequality and~\eqref{eq:III-initial-growth} give $\Gamma_n(w,w')\le e^{\rho\Phi_n^A(w,w')}$ once $A\ge C_0$, with $C_0$ independent of $N$. Thus
	\begin{align*}
		\Gamma_n(w,w')\le e^{\rho\Phi_n^A(w,w')}
		\le e^{\Phi_n^{\rho A}(w,w')},\quad 1\le n\le N.
	\end{align*}
	Iterating the reduction until the coefficient first becomes at most $C_0$ gives a coefficient in $(\rho C_0,C_0]$ for which all the bounds on $1\le n\le N$ hold. By monotonicity in the coefficient, the bounds also hold with $C_0$. 
    Since this coefficient is independent of $N$, the bound holds at every integer time. Denote this coefficient by $A_*$. Replacing $A_*$ by $2^{q_p}A_*$ divides each shift $r_w$ by two. Substituting $s=2u$ in~\eqref{eq:III-phi-def} therefore gives $\Phi_{2t}^{A_*}(w,w')=\Phi_t^{2^{q_p}A_*}(w,w')$. For $t\ge1$, monotonicity in time and $\lceil t\rceil\le2t$ give
\begin{align*}
	\Gamma_t(w,w')
	\le\Gamma_{\lceil t\rceil}(w,w')
	\le e^{\Phi_{2t}^{A_*}(w,w')}
	=e^{\Phi_t^{2^{q_p}A_*}(w,w')}.
\end{align*}
By monotonicity in the coefficient,~\eqref{eq:III-growth} holds for every $C_0\ge2^{q_p}A_*$.

	For the spatial estimate, set $n=\lceil t\rceil$ and $k=\lceil C_1(1+n)\rceil$. Averaging~\eqref{eq:III-cheap-paths} over the endpoint vertex weights bounds the probability of a path from the origin with more than $k$ edges and cost at most $n$ by $Ce^{-n}$. For the remaining paths,~\eqref{eq:III-point}, with $h=\theta d/p$, and~\eqref{eq:III-phi-bounds} give
	\begin{align*}
		g_n^{(k)}(w,w';\mvx)
		\le Cn^{1+h}k^{\ga h}(1+\log\norm{\mvx})^2
		(ww')^h e^{\varphi(n+1)}\norm{\mvx}^{-\ga h}.
	\end{align*}
	Since $h<\gc$ and $\ga h>d$, averaging and summing over $\norm{\mvx}\ge R$ yields
	\begin{align*}
		 & \pr\bigl(\exists~\mvx:\norm{\mvx}\ge R,\ T(\mvzero,\mvx)\le t\bigr)\le Ce^{-n}
		+Cn^{1+h}k^{\ga h}(\E V^h)^2
		(1+\log R)^2e^{\varphi(n+1)}R^{-(\ga h-d)}.
	\end{align*}
	Absorbing the polynomial in $n$ into $\exp\{C(1+t)^{q_p}\}$ proves~\eqref{eq:III-fpt-tail}.
\end{proof}

\begin{proof}[Proof of Theorem~\ref{thm:III-lb}]
	It suffices to consider $0<\eps<\gD(\ga\theta)$. Choose $p$ in~\eqref{eq:III-p-q} so close to $\ga\theta$ that $\gD(p)>\gD(\ga\theta)-\eps/2$. For $R_\ell=2^\ell$ and $t_\ell=(\log R_\ell)^{\gD(\ga\theta)-\eps/2}$,
	\begin{align*}
		(1+t_\ell)^{q_p}=O\bigl(\ell^{(\gD(\ga\theta)-\eps/2)/\gD(p)}\bigr)=o(\ell).
	\end{align*}
	The right side of~\eqref{eq:III-fpt-tail} is summable in $\ell$. Borel--Cantelli gives, almost surely, $T(\mvzero,\mvx)>t_\ell$ for all $\norm{\mvx}\ge R_\ell$ and all sufficiently large $\ell$. Since $(\log R_{\ell+1})^{\gD(\ga\theta)-\eps}=o(t_\ell)$, dyadic interpolation proves the assertion. The comparison with $V\vee1$ transfers it to the original vertex weights.
\end{proof}

\begin{proof}[Proof of Corollary~\ref{cor:diameter-III}]
	Fix $\eps>0$ and choose $\eta\in(0,\gD(\ga\theta))$ such that
	\begin{align*}
		\frac{1}{\gD(\ga\theta)-\eta}
		<\frac{1}{\gD(\ga\theta)}+\eps.
	\end{align*}
	By Theorem~\ref{thm:III-lb}, there exist a constant $c_\eta>0$ and an almost surely finite random radius $r_\eta\ge2$ such that
	\begin{align*}
		T(\mvzero,\mvx)
		\ge c_\eta(\log\norm{\mvx})^{\gD(\ga\theta)-\eta},
		\quad \norm{\mvx}\ge r_\eta.
	\end{align*}
	Hence, $\vD_t\le2\max\bigl\{ r_\eta,\, \exp\{(t/c_\eta)^{1/(\gD(\ga\theta)-\eta)}\} \bigr\},$ which proves~\eqref{eq:diameter-III-upper}.

	For the lower bound, it suffices to consider $0<\eps<1/\gD(\ga\theta)$. Set $b:=1/\gD(\ga\theta)-\eps$ and choose $\eta>0$ such that $b(\gD(\ga\theta)+\eta)<1$. Here the imported upper-bound input is the Regime~III binary construction of~\cite[Theorem~3.3]{CDK26upper}. It uses a fixed threshold $a>0$ with $\pr(V>a)>0$, the logarithmic lower tail of $\go$, and its positive moment. Restricting the intermediate choices to vertices with $V>a$ supplies the required positive density. So no matching lower bound on the upper tail of $V$ is needed for this diameter corollary. This construction gives $\pr\bigl(T(\mvzero,n\mve_1)> (\log n)^{\gD(\ga\theta)+\eta}\bigr)\to0$. For $n_t:=\lceil\exp(t^b)\rceil$,
	\begin{align*}
		(\log n_t)^{\gD(\ga\theta)+\eta}
		=t^{b(\gD(\ga\theta)+\eta)}(1+o(1))=o(t).
	\end{align*}
	Since $\mvzero\in\vB_t$,
	\begin{align*}
		\pr\bigl(\vD_t<\exp(t^b)\bigr)
		\le\pr\bigl(T(\mvzero,n_t\mve_1)>t\bigr)\to0.
	\end{align*}
	Combining this with~\eqref{eq:diameter-III-upper} proves~\eqref{eq:diameter-III-window} and~\eqref{eq:diameter-III-limit}.
\end{proof}

\begin{cor}[Chemical-distance lower bound]\label{cor:III-chemical-distance}
	Assume~\eqref{eq:V-as}--\eqref{eq:go-as}, $d<\ga\theta<2d$ and $\ga\gc>2d$. For fixed $b>0$, let $G_b$ contain the edges with $W_e\le b$. For every $\eps>0$, there is a deterministic $c_{\eps,b}>0$ such that, almost surely,
	\begin{align*}
		d_{G_b}(\mvzero,\mvx)\ge c_{\eps,b}
		                         (\log\norm{\mvx})^{\gD(\ga\theta)-\eps}
	\end{align*}
	for all sufficiently distant $\mvx$. Disconnected vertices have chemical distance $\infty$.
\end{cor}

\begin{proof}
	Every path of $k$ edges in $G_b$ has cost at most $bk$, so $T(\mvzero,\mvx)\le b\,d_{G_b}(\mvzero,\mvx)$. Apply Theorem~\ref{thm:III-lb}.
\end{proof}


\section{Lower bounds in Regimes IV and V}\label{sec:IV-V-LB}

We return to the original vertex weights. In both regimes we estimate the probability that a path from $\mvzero$ reaches distance at least $R$ by time $cR^\gd$. We first explain the choice of $\gd$.

Consider two boxes of side length $R$ at distance $R$ from each other. For this heuristic, assume~\eqref{eq:log-tail-assumptions}. The number of edges joining the boxes is of order $R^{2d}$, so the minimum edge noise is $R^{-2d/\theta+o_{\pr}(1)}$. If we choose a minimizing edge using only the noises, its endpoint weights have their original law. We may also choose a vertex of maximum weight in each box using only the vertex weights. Each maximum is $R^{d/\gc+o_{\pr}(1)}$, and the noise on the edge joining the two vertices has its original law. The two choices give edge costs
\begin{align*}
 R^{\ga-2d/\theta+o_{\pr}(1)} \text{ and } R^{\ga-2d/\gc+o_{\pr}(1)}.
\end{align*}
Write $\gd_*:=\ga-2q=\ga-2d/(\gc\wedge\theta)$ for the smaller exponent. In Regime~IV, $0<\gd_*<1$, which suggests taking $\gd=\gd_*-\eps$ for $0<\eps<\gd_*$. In Regime~V, $\gd_*>1$. Under~\eqref{eq:upper-moment-assumption}, paths consisting of short steps give a linear upper bound in probability~\cite[Section~12]{CDK26upper}. Therefore, we take $\gd=1$.

For the lower bounds we use the tail estimates in~\eqref{eq:gth-input} with an exponent $\gth$ such that
\begin{align}\label{eq:IV-delta}
 0<\gd\le1,\qquad \gk:=(\ga-\gd)\gth-2d>0.
\end{align}
Indeed, by~\eqref{eq:one-edge-sum},
\begin{align*}
 &\pr\big(\exists\,\mvu\in B_\infty(\mvzero,3R),\ \mvv\in\dZ^d: \norm{\mvu-\mvv}\ge R,\ W_{\mvu,\mvv}\le R^\gd\big)\\
 &\qquad\le C R^d R^{\gd\gth}R^{d-\ga\gth}=C R^{-\gk}.
\end{align*}
In Regime~III the corresponding bound at time one with $\gth=\theta$ is $CR^{2d-\ga\theta}$, which does not tend to zero. In Regimes~IV and~V we have $\gd<\gd_*$. Under~\eqref{eq:V-as}--\eqref{eq:go-as}, Lemma~\ref{lem:tail-moments} allows us to take $\gth=\theta$ if $\gc>\theta$ and $\gth$ sufficiently close to $\gc$ from below if $\gc\le\theta$. In either case~\eqref{eq:IV-delta} holds.

The one-edge estimate alone does not control paths with many short edges. Suppose that a path reaches distance at least $R$ and that all its edges have length less than $r$, where $1\le r\le R/20$. Starting at the initial vertex, stop at the first vertex at distance at least $r$ and repeat from that vertex. For each completed segment, the distance between its endpoints lies in $[r,2r)$. For the remaining segment, this distance is less than $r$. There are at least $(R-r)/(2r)$ completed segments. If each costs at least $cr^\gd$, the resulting lower bound is of order
\begin{align*}
 \frac Rr\,r^\gd=R^\gd\left(\frac Rr\right)^{1-\gd}.
\end{align*}
For $\gd<1$ the last factor grows with $R/r$. For $\gd=1$ it equals one. In the latter case we must bound the distance between the endpoints of any part of the path we omit.

At each scale we compare the cost of a path with the distance between its endpoints. Each completed segment lies in a box of radius $3r$. Call a segment fast if its cost is at most $c$ times the distance between its endpoints. Suppose there is at least one fast segment. If the boxes of the fast segments intersect pairwise, the start of the first fast segment and the end of the last are less than $9r$ apart. We may then omit the subpath between these two vertices. Otherwise two disjoint boxes contain fast segments. For each fixed pair of disjoint boxes the crossing events are independent, which gives the quadratic term in~\eqref{eq:IV-V-two-scale}.

Under~\eqref{eq:gth-input} and~\eqref{eq:IV-delta}, Proposition~\ref{prop:IV-V-exit} gives the bound $CR^{-\gk}$ for the probability of reaching distance at least $R$ by time $cR^\gd$. The exponent is the same as in the one-edge estimate. We choose $\gd$ and $\gth$ for the two regimes in Sections~\ref{ssec:IV-V-LB} and~\ref{ssec:V-LB}.

\subsection{Comparison with a self-bounding estimate}
\label{ssec:IV-self-bounding-comparison}

The following comparison illustrates why the direct self-bounding argument of Section~\ref{sec:III-LB} loses a power of $R$. We consider the homogeneous case $V\equiv1$ under~\eqref{eq:go-as} with $\ga\theta>2d$ and set $G(t):=\E\abs{\vB_t}$. A decomposition at a long edge gives, for $t\ge0$,
\begin{align}\label{eq:IV-self-bounding-polynomial}
 G(t)&\le C(1+t)^{d(\ga\theta+\theta)/(\ga\theta-2d)},\notag\\
 \pr(T(\mvzero,\mvx)\le t) &\le C\norm{\mvx}^{-\ga\theta} (1+t)^{\ga\theta(\ga\theta+\theta)/(\ga\theta-2d)},\quad \mvx\ne\mvzero.
\end{align}

\begin{proof}
 Let $\psi(u):=\E(e^{-u\go})$. Since $\psi(u)\le C(1\wedge u^{-\theta})$ and $\ga\theta>d$, dominated convergence allows us to choose $\gl>0$ such that $\sum_{\mvz\ne\mvzero}\psi(\gl\norm{\mvz}^\ga)\le1/2$. By Proposition~\ref{prop:finite-geodesics}, passage times are attained almost surely and $G(t)\le1+\E N_t(\mvzero)<\infty$.

 Fix $\mvx\ne\mvzero$ and put $R:=\norm{\mvx}$. Every path of $k$ edges from $\mvzero$ to $\mvx$ has an edge of length at least $R/k$. Applying the exponential Markov inequality, using $\psi(u)\le Cu^{-\theta}$ for this edge and summing over the other $k-1$ increments gives
 \begin{align*}
  \sum_{\substack{\mvpi\in\cP_{\mvzero,\mvx}\\ \abs{\mvpi}=k}} \pr(W_{\mvpi}\le t) \le Ce^{\gl t}R^{-\ga\theta}k^{\ga\theta+1}2^{-k}.
 \end{align*}
 For $m:=\lceil C_0(1+t)\rceil$ and sufficiently large $C_0$, paths with more than $m$ edges therefore contribute at most $CR^{-\ga\theta}e^{-ct}$.

 Every remaining path has an edge $\la\mvu\mvv\ra$ of length at least $R/m$. If the path costs at most $t$, deleting this edge leaves two paths of cost at most $t$ each, from $\mvzero$ to $\mvu$ and from $\mvv$ to $\mvx$. The two paths and the deleted edge are edge-disjoint. Since $V\equiv1$, the edge costs are independent. Writing $\circ$ for disjoint occurrence, the BKR inequality~\cite{AGH2018} gives
 \begin{align*}
  &\pr\big(\{T(\mvzero,\mvu)\le t\}\circ\{W_{\mvu,\mvv}\le t\} \circ\{T(\mvv,\mvx)\le t\}\big)
  \le\pr(T(\mvzero,\mvu)\le t)\pr(W_{\mvu,\mvv}\le t) \pr(T(\mvv,\mvx)\le t).
 \end{align*}
 We first apply the inequality in a finite box and then let the box increase to $\dZ^d$. Using $\pr(W_{\mvu,\mvv}\le t)\le Ct^\theta(R/m)^{-\ga\theta}$ and summing over $\mvu,\mvv$ gives
 \begin{align}\label{eq:IV-self-bounding-point}
  \pr(T(\mvzero,\mvx)\le t) &\le CR^{-\ga\theta}\big[e^{-ct}+t^\theta m^{\ga\theta}G(t)^2\big]\le CR^{-\ga\theta}(1+t)^{\ga\theta+\theta}G(t)^2.
 \end{align}
 Taking the minimum with $1$ and summing over $\mvx\in\dZ^d$ gives
 \begin{align*}
  G(t)\le C(1+t)^{d(\ga\theta+\theta)/(\ga\theta)} G(t)^{2d/(\ga\theta)}.
 \end{align*}
 Since $1\le G(t)<\infty$ and $2d/(\ga\theta)<1$, division by $G(t)^{2d/(\ga\theta)}$ proves the first estimate in~\eqref{eq:IV-self-bounding-polynomial}. Substitution into~\eqref{eq:IV-self-bounding-point} proves the second.
\end{proof}

At $t=R^\gd$, the second bound in~\eqref{eq:IV-self-bounding-polynomial} tends to zero only when
\begin{align*}
 \gd<\frac{\ga\theta-2d}{\ga\theta+\theta} =\frac{\ga-2d/\theta}{\ga+1} <\min\{1,\ga-2d/\theta\}.
\end{align*}
For exponential noises, $\theta=1$, and this exponent agrees with the bound in~\cite[Proposition~5.2]{ChatterjeeDey2013LRFPP}.

The factor $m^{\ga\theta}$ in~\eqref{eq:IV-self-bounding-point} comes from the lower bound $R/m$ on the length of the selected edge. It is subpolynomial in $R$ at polylogarithmic times, but has order $R^{\ga\theta\gd}$ when $t=R^\gd$. Therefore choose the length threshold $r$ independently of the number of edges in the path. If all edges are shorter than $r$, we subdivide the path as described at the beginning of this section.

\subsection{Bad events and Dichotomy}\label{ssec:IV-V-crossings}

We return to the general model and assume~\eqref{eq:gth-input} and~\eqref{eq:IV-delta}. Since the endpoints of each segment depend on the path, we allow both endpoints of a crossing to vary in the box. We require the path to stay in the box so that crossings of disjoint boxes depend on independent variables.

\begin{figure}[!htbp]
\centering
\begin{tikzpicture}[x=0.98cm,y=0.98cm,font=\footnotesize,line join=round,line cap=round, walk/.style={draw=blue!57!cyan!78!black,line width=1.05pt}, marked/.style={draw=red!72!black,line width=1.55pt}, parent frame/.style={draw=black!75,fill=black!1,line width=.55pt}, crossing frame/.style={draw=red!65!black,fill=red!6,line width=.7pt}]
\node (top) at (5.55,3.92) {$\Bad_R(\mvzero;c(1-10r/R))$};
\draw[-{Latex[length=1.5mm]},black!55] (4.38,3.69) -- (2.48,3.15);
\draw[-{Latex[length=1.5mm]},black!55] (6.72,3.69) -- (8.62,3.15);
\node at (5.55,1.5) {or};
\draw[parent frame] (0,0) rectangle (4.95,3);
\draw[walk] (.38,.51) -- (.6,.71) -- (.8,.67) -- (1.06,.91) -- (1.38,.84);
\draw[marked] (1.38,.84) .. controls (1.75,1.83) and (2.68,2.1) .. (3.52,2.03);
\draw[walk] (3.52,2.03) -- (3.77,2.21) -- (3.97,2.15) -- (4.17,2.38) -- (4.36,2.35) -- (4.6,2.58);
\foreach \P in {(.38,.51),(4.6,2.58)} \fill \P circle (1.45pt);
\fill[red!72!black] (1.38,.84) circle (1.8pt) node[below right=-1pt,text=black] {$\mvu$};
\fill[red!72!black] (3.52,2.03) circle (1.8pt) node[below=1pt,text=black] {$\mvv$};
\node at (2.475,-.35) {(i) A long edge};
\begin{scope}[shift={(6.15,0)}]
\draw[parent frame] (0,0) rectangle (4.95,3);
\draw[crossing frame] (.76,.44) rectangle (1.96,1.64);
\draw[crossing frame] (2.93,1.39) rectangle (4.13,2.59);
\draw[walk] (.3,.32) -- (.46,.49) -- (.68,.51) -- (.87,.74) -- (1.04,.8) -- (1.38,1.06) -- (1.52,1.14) -- (1.68,1.07) -- (1.9,1.25) -- (2.1,1.19) -- (2.34,1.48) -- (2.6,1.47) -- (2.8,1.7) -- (3.03,1.65) -- (3.25,1.84) -- (3.56,2.01) -- (3.67,1.96) -- (3.87,2.12) -- (4.06,2.29) -- (4.28,2.25) -- (4.49,2.52) -- (4.7,2.6);
\draw[marked] (1.38,1.06) -- (1.52,1.14) -- (1.68,1.07);
\draw[marked] (3.56,2.01) -- (3.67,1.96) -- (3.87,2.12);
\foreach \P in {(1.38,1.06),(1.68,1.07),(3.56,2.01),(3.87,2.12)} \fill[red!72!black] \P circle (1.55pt);
\foreach \P in {(.3,.32),(4.7,2.6)} \fill \P circle (1.45pt);
\node at (1.36,2.04) {$B_\infty(\mvw,3r)$};
\node at (3.53,.97) {$B_\infty(\mvw',3r)$};
\node at (2.475,-.35) {(ii) Two disjoint boxes};
\end{scope}
\end{tikzpicture}
\caption{The two alternatives in Lemma~\ref{lem:IV-V-two-scale}. In (i) the red edge has length at least $r$. In (ii) the red segments give fast crossings of two disjoint boxes of radius $3r$. The boxes are drawn at different scales.}
\label{fig:IV-V-crossing}
\end{figure}
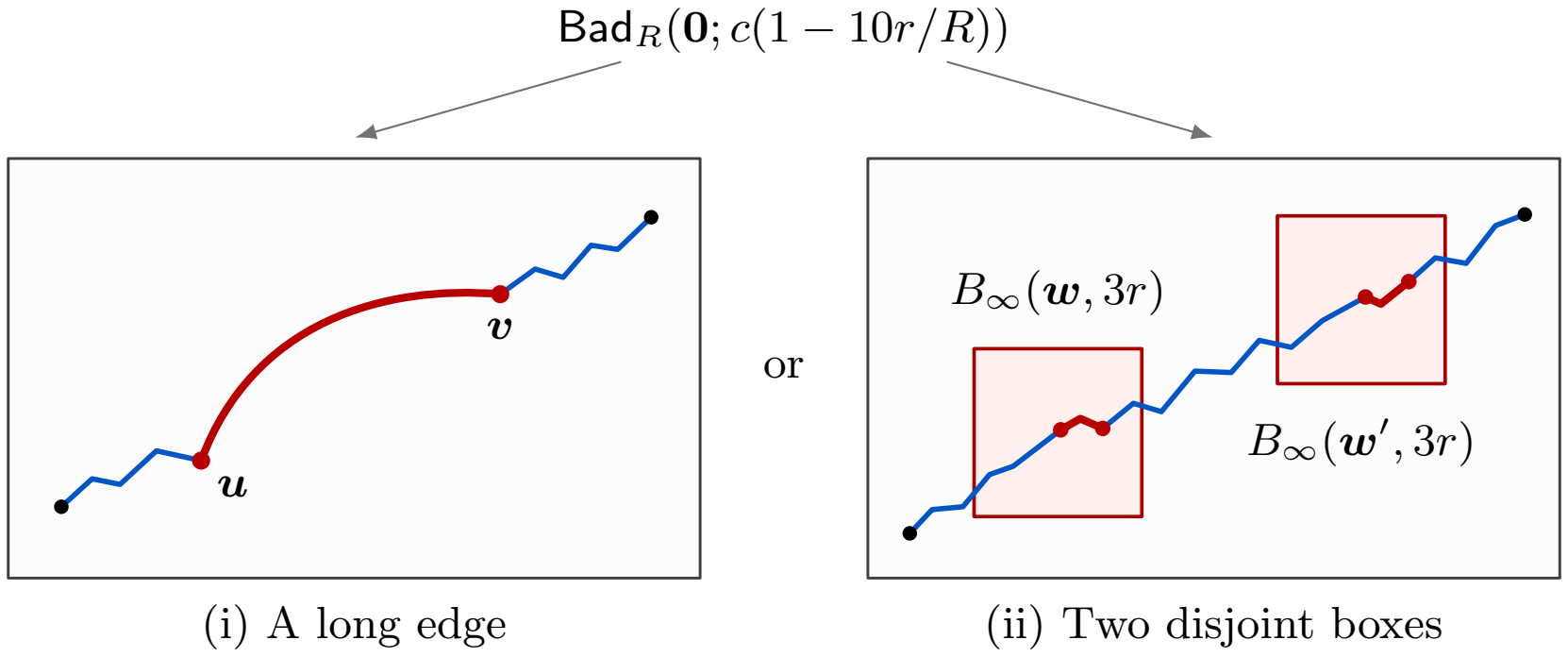

For $R\ge1$, $\mvz\in\dZ^d$ and $c>0$, define
\begin{align}\label{eq:V-local-fast-event}
 \Bad_R(\mvz;c):=\big\{\exists\,\mvx,\mvy\in B_\infty(\mvz,3R): \norm{\mvx-\mvy}\ge R,\ T_{B_\infty(\mvz,3R)}(\mvx,\mvy)\le c\norm{\mvx-\mvy}\big\}.
\end{align}
By translation invariance, $\fb(R,c):=\pr(\Bad_R(\mvz;c))$ does not depend on $\mvz$. It is nondecreasing in $c$. For a crossing from $\mvx$ to $\mvy$, the distance $D:=\norm{\mvx-\mvy}$ lies in $[R,6R]$. Taking $c=aR^{\gd-1}$ gives
\begin{align*}
 aR^\gd\le cD\le6aR^\gd.
\end{align*}
If we divide the crossing into segments and each costs at least $c$ times the distance between its endpoints, the triangle inequality gives a total cost of at least $cD$. In the next lemma the endpoints of the omitted subpath are less than $9r$ apart, and those of the final unfinished segment are less than $r$ apart. The distances between the endpoints of the retained segments therefore sum to at least $D-10r\ge(1-10r/R)D$. Figure~\ref{fig:IV-V-crossing} shows the two cases.

\begin{lem}[Dichotomy]\label{lem:IV-V-two-scale}
 Let $r\ge1$ be an integer, $R\ge20r$ and $c>0$. On $\Bad_R(\mvzero;c(1-10r/R))$, at least one of the following holds.
 \begin{enumeratei}
  \item There are $\mvu,\mvv\in B_\infty(\mvzero,3R)$ such that $\norm{\mvu-\mvv}\ge r$ and $W_{\mvu,\mvv}\le6cR$.
  \item There are $\mvw,\mvw'\in r\dZ^d\cap B_\infty(\mvzero,4R)$ such that $B_\infty(\mvw,3r)$ and $B_\infty(\mvw',3r)$ are disjoint and both $\Bad_r(\mvw;c)$ and $\Bad_r(\mvw';c)$ occur.
 \end{enumeratei}
 Consequently,
 \begin{align}\label{eq:IV-V-two-scale}
  \fb\big(R,c(1-10r/R)\big) \le Cc^\gth R^{d+\gth}r^{d-\ga\gth} +C(R/r)^{2d}\fb(r,c)^2,
 \end{align}
 where $C$ is independent of $r,R$ and $c$.
\end{lem}

\begin{proof}
 Suppose $\Bad_R(\mvzero;c(1-10r/R))$ occurs. Since the box is finite, there is a path $\mvpi=\la\mvx_0\cdots\mvx_N\ra$ in $B_\infty(\mvzero,3R)$ with
 \begin{align*}
  R\le D:=\norm{\mvx_N-\mvx_0}\le6R,\qquad W_{\mvpi}\le c(1-10r/R)D\le6cR.
 \end{align*}
 If an edge of $\mvpi$ has length at least $r$, then (i) holds.

 Suppose that all edges of $\mvpi$ have length less than $r$. Starting with $\mvy_0=\mvx_0$, let $\mvy_{i+1}$ be the first vertex after $\mvy_i$ on $\mvpi$ at distance at least $r$ from $\mvy_i$. We stop at $\mvy_m$ when no such vertex remains. For $0\le i<m$, let $\mvpi_i$ be the segment from $\mvy_i$ to $\mvy_{i+1}$. Before its last step, $\mvpi_i$ stays within distance $r$ of $\mvy_i$. Since the last step has length less than $r$,
 \begin{align*}
  r\le s_i:=\norm{\mvy_{i+1}-\mvy_i}<2r,\qquad \max_{\mvx\in\mvpi_i}\norm{\mvx-\mvy_i}<2r,\qquad \norm{\mvx_N-\mvy_m}<r.
 \end{align*}
 Set $\mvw_i=r\lfloor\mvy_i/r\rfloor$ coordinatewise. Since $\mvy_i-\mvw_i\in[0,r)^d$, the segment $\mvpi_i$ lies in $B_\infty(\mvw_i,3r)$ and $\norm{\mvw_i}\le3R+r\le4R$.

 Call $\mvpi_i$ fast if $W_{\mvpi_i}\le cs_i$. In this case $\Bad_r(\mvw_i;c)$ occurs. Suppose that (ii) fails. If there are fast segments, let $u$ and $v$ be their first and last indices. The boxes centered at $\mvw_u$ and $\mvw_v$ intersect, so $\norm{\mvw_u-\mvw_v}\le6r$. Hence
 \begin{align*}
  \norm{\mvy_u-\mvy_v} &\le\norm{\mvw_u-\mvw_v}+ \norm{(\mvy_u-\mvw_u)-(\mvy_v-\mvw_v)}<7r,\\
  \norm{\mvy_{v+1}-\mvy_u} &\le\norm{\mvy_v-\mvy_u}+s_v<9r.
 \end{align*}
 Omit the segments with $u\le i\le v$, and let $I$ be the set of remaining indices in $\{0,\ldots,m-1\}$. If there are no fast segments, take $I=\{0,\ldots,m-1\}$. In either case, the triangle inequality gives
 \begin{align*}
  D<\sum_{i\in I}s_i+9r+r.
 \end{align*}
 Since $D\ge20r$, the set $I$ is nonempty. Each $i\in I$ satisfies $W_{\mvpi_i}>cs_i$, and thus
 \begin{align*}
  W_{\mvpi}\ge\sum_{i\in I}W_{\mvpi_i} >c\sum_{i\in I}s_i>c(D-10r)\ge c(1-10r/R)D,
 \end{align*}
 a contradiction. This proves the dichotomy.

 By~\eqref{eq:one-edge-sum}, the probability of (i) is at most $CR^d(6cR)^\gth r^{d-\ga\gth}$. There are at most $(2\lfloor4R/r\rfloor+1)^d\le C(R/r)^d$ possible centers in (ii). For each fixed pair of disjoint boxes, Lemma~\ref{lem:internal-independence} gives
 \begin{align*}
  \pr\big(\Bad_r(\mvw;c)\cap\Bad_r(\mvw';c)\big)=\fb(r,c)^2.
 \end{align*}
 Taking the union bound over these pairs, without conditioning on the path or on the absence of long edges, gives~\eqref{eq:IV-V-two-scale}.
\end{proof}

\subsection{Renormalization}\label{ssec:IV-V-induction}

We now iterate~\eqref{eq:IV-V-two-scale}. When $R/r$ is bounded and $c$ is of order $r^{\gd-1}$, the first term is of order $R^{-\gk}$. Since the second term contains $\fb(r,c)^2$, it suffices to prove a bound of order $r^{-\gk/2}$ and then apply the lemma once more with $r=\lfloor R/20\rfloor$.

\begin{prop}\label{prop:IV-V-local}
 Under~\eqref{eq:gth-input} and~\eqref{eq:IV-delta}, there are $c_0,C>0$ such that
 \begin{align}\label{eq:IV-V-local}
  \fb(R,c_0R^{\gd-1})\le CR^{-\gk},\quad R\ge1.
 \end{align}
\end{prop}

\begin{proof}
 To apply Lemma~\ref{lem:IV-V-two-scale} inductively, we need $c_R\le c_r(1-10r/R)$. For $\gd<1$, the choice $c_s=as^{\gd-1}$ suffices when $R/r$ is large. For $\gd=1$, we need $c_s$ to decrease to a positive limit. In both cases we take
 \begin{align}\label{eq:IV-V-coefficient}
  c_s:=as^{\gd-1}\left(1+\frac1{\log s}\right), \quad s\ge3,\ 0<a\le1/2.
 \end{align}
 We first show that for some $a>0$,
 \begin{align}\label{eq:IV-V-preliminary}
  \fb(R,c_R)\le R^{-\gk/2},\quad R\ge3.
 \end{align}

 We choose $r$ so that $r/R$ is small compared with $(\log R)^{-2}$ and $R/r$ grows only as a power of $\log R$. Take $r=\lfloor R/(\log R)^3\rfloor$. Then $R/r\sim(\log R)^3$ and $3\le r\le R/20$ for all sufficiently large $R$. Since $\gd\le1$ and $c_r\le2ar^{\gd-1}$,
 \begin{align*}
  c_r-c_R &\ge ar^{\gd-1}\left(\frac1{\log r}-\frac1{\log R}\right) =ar^{\gd-1}\frac{\log(R/r)}{\log r\log R}
  \ge \frac{c_r}{(\log R)^2}
  \ge \frac{10r}{R}c_r
 \end{align*}
 once $\log(R/r)\ge2$ and $\log R\ge10$.

 Assume~\eqref{eq:IV-V-preliminary} at $r$. By monotonicity in $c$, \eqref{eq:IV-V-two-scale} and $c_r\le r^{\gd-1}$,
 \begin{align}\label{eq:IV-V-induction}
  \fb(R,c_R) &\le\fb\big(R,c_r(1-10r/R)\big)\notag\\
  &\le C R^{d+\gth}r^{d-(\ga+1-\gd)\gth} +C(R/r)^{2d}r^{-\gk}
  =C R^{-\gk}\big((R/r)^{d+\gth+\gk}+(R/r)^{2d+\gk}\big).
 \end{align}
 The last expression is $o(R^{-\gk/2})$ since $R/r\sim(\log R)^3$ and $\gk>0$. The constants are uniform in $0<a\le1/2$. We may therefore choose $R_0$ independently of $a$ so that the induction step holds for $R\ge R_0$.

 For $3\le R<R_0$, the event $\Bad_R(\mvzero;c_R)$ requires an edge in $B_\infty(\mvzero,3R)$ of cost at most $6Rc_R\le12aR^\gd$. By~\eqref{eq:one-edge-sum} with minimum length one,
 \begin{align*}
  \fb(R,c_R)\le Ca^\gth R^{d+\gd\gth}\le R^{-\gk/2}
 \end{align*}
 if $Ca^\gth R_0^{d+\gd\gth+\gk/2}\le1$. Fix such an $a$. Since $3\le r<\lfloor R\rfloor$ for $R\ge R_0$, induction on $\lfloor R\rfloor$ proves~\eqref{eq:IV-V-preliminary}.

 Finally, for $R\ge60$ take $r=\lfloor R/20\rfloor$. Then $r\ge3$, $20\le R/r\le40$ and
 \begin{align*}
  c_r(1-10r/R)\ge(a/2)r^{\gd-1}\ge(a/2)R^{\gd-1}.
 \end{align*}
 Applying~\eqref{eq:IV-V-two-scale} and~\eqref{eq:IV-V-preliminary} as in~\eqref{eq:IV-V-induction}, we obtain
 \begin{align*}
  \fb\big(R,(a/2)R^{\gd-1}\big) \le C R^{-\gk}+C r^{-\gk}\le C R^{-\gk}.
 \end{align*}
 Increasing $C$ for $1\le R<60$ proves~\eqref{eq:IV-V-local} with $c_0=a/2$.
\end{proof}

\subsection{Exit probabilities}\label{ssec:IV-V-exit}

For a path from $\mvzero$ reaching distance $n$, consider the part up to the first vertex at distance at least $n$. This part lies in $B_\infty(\mvzero,2n)$ unless the last edge has length at least $n$. In the latter case we use~\eqref{eq:one-edge-sum}, which imposes no restriction on the second endpoint.

\begin{prop}\label{prop:IV-V-exit}
 Under~\eqref{eq:gth-input} and~\eqref{eq:IV-delta}, there are $c,C>0$ such that
 \begin{align}\label{eq:IV-V-exit}
  \pr\Big(\exists\,\mvx\in\dZ^d:\ \norm{\mvx}\ge n,\ T(\mvzero,\mvx)\le cn^\gd\Big) \le Cn^{-\gk},\quad n\ge1.
 \end{align}
 Consequently, almost surely, $T(\mvzero,\mvx)\ge 2^{-\gd}c\norm{\mvx}^\gd$ for all sufficiently distant $\mvx$.
\end{prop}

\begin{proof}
 Let $c_0$ be as in Proposition~\ref{prop:IV-V-local} and put $c=c_0/2$. On the event in~\eqref{eq:IV-V-exit}, the definition of $T$ gives a path $\mvpi=\la\mvx_0\cdots\mvx_N\ra$ from $\mvzero$ to a vertex at distance at least $n$ with $W_{\mvpi}<c_0n^\gd$. Put $\tau=\min\{j:\norm{\mvx_j}\ge n\}$.

 If $\norm{\mvx_\tau-\mvx_{\tau-1}}\ge n$, there is an edge of length at least $n$ and cost less than $c_0n^\gd$ with one endpoint in $B_\infty(\mvzero,n)$. Otherwise, $n\le\norm{\mvx_\tau}<2n$ and
 \begin{align*}
  T_{B_\infty(\mvzero,3n)}(\mvzero,\mvx_\tau) \le W_{\mvpi[0,\tau]}<c_0n^\gd \le c_0n^{\gd-1}\norm{\mvx_\tau}.
 \end{align*}
 Thus $\Bad_n(\mvzero;c_0n^{\gd-1})$ occurs in the second case. By~\eqref{eq:one-edge-sum} and Proposition~\ref{prop:IV-V-local}, the probability in~\eqref{eq:IV-V-exit} is at most
 \begin{align*}
  Cn^d(c_0n^\gd)^\gth n^{d-\ga\gth} +\fb(n,c_0n^{\gd-1})\le Cn^{-\gk}.
 \end{align*}

 Since $\gk>0$, the probabilities in~\eqref{eq:IV-V-exit} are summable along $n=2^j$. By the Borel--Cantelli lemma, almost surely for all sufficiently large $j$, every $\mvx$ with $2^j\le\norm{\mvx}<2^{j+1}$ satisfies
 \begin{align*}
  T(\mvzero,\mvx)>c2^{j\gd}\ge 2^{-\gd}c\norm{\mvx}^\gd.
 \end{align*}
 This completes the proof.
\end{proof}

\subsection{Regime IV}\label{ssec:IV-V-LB}

Here $0<\gd_*=\ga-2d/(\gc\wedge\theta)<1$. We apply Proposition~\ref{prop:IV-V-exit} with $\gd=\gd_*-\eps$. When $\gc<\theta$, the loss of $\eps$ allows us to take $\gth<\gc$ without assuming $\E(V^\gc)<\infty$.

\begin{proof}[Proof of Theorem~\ref{thm:IV-LB}]
 Fix $0<\eps<\gd_*$ and put $\gd=\gd_*-\eps$. In $\mathrm{IV}_{\mathrm E}$, we have $\theta<\gc$. Taking $\gth=\theta$ gives~\eqref{eq:gth-input} by Lemma~\ref{lem:tail-moments}, and
 \begin{align*}
  \gk=(\ga-\gd)\theta-2d=(2d/\theta+\eps)\theta-2d=\eps\theta.
 \end{align*}
 Thus~\eqref{eq:IV-V-exit} proves~\eqref{eq:IVE-main} with $K=\eps\theta$.

 In $\mathrm{IV}_{\mathrm H}$, we have $\gc<\theta$. For any $0<K<\eps\gc$, take
 \begin{align*}
  \gth=\frac{2d+K}{\ga-\gd} =\frac{2d+K}{2d/\gc+\eps}<\gc.
 \end{align*}
 Then~\eqref{eq:gth-input} holds by Lemma~\ref{lem:tail-moments} and $(\ga-\gd)\gth-2d=K$. Applying~\eqref{eq:IV-V-exit} proves~\eqref{eq:IVH-main}.
\end{proof}

For the diameter upper bound we use the almost-sure conclusion of Proposition~\ref{prop:IV-V-exit}.

\begin{cor}\label{cor:IV-as}
 Under the hypotheses of Theorem~\ref{thm:IV-LB}, for every $\eps>0$ there is a deterministic $c_\eps>0$ such that, almost surely, for all sufficiently distant $\mvx$,
 \begin{align*}
  T(\mvzero,\mvx)\ge c_\eps\norm{\mvx}^{\gd_*-\eps}.
 \end{align*}
\end{cor}

\begin{proof}
 For $0<\eps<\gd_*$ apply Proposition~\ref{prop:IV-V-exit} with the preceding choices of $\gd$ and $\gth$. For $\eps\ge\gd_*$ use the bound with $\gd_*/2$ in place of $\eps$.
\end{proof}

The preceding estimate holds simultaneously for all sufficiently distant vertices. For the diameter lower bound it suffices to reach one prescribed vertex by time $t$.

\begin{proof}[Proof of Corollary~\ref{cor:diameter-IV}]
 Fix $\eps>0$ and choose $\eta\in(0,\gd_*)$ such that $(\gd_*-\eta)^{-1}<\gd_*^{-1}+\eps$. By Corollary~\ref{cor:IV-as}, almost surely there is a finite random radius $r_\eta$ such that
 \begin{align*}
  \vD_t\le2\sup_{\mvx\in\vB_t}\norm{\mvx} \le2\max\big\{r_\eta,(t/c_\eta)^{1/(\gd_*-\eta)}\big\} \le t^{1/\gd_*+\eps}
 \end{align*}
 for all sufficiently large $t$. This proves~\eqref{eq:diameter-IV-upper}.

 Under the additional assumptions of Corollary~\ref{cor:diameter-IV}, the constructions in~\cite[Sections~10--11]{CDK26upper} give, for every $\eta>0$ and some $C_\eta<\infty$,
 \begin{align*}
  \pr\big(T(\mvzero,n\mve_1)>C_\eta n^{\gd_*+\eta}\big)\to 0.
 \end{align*}
 In $\mathrm{IV}_{\mathrm E}$ the construction uses the lower tail of $\go$ and restricts intermediate vertices to those with weight above a fixed $a>0$ satisfying $\pr(V>a)>0$. In $\mathrm{IV}_{\mathrm H}$ it uses the upper tail of $V$ to select the vertices. In both cases the positive moment of $\go$ controls the remaining costs. Taking direction $\mve_1/2$ and index $2n$ gives the endpoint $n\mve_1$. The same paths have no greater cost here since $\norm{\cdot}\le\norm{\cdot}_1$.

 It suffices to consider $0<\eps<1/\gd_*$. Put $n_t=\lceil t^{1/\gd_*-\eps}\rceil$ and choose $\eta>0$ so that $(1/\gd_*-\eps)(\gd_*+\eta)<1$. Then $C_\eta n_t^{\gd_*+\eta}=o(t)$. Since $\mvzero\in\vB_t$,
 \begin{align*}
  \pr(\vD_t<t^{1/\gd_*-\eps}) 
  \le\pr(T(\mvzero,n_t\mve_1)>t)
  \le\pr\big(T(\mvzero,n_t\mve_1)>C_\eta n_t^{\gd_*+\eta}\big) \to 0.
 \end{align*}
 Together with~\eqref{eq:diameter-IV-upper} this proves \eqref{eq:diameter-IV-window} and~\eqref{eq:diameter-IV-limit}.
\end{proof}

\subsection{Regime V}\label{sec:V-LB}\label{ssec:V-LB}

Since $\gd_*>1$, we have $(\ga-1)(\gc\wedge\theta)>2d$. Take $\gd=1$ in Proposition~\ref{prop:IV-V-exit}. In this case $c_s$ in~\eqref{eq:IV-V-coefficient} decreases to $a>0$.

\begin{proof}[Proof of Theorem~\ref{thm:V-LB}]
 Fix $0<\gk_2<(\ga-1)(\gc\wedge\theta)-2d$ and set $\gd=1$. In $\mathrm{V}_{\mathrm E}$ take $\gth=\theta$. In $\mathrm{V}_{\mathrm H}$ choose
 \begin{align*}
  \frac{2d+\gk_2}{\ga-1}<\gth<\gc.
 \end{align*}
 In both cases $\gth\le\theta$ and $\gth<\gc$, so Lemma~\ref{lem:tail-moments} gives~\eqref{eq:gth-input}. Since $\gk=(\ga-1)\gth-2d>\gk_2$, Proposition~\ref{prop:IV-V-exit} gives
 \begin{align*}
  \pr\Big(\exists\,\mvx\in\dZ^d:\ \norm{\mvx}\ge n,\ T(\mvzero,\mvx)\le cn\Big) \le Cn^{-\gk}\le Cn^{-\gk_2}.
 \end{align*}
 The almost-sure bound in the same proposition gives~\eqref{eq:V-as-main} with $c_-=c/2$.
\end{proof}

\section{Shape theorem in Regime V}\label{sec:shape-linear}

Throughout this section, we assume~\eqref{eq:V-as}--\eqref{eq:go-as} and the linear-regime condition
\begin{align}\label{eq:shape-linear-regime}
	\ga > 1 + \frac{2d}{\gc \wedge \theta}.
\end{align}
Theorem~\ref{thm:V-LB} gives the linear lower bound, including the case $\gc=\theta$ by Remark~\ref{rem:equal-tail-exponents}. We first prove a uniform limit for passage times between reference vertices. We then estimate the cost of replacing each reference vertex by the original endpoint. The proof of necessity uses only the inner inclusion.

\subsection{Upper bounds with favorable endpoints}
Choose $a,b>0$ such that
\begin{align}\label{eq:shape-probs}
	\fp_a := \pr(V>a) > 0, \quad \fp_b := \pr(\go\le b) > 0, \quad \fq := \fp_a \fp_b, \quad \fq' := \fp_a \fp_b^2.
\end{align}
A vertex $\mvv$ is called \emph{favorable} if $V_{\mvv} > a$. The following construction is a threshold variant of the chaining argument from~\cite[Section~12]{CDK26upper}; thresholding the edge weights avoids the moment assumption for $\go$.

\begin{lem}[Upper bound for favorable endpoints]\label{lem:shape-favorable-upper}
	There exists a constant $A>0$ such that for any integer $k \ge 1$, there exists $C_k > 0$ satisfying
	\begin{align}\label{eq:shape-favorable-upper}
		\sup_{\substack{\mvu,\mvv\in\dZ^d\\ \norm{\mvu-\mvv}\le R}} \pr\big(T(\mvu,\mvv)>AR,\ V_{\mvu}>a,\ V_{\mvv}>a\big) \le C_k R^{-k}, \quad R \ge 1.
	\end{align}
	The constant $A$ is independent of $k$.
\end{lem}

\begin{proof}
	Fix distinct endpoints at distance at most $R$ and let $m := \norm{\mvv-\mvu}_1 \le dR$. Choose a deterministic coordinate-monotone nearest-neighbor path $\mvz_0=\mvu, \ldots, \mvz_m=\mvv$. Choose a coordinate $h$ with $v_h\ne u_h$ and extend the path from $\mvv$ in direction $\operatorname{sgn}(v_h-u_h)\mve_h$. The resulting ray $(\mvz_i)_{i \ge 0}$ is self-avoiding and satisfies $\norm{\mvz_i-\mvz_j} \le |i-j|$.

	We select a subsequence of indices inductively, starting with $i_0 = 0$. When testing $j\in\{1,\ldots,m-1\}$, let $i<j$ be the most recently selected index. We select $j$ if $V_{\mvz_j} > a$ and $\go_{\mvz_i,\mvz_j} \le b$. Each test examines a disjoint vertex and edge. Conditional on the endpoint weights and all previous tests, the probability of selecting $j$ is $\fq$. Thus, the selection indicators form an i.i.d.~sequence of Bernoulli($\fq$) variables, independent of the endpoint weights.

	Let $i_* < m$ denote the last selected index, and set $B := m - i_*$. For any integer $s \ge 1$, $\pr(B \ge s) \le (1-\fq)^{s-1}$, since $B \ge s$ requires the final $s-1$ trials in $\{1,\dots,m-1\}$ to fail. Let $H \ge 1$ be the smallest integer such that $V_{\mvz_{m+H}} > a$, $\go_{\mvz_{i_*},\mvz_{m+H}} \le b$, and $\go_{\mvz_{m+H},\mvv} \le b$. Since $i_* < m$, conditional on the first stage and the endpoint weights, these events depend on disjoint vertex and edge sets. Each step succeeds with probability $\fq'$. Hence, $H \sim \mathrm{Geom}(\fq')$, independent of the first stage and the endpoints.

	We couple the first-stage selection indicators with an infinite sequence of independent Bernoulli($\fq$) variables. Let $(Y_j)_{j \ge 1}$ denote the distances between successive successes, which are i.i.d.~$\mathrm{Geom}(\fq)$. On the event $\{V_{\mvu}>a, V_{\mvv}>a\}$, the path traversing the selected vertices in $\{\mvz_1, \dots, \mvz_{m-1}\}$, followed by $\mvz_{m+H}$ and $\mvv$, has all vertex weights strictly greater than $a$ and all edge noises bounded by $b$. The cost $T(\mvu,\mvv)$ is bounded by the sum of the spatial costs along this path. The gaps between successive selected vertices are among the first $m$ renewal gaps $Y_j$; the two final edges are bounded by $Z$ below. Hence we obtain
	\begin{align*}
		T(\mvu,\mvv) \le C \bigg( \sum_{j=1}^m Y_j^\ga + Z \bigg), \text{ where } Z := (B+H)^\ga + H^\ga,
	\end{align*}
	for some constant $C>0$. This bound remains valid even if no interior vertex is selected ($B=m$). The geometric decay of $B$ and $H$ ensures $\E(Z^k) \le C_k$ uniformly over the endpoints.

	Let $\mu := \E(Y_1^\ga)$. Expanding the $2k$-th moment of the centered sum, any term containing a linear factor of $Y_j^\ga - \mu$ vanishes by independence. The surviving terms involve at most $k$ distinct indices, and their absolute expectations are bounded by H\"older's inequality. This yields
	\begin{align*}
		\E \bigg( \sum_{j=1}^\ell (Y_j^\ga - \mu) \bigg)^{\! 2k} \le C_k \ell^k.
	\end{align*}
	Let $\ell = \lceil dR \rceil$ and choose $A_0 > 2(d+1)\mu$. By Markov's inequality,
	\begin{align*}
		\pr \bigg( \sum_{j=1}^\ell Y_j^\ga > A_0 R \bigg) + \pr(Z > R) \le C_k R^{-k}.
	\end{align*}
	Since $m \le \ell$,~\eqref{eq:shape-favorable-upper} holds with $A = C(A_0 + 1)$, which is independent of $k$.
\end{proof}

\subsection{The reference semimetric}
For related regularizations of passage times in nearest-neighbor first-passage percolation, see Cox and Durrett~\cite{CoxDurrett1981} and Cerf and Th\'eret~\cite{CerfTheret2016}. In the present model the reference vertex can be chosen using only the vertex weights.

We associate each $\mvx \in \dZ^d$ with a nearby favorable vertex. Let $(\mvz_i)_{i \ge 0}$ be a deterministic enumeration of $\dZ^d$ ordered by non-decreasing $\ell_\infty$--norm ($\norm{\mvz_i} \le \norm{\mvz_{i+1}}$). For each $\mvx \in \dZ^d$, we define the \emph{reference vertex} $\fa(\mvx) := \mvx + \mvz_k$, where $k = \min\{i \ge 0 : V_{\mvx+\mvz_i} > a\}$. We
define the spatial displacement and the local correction cost by
\begin{align}\label{eq:shape-reference-def}
	\rho_{\mvx} := \norm{\fa(\mvx)-\mvx}, \quad
	\fC_{\mvx} := T(\mvx,\fa(\mvx)),
\end{align}
and introduce the \emph{reference semimetric}
\begin{align}\label{eq:shape-semimetric-def}
	\widehat T(\mvu,\mvv) := T(\fa(\mvu),\fa(\mvv)).
\end{align}
All passage times are computed using the original environment. Since the mapping $\mvx \mapsto \fa(\mvx)$ commutes with spatial translations, $\widehat T$ is a stationary semimetric. By the triangle inequality,
\begin{align}\label{eq:shape-reference-comparison}
	|T(\mvzero,\mvx) - \widehat T(\mvzero,\mvx)| \le \fC_{\mvzero} + \fC_{\mvx}.
\end{align}

\begin{lem}[Estimates for the reference semimetric]\label{lem:shape-reference-upper}
	Almost surely, $\fa(\mvx)$ and $\fC_{\mvx}$ are well-defined and finite for all $\mvx \in \dZ^d$. Uniformly in $\mvx$,
	\begin{align}\label{eq:shape-reference-radius}
		\pr(\rho_{\mvx}>r) \le C e^{-cr^d}, \quad r \ge 1,
	\end{align}
	and, almost surely,
	\begin{align}\label{eq:shape-reference-sublinear}
		\lim_{\norm{\mvx}\to\infty} \frac{\rho_{\mvx}}{\norm{\mvx}} = 0.
	\end{align}
	Furthermore, there exists a constant $\widehat A > 0$ such that, for every integer $k \ge 1$,
	\begin{align}\label{eq:shape-reference-upper}
		\sup_{\substack{\mvu,\mvv\in\dZ^d\\ \norm{\mvu-\mvv}\le R}} \pr\big(\widehat T(\mvu,\mvv) > \widehat A R\big) \le C_k R^{-k}, \quad R \ge 1.
	\end{align}
	Consequently, for every fixed pair $\mvu, \mvv \in \dZ^d$ and every $p>0$,
	\begin{align}\label{eq:shape-reference-moment}
		\E(\widehat T(\mvu,\mvv)^p) < \infty.
	\end{align}
\end{lem}

\begin{proof}
	By the independence of the vertex weights,
	\begin{align*}
		\pr(\rho_{\mvx}>r) = (1-\fp_a)^{|B_\infty(\mvx,r)|} \le C e^{-cr^d}.
	\end{align*}
	The simultaneous existence of all reference vertices follows from countability. The local correction $\fC_{\mvx}$ is finite because it is bounded by the cost of the edge from $\mvx$ to $\fa(\mvx)$ for $\mvx \ne \fa(\mvx)$. Summing the radius bound~\eqref{eq:shape-reference-radius} over lattice shells $\{\mvx\in\dZ^d:\norm{\mvx}=r\}$ and applying the Borel--Cantelli lemma yields~\eqref{eq:shape-reference-sublinear}.

	Fix deterministic endpoints $\mvu, \mvv \in \dZ^d$ with $\norm{\mvu-\mvv} \le R$. If both reference vertices $\fa(\mvu)$ and $\fa(\mvv)$ lie within the $R$-balls centered at their respective endpoints, their distance is bounded by $3R$. Applying a union bound over the at most $C R^{2d}$ deterministic pairs in these balls, together with~\eqref{eq:shape-favorable-upper} evaluated at exponent $k+2d$, gives
	\begin{align*}
		\pr\big(\widehat T(\mvu,\mvv) > 3AR\big) \le C e^{-cR^d} + C_k R^{2d}(3R)^{-(k+2d)} \le C_k R^{-k}.
	\end{align*}
	Thus,~\eqref{eq:shape-reference-upper} holds with $\widehat A = 3A$. Integrating this tail bound for $k > p$ proves~\eqref{eq:shape-reference-moment}.
\end{proof}

\begin{prop}[Shape theorem for the reference semimetric]
	\label{prop:shape-time-const}

	There exists a deterministic norm $\nu$ on $\dR^d$ such that, for every $\mvu\in\dZ^d$,
	\begin{align}\label{eq:shape-time-const}
		\lim_{n\to\infty} \frac{\widehat T(\mvzero,n\mvu)}{n} = \nu(\mvu) \text{ a.s.\ and in } L^1.
	\end{align}
	The almost-sure convergence holds simultaneously for all $\mvu \in \dZ^d$. Furthermore, there exist deterministic constants $c_{\nu,-}, c_{\nu,+} > 0$ such that
	\begin{align}\label{eq:shape-nu-bounds}
		c_{\nu,-}\norm{\mvx} \le \nu(\mvx) \le c_{\nu,+}\norm{\mvx}, \quad \mvx\in\dR^d,
	\end{align}
	and, almost surely,
	\begin{align}\label{eq:shape-reference-uniform-ball}
		\lim_{n\to\infty} \frac{1}{n} \max_{\norm{\mvx}\le n} |\widehat T(\mvzero,\mvx) - \nu(\mvx)| = 0.
	\end{align}
\end{prop}

\begin{proof}
	\textbf{Directional limits.}
	For $\mvu \ne \mvzero$, the sequence $X_{m,n} := \widehat T(m\mvu, n\mvu)$ forms a nonnegative, subadditive, and stationary array with $\E X_{0,1} < \infty$ by~\eqref{eq:shape-reference-moment}. Every non-zero lattice translation is mixing, as sufficiently separated translates of cylinder events depend on disjoint coordinate sets, and general events can be approximated by cylinder events. Thus, the subadditive ergodic theorem~\cite{Liggett1985} yields~\eqref{eq:shape-time-const} with a deterministic limit. The case $\mvu = \mvzero$ is immediate, and taking a countable intersection ensures simultaneous almost-sure convergence for all lattice vectors. In particular,
	\begin{align}\label{eq:shape-time-const-E}
		\lim_{n\to\infty} \frac{\E\widehat T(\mvzero,n\mvu)}{n} = \nu(\mvu).
	\end{align}

	\smallskip
	\noindent\textbf{Norm extension.}
	Symmetry and stationarity imply $\nu(-\mvu) = \nu(\mvu)$, and~\eqref{eq:shape-time-const} ensures integer homogeneity. The triangle inequality
	\begin{align*}
		\E \widehat T(\mvzero, n(\mvu+\mvv)) \le \E \widehat T(\mvzero, n\mvu) + \E\widehat T(\mvzero, n\mvv)
	\end{align*}
	implies subadditivity of $\nu$ upon dividing by $n$ and passing to the limit. Thus, setting $c_{\nu,+} := \sum_{i=1}^d \nu(\mve_i)$, we obtain
	\begin{align}\label{eq:shape-nu-Lipschitz}
		|\nu(\mvu) - \nu(\mvv)| \le \nu(\mvu-\mvv) \le c_{\nu,+}\norm{\mvu-\mvv}.
	\end{align}
	For a fixed $\mvu \ne \mvzero$,~\eqref{eq:shape-reference-sublinear} and~\eqref{eq:V-as-main} imply that, almost surely for all sufficiently large $n$,
	\begin{align*}
		\widehat T(\mvzero, n\mvu) \ge T(\mvzero, \fa(n\mvu)) - \fC_{\mvzero} \ge c_- \norm{\fa(n\mvu)} - \fC_{\mvzero}.
	\end{align*}
	Since $\fC_{\mvzero} < \infty$ almost surely, dividing by $n$ and taking the limit yields $\nu(\mvu) \ge c_- \norm{\mvu}$.
	We extend $\nu$ to $\dQ^d$ via rational homogeneity $\nu(\mvu/l) := \nu(\mvu)/l$ for integers $l \ge 1$. The Lipschitz bound~\eqref{eq:shape-nu-Lipschitz} guarantees a unique continuous extension to $\dR^d$. The norm properties and the bounds in~\eqref{eq:shape-nu-bounds} extend continuously, identifying $c_{\nu,-} = c_-$.

	\smallskip
	\noindent\textbf{Uniformity.}
	Fix a dyadic rational $\eta \in (0,1)$ and a finite $\eta$-net $\{\mvq_1, \ldots, \mvq_J\}$ of $[-2,2]^d$ consisting of points with dyadic coordinates. For all sufficiently large $j$, the scaled points $2^j\mvq_i$ belong to $\dZ^d$. For an integer $k > d$,~\eqref{eq:shape-reference-upper} and a union bound yield
	\begin{align*}
		\pr \Big( \exists~\ i \le J, \mvx \in B_\infty(2^j\mvq_i, \eta 2^j) : \widehat T(2^j\mvq_i, \mvx) > \widehat A \eta 2^j \Big) \le C_{\eta,k} 2^{-j(k-d)}.
	\end{align*}
	By the Borel--Cantelli lemma, all such local passage times are eventually bounded by $\widehat A \eta 2^j$. Moreover, clearing the dyadic denominators in~\eqref{eq:shape-time-const} yields
	\begin{align*}
		\max_{i \le J} |\widehat T(\mvzero, 2^j\mvq_i) - \nu(2^j\mvq_i)| = o(2^j)\ \text{ a.s.}
	\end{align*}
	For any $\mvx$ such that $2^j \le \norm{\mvx} < 2^{j+1}$, there exists an index $i$ satisfying $\norm{\mvx - 2^j\mvq_i} \le \eta 2^j$. The triangle inequality and~\eqref{eq:shape-nu-Lipschitz} imply, uniformly on this annulus,
	\begin{align*}
		|\widehat T(\mvzero, \mvx) - \nu(\mvx)| \le o(2^j) + (\widehat A + c_{\nu,+}) \eta 2^j.
	\end{align*}
	Letting $\eta \downarrow 0$ sequentially through a countable set of dyadics establishes
	\begin{align}\label{eq:shape-reference-uniform}
		\lim_{\norm{\mvx} \to \infty} \frac{|\widehat T(\mvzero, \mvx) - \nu(\mvx)|}{\norm{\mvx}} = 0\ \text{ a.s.}
	\end{align}
	Separating a fixed finite ball from its complement yields~\eqref{eq:shape-reference-uniform-ball}.
\end{proof}

\subsection{Endpoint corrections}

\begin{lem}[Cost of reaching a reference vertex]\label{lem:shape-endpoint-multiplier}
	There exists a stationary field of positive, finite random variables $(K_{\mvx})_{\mvx \in \dZ^d}$ such that
	\begin{align}\label{eq:shape-endpoint-multiplier}
		\fC_{\mvx} \le \frac{K_{\mvx}}{V_{\mvx}}, \quad K_{\mvx} \text{ is independent of } V_{\mvx}, \quad \E(K_{\mvx}^p) < \infty \quad (p>0).
	\end{align}
\end{lem}

\begin{proof}
	Let $\fb(\mvx)$ be the first favorable vertex in the deterministic enumeration relative to $\mvx$, excluding $\mvx$, and define $\rho^*_{\mvx} := \norm{\fb(\mvx) - \mvx}$. Similar to~\eqref{eq:shape-reference-radius}, $\pr(\rho^*_{\mvx} > r) \le C e^{-cr^d}$. We search in the same enumeration order for a vertex $\mvw \notin \{\mvx, \fb(\mvx)\}$ satisfying $V_{\mvw} > a$, $\go_{\mvx,\mvw} \le b$, and $\go_{\mvw,\fb(\mvx)} \le b$. Let $H_{\mvx} := \norm{\mvw-\mvx}$.

	Conditioned on all vertex weights except $V_{\mvx}$, distinct candidates use disjoint pairs of noise variables, succeeding independently with probability $\fp_b^2$. Let $N_r$ denote the number of favorable vertices in $B_\infty(\mvx,r) \setminus \{\mvx\}$. At most one candidate is excluded as $\fb(\mvx)$, so the binomial distribution of $N_r$ yields
	\begin{align}\label{eq:shape-connector-radius}
		\pr(H_{\mvx} > r) \le \E \big( e^{-\fp_b^2(N_r-1)_+} \big) \le e^{\fp_b^2} (1 - \fp_a + \fp_a e^{-\fp_b^2})^{|B_\infty(\mvx,r)|-1} \le C e^{-cr^d}.
	\end{align}
	If $V_{\mvx} > a$, then $\fC_{\mvx} = 0$. Otherwise, $\fa(\mvx) = \fb(\mvx)$, and the two-edge path through $\mvw$ provides the bound
	\begin{align*}
		\fC_{\mvx} \le \frac{b H_{\mvx}^\ga}{a V_{\mvx}} + \frac{b (H_{\mvx} + \rho^*_{\mvx})^\ga}{a^2} \le \frac{b}{a V_{\mvx}} \big( H_{\mvx}^\ga + (H_{\mvx} + \rho^*_{\mvx})^\ga \big).
	\end{align*}
	Define $K_{\mvx}$ as $(b/a)$ times the final parenthesis. By construction, $K_{\mvx}$ is independent of $V_{\mvx}$, translation covariant, and has finite moments of all positive orders by the tail bounds on $H_{\mvx}$ and $\rho^*_{\mvx}$. Countability ensures simultaneous existence for all $\mvx \in \dZ^d$.
\end{proof}

\begin{prop}[Convergence for arbitrary endpoints]
\label{prop:shape-transfer}
For every $\mvx\in\dR^d$,
\begin{align}\label{eq:shape-ray-prob}
\frac{T(\mvzero,\lceil n\mvx\rceil)}{n}\xrightarrow{\pr}\nu(\mvx).
\end{align}
	If~\ref{eq:shape-small-tail} in Theorem~\ref{thm:shape}  holds, then
	\begin{align}\label{eq:shape-endpoint-max}
		\frac{1}{n} \max_{\norm{\mvx} \le n} \fC_{\mvx} \xrightarrow{\pr} 0,
	\end{align}
	and consequently,
	\begin{align}\label{eq:shape-uniform-prob}
		\frac{1}{n} \max_{\norm{\mvx} \le n} |T(\mvzero,\mvx) - \nu(\mvx)| \xrightarrow{\pr} 0.
	\end{align}
\end{prop}

\begin{proof}
	Stationarity and the almost-sure finiteness of $\fC_{\mvzero}$ imply, for every deterministic sequence $\mvy_n\in\dZ^d$,
	$\pr(\fC_{\mvy_n}>\eps n)=\pr(\fC_{\mvzero}>\eps n)\to0$.
	For $\mvy_n=\lceil n\mvx\rceil$, $\mvx\in\dR^d$, the uniform conclusion~\eqref{eq:shape-reference-uniform-ball}, applied in a ball of radius $Cn$ with fixed $C>1+\norm{\mvx}$, gives
	\begin{align*}
		n^{-1}\widehat T(\mvzero,\mvy_n)-n^{-1}\nu(\mvy_n)\to 0
		\quad\text{a.s.}
	\end{align*}
	Since $\norm{\mvy_n-n\mvx}\le1$, the Lipschitz bound~\eqref{eq:shape-nu-Lipschitz} implies $n^{-1}\nu(\mvy_n)\to\nu(\mvx)$. Equation~\eqref{eq:shape-reference-comparison} now gives~\eqref{eq:shape-ray-prob}.

	Assume~\ref{eq:shape-small-tail} in Theorem~\ref{thm:shape} . The function $f(s) := s^d \pr(V^{-1} > s)$ is bounded and satisfies $\lim_{s\to\infty} f(s) = 0$. Setting $K := K_{\mvzero}$, the independence of $K$ and $V_{\mvzero}$ and the dominated convergence theorem yield
	\begin{align*}
		s^d \pr(\fC_{\mvzero} > s) \le s^d \pr\left(\frac{K}{V_{\mvzero}} > s\right) = \E(K^d f(s/K)) \to 0,
	\end{align*}
	since $\E(K^d) < \infty$. Therefore, for every $\eps > 0$,
	\begin{align*}
		\pr\bigg(\max_{\norm{\mvx}\le n} \fC_{\mvx} > \eps n\bigg) \le (2n+1)^d \pr(\fC_{\mvzero} > \eps n) \to 0.
	\end{align*}
	Combining this uniform endpoint bound with~\eqref{eq:shape-reference-comparison} and~\eqref{eq:shape-reference-uniform-ball} establishes~\eqref{eq:shape-uniform-prob}.
\end{proof}

\subsection{Necessity of the lower tail condition}

\begin{lem}[Lower bound on the final edge cost]\label{lem:shape-resistance}
	For $\mvx\in\dZ^d$, define
	\begin{align*}
		R_{\mvx} := \inf_{\mvy\ne\mvx} \frac{\norm{\mvy-\mvx}^\ga \go_{\mvy,\mvx}}{V_{\mvy}}.
	\end{align*}
	Then $0 < R_{\mvx} < \infty$ almost surely. By definition, $R_{\mvx}$ is independent of $V_{\mvx}$, and
	\begin{align*}
		T(\mvzero,\mvx) \ge \frac{R_{\mvx}}{V_{\mvx}}, \quad \mvx\ne\mvzero.
	\end{align*}
	Furthermore, there exists $\eta > 0$ such that, uniformly in $\mvx$,
	\begin{align*}
		\pr(R_{\mvx}<s) \le C s^\eta, \quad s>0.
	\end{align*}
\end{lem}

\begin{proof}
	Choose $d/\ga < \eta < \gc \wedge \theta$. The assumptions~\eqref{eq:V-as}--\eqref{eq:go-as} imply $\E(V^\eta) < \infty$ and $\pr(\go \le u) \le C_\eta u^\eta$ for all $u > 0$. A union bound gives
	\begin{align*}
		\pr(R_{\mvx}<s) \le C s^\eta \E(V^\eta) \sum_{\mvz\ne\mvzero} \norm{\mvz}^{-\ga\eta} \le C s^\eta.
	\end{align*}
	Taking the limit $s \downarrow 0$ yields positivity; evaluating the infimum at any fixed neighbor ensures finiteness. By definition, $R_{\mvx}$ is independent of $V_{\mvx}$, and any path terminating at $\mvx \ne \mvzero$ incurs a final edge cost of at least $R_{\mvx}/V_{\mvx}$.
\end{proof}

\begin{prop}[Necessary conditions for the inner inclusion]\label{prop:shape-necessity-prob}
    Let $\nu_*$ be a deterministic norm on $\dR^d$ with unit ball $B_{\nu_*}$. If
    \begin{align}\label{eq:shape-inner-assumed}
        \pr\big(\tfrac12 tB_{\nu_*}\subseteq\overline{\vB}_t\big)\to1 \text{ as }t\to\infty,
    \end{align}
    then $\pr(V\le u)=o(u^d)$ as $u\downarrow0$. If $\E(V^{-d})=\infty$, then, almost surely,
    \begin{align}\label{eq:shape-limsup}
        \limsup_{\norm{\mvx}_\infty\to\infty}\frac{T(\mvzero,\mvx)}{\norm{\mvx}_\infty}=\infty.
    \end{align}
    In particular, in this case the inclusion $\tfrac12 tB_{\nu_*}\subseteq\overline{\vB}_t$ fails for arbitrarily large $t$ almost surely.
\end{prop}

\begin{proof}
    Fix $b>0$ and put $q_b:=\pr(R_{\mvzero}\ge b)$, with $R_{\mvx}$ as in Lemma~\ref{lem:shape-resistance}. For a finite set $\gL\subset\dZ^d\setminus\{\mvzero\}$ and numbers $s_{\mvx}>0$, set
    \begin{align*}
        A_{\mvx}:=\{R_{\mvx}\ge b,\ V_{\mvx}\le s_{\mvx}\}, \qquad p_{\mvx}:=\pr(V\le s_{\mvx}), \qquad Z:=\sum_{\mvx\in\gL}\ind_{A_{\mvx}}, \qquad m:=\sum_{\mvx\in\gL}p_{\mvx}.
    \end{align*}
    Since $R_{\mvx}$ is independent of $V_{\mvx}$, we have $\E Z=q_bm$. For $\mvx\ne\mvy$, dropping the two conditions on the entrance resistances gives $\pr(A_{\mvx}\cap A_{\mvy})\le p_{\mvx}p_{\mvy}$. Thus $\E(Z^2)\le m+m^2$. By Cauchy--Schwarz and the last-edge bound,
    \begin{align}\label{eq:shape-hole-prob}
        \pr\Big(\exists\,\mvx\in\gL: T(\mvzero,\mvx)\ge b/s_{\mvx}\Big)\ge\pr(Z>0)\ge q_b^2\frac{m}{1+m}.
    \end{align}

    Choose $b$ with $q_b>0$ and $\gd>0$ with $[-\gd,\gd]^d\subseteq\tfrac12 B_{\nu_*}$. Take $\gL=B_\infty(\mvzero,\gd t)\setminus\{\mvzero\}$ and $s_{\mvx}=b/(2t)$. Since $\overline{\vB}_t\cap\dZ^d=\vB_t$, the event on the left of \eqref{eq:shape-hole-prob} precludes the inner inclusion in~\eqref{eq:shape-inner-assumed}. Hence $m=|\gL|\pr(V\le b/(2t))\to0$. As $|\gL|\asymp t^d$, this proves the first assertion.

    Now suppose $\E(V^{-d})=\infty$. Write $r_{\mvx}:=\norm{\mvx}_\infty$. For integers $M,k\ge1$ and $N\ge k$, take
    \begin{align*}
        \gL=\{\mvx:k\le r_{\mvx}\le N\}, \qquad s_{\mvx}=\frac{b}{M r_{\mvx}}.
    \end{align*}
    For every fixed $b>0$, the tail integral formula and the lattice shell count give
    \begin{align*}
        m=\sum_{r=k}^N\big((2r+1)^d-(2r-1)^d\big)\pr(V^{-1}\ge Mr/b)\longrightarrow\infty,
    \end{align*}
    since $\sum_{r\ge1}r^{d-1}\pr(V^{-1}\ge cr)=\infty$ for every $c>0$. Letting $N\to\infty$ in~\eqref{eq:shape-hole-prob} yields
    \begin{align*}
        \pr\big(\exists\,\mvx:r_{\mvx}\ge k,\ T(\mvzero,\mvx)\ge M r_{\mvx}\big)\ge q_b^2.
    \end{align*}
    The event on the left does not depend on $b$. By Lemma~\ref{lem:shape-resistance}, $q_b\uparrow1$ as $b\downarrow0$. Taking the intersection over all positive integers $M$ and $k$ proves~\eqref{eq:shape-limsup}.

    If the inner inclusion held for all sufficiently large $t$, then taking $t=2\nu_*(\mvx)$ would give $T(\mvzero,\mvx)\le2\nu_*(\mvx)$ for all sufficiently distant $\mvx$. This contradicts~\eqref{eq:shape-limsup} by equivalence of norms.
\end{proof}

\begin{proof}[Proof of Theorem~\ref{thm:shape}]
    Propositions~\ref{prop:shape-time-const} and~\ref{prop:shape-transfer} give~\eqref{eq:shape-ray-main} and the implication \ref{eq:shape-small-tail}~$\Rightarrow$~\ref{eq:shape-uniform-main}. Uniqueness of the limit in probability in~\eqref{eq:shape-ray-main} shows that $\nu$ is independent of the choice of reference vertices.

    Suppose~\ref{it:shape-moment} holds. By Lemma~\ref{lem:shape-endpoint-multiplier}, $\E(\fC_{\mvzero}^d)\le\E(K_{\mvzero}^d)\E(V^{-d})<\infty$. By stationarity, for each $\eta>0$,
    \begin{align*}
        \sum_{\mvx\ne\mvzero}\pr\big(\fC_{\mvx}>\eta\norm{\mvx}_\infty\big) &\le C\sum_{r\ge1}r^{d-1}\pr(\fC_{\mvzero}>\eta r)\le C\eta^{-d}\E(\fC_{\mvzero}^d)<\infty.
    \end{align*}
    The Borel--Cantelli lemma, applied along a sequence $\eta\downarrow0$, gives $\fC_{\mvx}=o(\norm{\mvx}_\infty)$ almost surely. Splitting the maximum into $\norm{\mvx}_\infty<R$ and $\norm{\mvx}_\infty\ge R$ and letting $n\to\infty$ followed by $R\to\infty$ gives $\max_{\norm{\mvx}_\infty\le n}\fC_{\mvx}=o(n)$ almost surely. Equations~\eqref{eq:shape-reference-comparison} and~\eqref{eq:shape-reference-uniform-ball} now give~\ref{it:shape-uniform-as}.

    We prove both implications from uniform convergence to the shape inclusions. Fix $\eps\in(0,1)$, choose $L>1+\max\{c_-^{-1},c_{\nu,-}^{-1}\}$, and put $n_t=\lceil Lt\rceil$. By~\eqref{eq:V-as-main}, almost surely $\vB_t\subseteq B_\infty(\mvzero,n_t)$ for all sufficiently large $t$. On this event, if $n_t U_{n_t}\le\eps t/2$, then every $\mvy\in\overline{\vB}_t$ is within $\ell_\infty$-distance $1/2$ of some $\mvx\in\vB_t$, so that
    \begin{align*}
        \nu(\mvy)\le T(\mvzero,\mvx)+\eps t/2+c_{\nu,+}/2\le(1+\eps)t
    \end{align*}
    for all sufficiently large $t$. Conversely, if $\nu(\mvy)\le(1-\eps)t$, rounding each coordinate of $\mvy$ to the nearest integer gives $\mvx\in B_\infty(\mvzero,n_t)$ by~\eqref{eq:shape-nu-bounds}, and
    \begin{align*}
        T(\mvzero,\mvx)\le\nu(\mvy)+c_{\nu,+}/2+\eps t/2\le t.
    \end{align*}
    Thus $\mvy\in\overline{\vB}_t$. Since $n_t/t\to L$, this proves \ref{eq:shape-uniform-main}~$\Rightarrow$~\ref{eq:shape-main} and \ref{it:shape-uniform-as}~$\Rightarrow$~\ref{it:shape-inclusions-as}. In the latter case one may take a countable sequence $\eps\downarrow0$ and use monotonicity in $\eps$. Finally, taking $\eps=1/2$ in the two inner inclusions and applying Proposition~\ref{prop:shape-necessity-prob} gives \ref{eq:shape-main}~$\Rightarrow$~\ref{eq:shape-small-tail} and \ref{it:shape-inclusions-as}~$\Rightarrow$~\ref{it:shape-moment}.
\end{proof}

\begin{rem}[Endpoint moments and convergence]\label{rem:shape-prob-scope}
For every $p>0$ and distinct $\mvu,\mvv\in\dZ^d$,
\begin{align}\label{eq:shape-fixed-moment}
\E(T(\mvu,\mvv)^p)<\infty\quad\Longleftrightarrow\quad\E(V^{-p})<\infty.
\end{align}
Sufficiency follows from $T(\mvu,\mvv)\le\fC_{\mvu}+\widehat T(\mvu,\mvv)+\fC_{\mvv}$,~\eqref{eq:shape-reference-moment}, and Lemma~\ref{lem:shape-endpoint-multiplier}. For necessity, the final edge of any path to $\mvv$ gives $T(\mvu,\mvv)\ge R_{\mvv}/V_{\mvv}$, where $R_{\mvv}$ is defined in Lemma~\ref{lem:shape-resistance}. Choose $b_0>0$ such that $\pr(R_{\mvv}\ge b_0)>0$. Since $R_{\mvv}$ is independent of $V_{\mvv}$,
\begin{align*}
\E(T(\mvu,\mvv)^p)\ge b_0^p\pr(R_{\mvv}\ge b_0)\E(V^{-p}),
\end{align*}
which proves necessity.
The two criteria in Theorem~\ref{thm:shape} are distinct.
If $\pr(V\le u)\asymp u^d/\log(1/u)$ as $u\downarrow0$, then the shape theorem holds in probability, but $\E(V^{-d})=\infty$ and~\eqref{eq:shape-limsup} holds almost surely.
If $\pr(V\le u)\asymp u^d$ as $u\downarrow0$, then $\E(V^{-p})<\infty$ for every $0<p<d$. Taking $s_{\mvx}=b/(2t)$ as in the proof of Proposition~\ref{prop:shape-necessity-prob} gives $m\asymp1$. Hence~\eqref{eq:shape-hole-prob} yields $\limsup_{t\to\infty}\pr(\tfrac12 tB_\nu\subseteq\overline{\vB}_t)<1$.
\end{rem}

\section{Boundary analysis}\label{sec:boundary}

This section proves Theorem~\ref{thm:boundary-main}. We consider the boundaries $\ga\gc=d$, $\ga\theta=d$, $\ga\gc=2d$, and $\ga\theta=2d$. The assumptions are stated separately and Table~\ref{tab:boundary-summary} summarizes the estimates below.

\begin{table}[htbp]
	\centering
	\small \renewcommand{\arraystretch}{1.1}
	\begin{tabular}{@{}lll@{}}
		\toprule
		Boundary & Conditions & Estimate for $T_n$ \\
		\midrule
		$\ga\gc=d$
		         & \begin{tabular}[c]{@{}l@{}}$\E(\go^{-\gc-\eta})<\infty$; Proposition~\ref{prop:bd-hub-escape}, Theorem~\ref{thm:bd-escape}\end{tabular}
		         & \begin{tabular}[c]{@{}l@{}}$0$ if $\fb_{\mathrm H}=\infty$,\\ $\Theta_{\pr}(1)$ if $\fb_{\mathrm H}<\infty$\end{tabular} \\
		\midrule
		$\ga\theta=d$
		         & \begin{tabular}[c]{@{}l@{}}$\theta<\gc<2\theta$; Corollary~\ref{cor:bd-edge-escape}\end{tabular}
		         & \begin{tabular}[c]{@{}l@{}}$0$ if $\fb_{\mathrm E}=\infty$,\\ $\Theta_{\pr}(1)$ if $\fb_{\mathrm E}<\infty$\end{tabular} \\
		\addlinespace
		         & \begin{tabular}[c]{@{}l@{}}$\E(V^{2\theta+\eta})<\infty$, $\fb_{\mathrm E}<\infty$; Corollary~\ref{cor:bd-edge-escape-log}\end{tabular}
		         & $(\log n)^{1+o_{\pr}(1)}$ \\
		\midrule
		$\ga\gc=2d$
		         & \begin{tabular}[c]{@{}l@{}}
			           $\gc<2\theta$, $L_{\mathrm c}\equiv1$,
			           $\pr(V>v)\asymp v^{-\gc}$;
			           Corollary~\ref{cor:bd-hub-critical-match}
		           \end{tabular}
		         & $\Theta_{\pr}(\log n)$ \\
		\addlinespace
		         & \begin{tabular}[c]{@{}l@{}}
			           $\gc<2\theta$, $\sum_{k\ge1}h(2^k)<\infty$;
			           Lemma~\ref{lem:bd-hub-positive}
		           \end{tabular}
		         & $\Theta_{\pr}(1)$ \\
		\midrule
		$\ga\theta=2d$
		         & \begin{tabular}[c]{@{}l@{}}$\E(V^p)<\infty$ for some $p>\theta$;~\eqref{eq:bd-edge-2d-matching}; Corollary~\ref{cor:bd-edge-2d-match}\end{tabular}
		         & $\exp\big(\Theta_{\pr}(\sqrt{\log n})\big)$ \\
		\bottomrule\\
	\end{tabular}
    \caption{Boundary estimates under the hypotheses of the cited results. Throughout, $\E(\go^{\gz})<\infty$ for some $\gz>0$.}
	\label{tab:boundary-summary}
\end{table}

\subsection{Assumptions at the boundaries}
In this section, let
\begin{align}\label{eq:bd-cost}
	\cost(r):=r^\ga L_{\mathrm c}(r),\quad
	W_{\mvx,\mvy}:=\cost(\norm{\mvx-\mvy}) \frac{\go_{\mvx,\mvy}}{V_{\mvx}V_{\mvy}},
	\quad \mvx\ne\mvy,
\end{align}
where $L_{\mathrm c}$ is positive and slowly varying at infinity.
When regular variation of a tail is required, we assume
\begin{align}
	\pr(V>v)      & \sim v^{-\gc}L_V(v),\quad v\to\infty,
	\label{eq:bd-V-rv}                                             \\
	\pr(\go\le u) & \sim u^\theta L_{\go}(1/u),\quad u\downarrow0,
	\label{eq:bd-noise-rv}
\end{align}
where $L_V$ and $L_{\go}$ are positive and slowly varying at infinity.
Each result specifies which of these assumptions is used.

Note that for every $\eta\in(0,\ga)$ there is $C_\eta<\infty$ such that
\begin{align}\label{eq:bd-power-comparison}
	C_\eta^{-1}r^{\ga-\eta}
	\le\cost(r)\le C_\eta r^{\ga+\eta},\quad r\in\dN.
\end{align}
We also use Breiman's product-tail estimate~\cite{Breiman1965}
\begin{align}\label{eq:bd-product-tail}
	\pr(XY>z)\sim\E(Y^a)\cdot \pr(X>z)
\end{align}
when $X,Y$ are independent and positive, $\pr(X>z)$ is regularly varying with index $-a<0$, and $\E(Y^{a+\eta})<\infty$ for some $\eta>0$.
Conditioning on $Y$ and applying Potter bounds to the regularly varying tail of $X$ gives an integrable bound for $\pr(X>z/Y)/\pr(X>z)$. Finally, dominated convergence proves the estimate~\eqref{eq:bd-product-tail}. We use the uniform convergence theorem, Potter bounds, asymptotic inversion, and the Laplace form of Karamata's theorem from~\cite{BGT1987} throughout this section. Write
\begin{align*}
	\tau_\infty:=\inf\{t\ge0:|\vB_t|=\infty\},
	\quad \inf\varnothing:=\infty.
\end{align*}

\subsection{Hub escape boundary}

Every nonempty path from a vertex uses an incident edge. A positive infimum of the incident edge costs therefore bounds all nontrivial passage times from that vertex below. If a vertex has infinitely many incident edges of cost at most $t$, its time-$t$ ball is infinite. With $V$ and $\go$ independent and having their original laws, define
\begin{align}\label{eq:bd-J}
	\cJ := \sum_{\mvz\ne\mvzero} \pr\big(V \ge \cost(\norm{\mvz})\go\big).
\end{align}

\begin{lem}[Incident-edge criterion]\label{lem:bd-incident}
	Under~\eqref{eq:bd-cost}, if $\cJ < \infty$, then almost surely
	\begin{align*}
		\inf_{\mvy\ne\mvx}W_{\mvx,\mvy} > 0 \text{ for every }\mvx\in\dZ^d.
	\end{align*}
	If $\cJ = \infty$, then almost surely every vertex has infinitely many incident edges of cost at most $t$, simultaneously for all $t > 0$. In particular, $\vD_t = \infty$ for all $t > 0$.
\end{lem}
\begin{proof}
	For fixed $b > 1$ and $A > 0$, shell summation and regular variation of $\cost$ yield
	\begin{align}\label{eq:bd-incident-series}
		\cJ < \infty \quad\Longleftrightarrow\quad \sum_{j\ge1}b^{jd}\pr\big(V \ge A\cdot \cost(b^j)\go\big) < \infty.
	\end{align}
	To justify the multiplier $A$, use $\cost(b^{j+m})/\cost(b^j) \to b^{m\ga}$; choosing $m$ sufficiently large brackets it by index shifts of $\pm m$. The cost is uniformly comparable on each shell $b^j \le \norm{\mvz} < b^{j+1}$, and finite index shifts preserve convergence.

	Conditional on $V_{\mvx} = v$, the incident-edge events are independent and
	\begin{align*}
		\pr(W_{\mvx,\mvy} \le t \mid V_{\mvx} = v) = \pr\big(V \ge (tv)^{-1}\cost(\norm{\mvy-\mvx})\go\big).
	\end{align*}
	If $\cJ < \infty$, their sum at $t = 1$ is finite by~\eqref{eq:bd-incident-series}. As $t\downarrow0$, each conditional probability tends to zero and is dominated by its value at $t=1$. Dominated convergence and the union bound therefore show that the conditional probability of an incident-edge infimum equal to zero is zero. If $\cJ = \infty$, the conditional Borel--Cantelli lemma gives infinitely many such edges. The conclusion follows by taking countable intersections over vertices and positive rational $t$.
\end{proof}

\begin{prop}[The boundary $\ga\gc=d$]\label{prop:bd-hub-escape}
	Suppose $\ga\gc=d$,~\eqref{eq:bd-V-rv} holds, and $\E(\go^{-\gc-\eta}) < \infty$ for some $\eta > 0$. Define
	\begin{align}\label{eq:bd-IH}
		\fb_{\mathrm H} := \int_2^\infty L_{\mathrm c}(r)^{-\gc}L_V(\cost(r))\,\frac{dr}{r}.
	\end{align}
	For every $\mvx\ne\mvy$, $T(\mvx,\mvy) = 0$ almost surely if and only if $\fb_{\mathrm H} = \infty$. If $\fb_{\mathrm H} < \infty$, all incident-edge infima, and hence all passage times between distinct vertices, are positive almost surely. The same conclusions hold under $\pr(V>v) \asymp v^{-\gc}$ and $\E(\go^{-\gc}) < \infty$, setting $L_V\equiv 1$ in~\eqref{eq:bd-IH}.
\end{prop}
\begin{proof}
	By~\eqref{eq:bd-product-tail}, $\pr(V \ge z\go) \sim \E(\go^{-\gc})z^{-\gc}L_V(z)$. Thus $\cJ < \infty$ if and only if $\fb_{\mathrm H} < \infty$, and Lemma~\ref{lem:bd-incident} proves the convergent case.

	Suppose $\fb_{\mathrm H} = \infty$. Fix $\mvx\ne\mvzero$, $\eps > 0$, and $b < \infty$ such that $p_b := \pr(\go \le b) > 0$. Conditional on $V_{\mvzero},V_{\mvx}$, choose $K > 0$ so that, for all sufficiently distant $\mvz$, the event
	\begin{align*}
		\cA_{\mvz} := \{\go_{\mvzero,\mvz} \le b,\ \go_{\mvz,\mvx} \le b,\ V_{\mvz} \ge K\cost(\norm{\mvz})\}
	\end{align*}
	implies $W_{\mvzero,\mvz} + W_{\mvz,\mvx} \le 2\eps$. Such a $K$ exists by regular variation of $\cost$. These events are conditionally independent, and, with $r = \norm{\mvz}$,
	\begin{align*}
		\pr(\cA_{\mvz} \mid V_{\mvzero}, V_{\mvx}) = p_b^2\pr(V \ge K\cost(r)) \asymp r^{-d}L_{\mathrm c}(r)^{-\gc}L_V(\cost(r)),
	\end{align*}
	where the comparison constants may depend on the conditioned marks and $\eps$. Their sum diverges, so the conditional Borel--Cantelli lemma gives $T(\mvzero,\mvx) \le 2\eps$ almost surely. Letting $\eps\downarrow 0$ and applying translation invariance and countability completes the proof.

	Under two-sided power bounds, the same construction proves divergence. For convergence, use $\pr(V \ge z\go) \le Cz^{-\gc}\E(\go^{-\gc})$ and sum over shells.
\end{proof}

\begin{cor}[Pure-power cost]\label{cor:bd-pure-power}
	Suppose $L_{\mathrm c}\equiv 1$, and let $a = d/\ga$. Then
	\begin{align}\label{eq:bd-pure-moment}
		\cJ < \infty \quad\Longleftrightarrow\quad \E(V^a) < \infty \text{ and } \E(\go^{-a}) < \infty.
	\end{align}
	If $\ga\gc=d$ and $\E(\go^{-\gc}) < \infty$, then $T(\mvx,\mvy) = 0$ for all lattice pairs almost surely if and only if $\E(V^\gc) = \infty$. When $\E(V^\gc) < \infty$, all passage times between distinct vertices are positive almost surely.
\end{cor}
\begin{proof}
	Let $N(s) := \#\{\mvz\ne\mvzero : \norm{\mvz}^\ga \le s\}$. Since $N(s) = 0$ for $s < 1$ and $N(s) \asymp s^a$ for $s \ge 1$, Tonelli's theorem yields
	\begin{align*}
		\cJ = \E(N(V/\go)) < \infty \quad\Longleftrightarrow\quad \E((V/\go)^a) < \infty.
	\end{align*}
	Independence proves~\eqref{eq:bd-pure-moment}. If $a = \gc$ and $\E(V^\gc)=\infty$, the same counting argument gives
	\begin{align*}
		\sum_{\mvz\ne\mvzero}\pr(V > K\norm{\mvz}^\ga) = \infty \text{ for every }K > 0.
	\end{align*}
	The two-edge events in the preceding proof therefore have a divergent conditional probability sum, incorporating the restrictions on both noises. The conditional Borel--Cantelli lemma establishes the zero-metric conclusion. The finite-moment case follows from Lemma~\ref{lem:bd-incident}.
\end{proof}

\begin{rem}\label{rem:bd-pure-integrals}
	For $L_{\mathrm c}\equiv 1$, the integral in~\eqref{eq:bd-IH} satisfies
	\begin{align*}
		\int_2^\infty L_V(r^\ga)\,\frac{dr}{r} = \frac{1}{\ga}\int_{2^\ga}^\infty L_V(v)\,\frac{dv}{v}.
	\end{align*}
	Assuming~\eqref{eq:bd-V-rv}, this integral is finite if and only if $\E(V^\gc) < \infty$. For $\ga\theta=d$,~\eqref{eq:bd-pure-moment} implies $\cJ < \infty$ if and only if $\E(\go^{-\theta}) < \infty$, provided $\E(V^\theta) < \infty$. Under~\eqref{eq:bd-noise-rv}, this is equivalent to $\int_1^\infty L_{\go}(v)\,\frac{dv}{v} < \infty$. These equivalences govern incident edges; establishing a zero metric requires the continuation argument of Theorem~\ref{thm:bd-escape}.
\end{rem}

\subsection{Hub chains and the two hub boundaries}

The first estimate uses~\eqref{eq:bd-V-rv} and a positive moment of $\go$. It applies for every $\ga>0$ and will also be used below $\ga\gc=2d$. Under~\eqref{eq:bd-V-rv}, choose an increasing function $\fa(R)$ such that
\begin{align}\label{eq:bd-quantile}
	R^d\pr(V>\fa(R))\to1 \text{ as } R\to\infty,
\end{align}
and define
\begin{align}\label{eq:bd-h}
	h(R):=\frac{\cost(R)}{\fa(R)^2}.
\end{align}
Since the tail probability $\pr(V>v)$ is regularly varying, $\fa(R)$ is a regularly varying function with index $d/\gc$. Thus, $h(R)$ is a regularly varying function with index $\ga-2d/\gc$.

\begin{lem}[Upper order statistics]\label{lem:bd-maxima}
	Assume~\eqref{eq:bd-V-rv}. Fix an integer $\ell\ge1$ and $a_0>0$ with $\pr(V>a_0)>0$. Let $M_R^{(\ell)}$ denote the $\ell$-th largest among $N$ independent vertex weights, where $c_1R^d \le N \le c_2R^d$ for fixed $0<c_1<c_2<\infty$. For all sufficiently large $R$,
	\begin{align}\label{eq:bd-max-moment}
		\pr(M_R^{(\ell)}\le a_0)                                 & \le Ce^{-cR^d},\notag         \\
		\E\big((M_R^{(\ell)})^{-p} \ind\{M_R^{(\ell)}>a_0\}\big) & \le C_p\fa(R)^{-p},\quad p>0.
	\end{align}
	Furthermore,
	\begin{align*}
		\lim_{b\downarrow0}\limsup_{R\to\infty} \pr(M_R^{(\ell)}<b\fa(R))=0.
	\end{align*}
	These estimates remain valid when sampling from a periodic subset with positive density, uniformly over translations.
More generally, the same conclusions hold under two-sided comparison with a regularly varying reference tail: for some $v_0,c_-,c_+>0$,
\begin{align}\label{eq:bd-reference-tail}
 c_-\overline F_*(v)\le\pr(V>v)\le c_+\overline F_*(v),\quad v\ge v_0,
 \qquad \overline F_*(v)=v^{-\gc}L_*(v),
\end{align}
where $L_*$ is positive and slowly varying and $\overline F_*$ is eventually nonincreasing. In this case, use an increasing reference scale $\fa$ satisfying
\begin{align}\label{eq:bd-reference-scale}
 R^d\overline F_*(\fa(R))\to 1.
\end{align}
This scale is regularly varying with index $d/\gc$. Neither regular variation of the actual tail nor~\eqref{eq:bd-quantile} for that tail is required in this alternative.
\end{lem}
\begin{proof}
Use the reference tail in~\eqref{eq:bd-reference-tail}, taking
$\overline F_*(v)=\pr(V>v)$ in the regularly varying case. Write
$a=\fa(R)$ and fix $\eta\in(0,\gc)$. After increasing $v_0>a_0$,
Potter bounds and the normalization of $a$ give, uniformly in the
allowed $N$ and sufficiently large $R$,
\begin{align*}
 N\pr(V>a/u)\ge cR^d\overline F_*(a/u)
 \ge c'u^{\gc-\eta},\quad 1\le u\le a/v_0.
\end{align*}
For $B\sim\mathrm{Bin}(N,\pi)$, $N\ge\ell$, the elementary bound
$\pr(B<\ell)\le C_\ell e^{-N\pi/2}$ therefore yields
\begin{align*}
 \pr(M_R^{(\ell)}<a/u)\le
 \begin{cases}
 C_\ell e^{-cu^{\gc-\eta}},&1\le u\le a/v_0,\\
 Ce^{-cR^d},&a/v_0<u\le a/a_0.
 \end{cases}
\end{align*}
The second line uses the fixed threshold $v_0$. The same binomial
bound at $a_0$ proves the first assertion of~\eqref{eq:bd-max-moment}.
These bounds also apply to distributions with atoms. For each fixed
$p>0$, integration gives
\begin{align*}
    &\E\big((a/M_R^{(\ell)})^p\ind\{M_R^{(\ell)}>a_0\}\big)\\
    &\qquad\qquad\le1+Cp\int_1^\infty u^{p-1}e^{-cu^{\gc-\eta}}\,du
       +C(a/a_0)^pe^{-cR^d}\le C_p,
\end{align*}
since $a$ grows at most polynomially. All constants are independent
of $R,N$ and the sampling location. Taking $u=1/b$, then $R\to\infty$
and $b\downarrow0$, proves the limit assertion. A fixed periodic
subset of positive density changes only the volume constants,
uniformly over translations.
\end{proof}

If $\E(\go^\gz)<\infty$ for some $\gz>0$, choose $\ell\gz>1$. For $X=\go$ or $\go+\go'$ and independent copies $X_j$,
\begin{align*}
 \pr\!\left(\min_{j\le\ell}X_j>t\right)
 \le1\wedge(\E X^\gz)^\ell t^{-\ell\gz},
\end{align*}
so both noise minima have finite means. As in~\cite[Section~5.1]{CDK26upper}, we retain $\ell$ heavy vertices per scale and minimize the connecting noises.

\begin{prop}[Hub-chain bound]\label{prop:bd-hub-chain}
Assume~\eqref{eq:bd-V-rv}, or the reference-tail alternative~\eqref{eq:bd-reference-tail} of Lemma~\ref{lem:bd-maxima}, and $\E(\go^\gz)<\infty$ for some $\gz>0$. In the alternative, define $h$ by~\eqref{eq:bd-h} using the reference scale~\eqref{eq:bd-reference-scale}.
	The passage time satisfies
	\begin{align}\label{eq:bd-hub-chain}
		T_n = O_{\pr}\left(1 + \sum_{k=1}^{\lceil\log_2(2+n)\rceil} h(2^k)\right).
	\end{align}
	If
	\begin{align}\label{eq:bd-hub-summable}
		\sum_{k\ge1} h(2^k) < \infty,
	\end{align}
	then an infinite self-avoiding path of finite cost exists from every vertex almost surely. Consequently, $\tau_\infty < \infty$ almost surely, and the sequence $(T_n)$ is tight.
\end{prop}
\begin{proof}
In either tail formulation, Lemma~\ref{lem:bd-maxima} applies and
$\fa$ is regularly varying. Since $\cost$ has positive index $\ga$,
Potter bounds also give, for each fixed $C_*>0$,
\begin{align*}
 \sup_{\substack{1\le r\le C_*s,\ r\in\dN}}\cost(r)
 \le C\cost(s),\quad s\ge s_0.
\end{align*}
The finitely many bounded distances are absorbed because
$\cost(s)\to\infty$. Thus even short hops between consecutive annuli
have this cost bound, uniformly in their locations and the endpoint
separation.
	Fix $a_0 > 0$ such that $\pr(V > a_0) > 0$, and let $r_0$ be a large dyadic integer. Set $\mvm := \lceil n\mvx\rceil$ and $R := \norm{\mvm}$. Construct disjoint half-open annuli around each endpoint with inner radii $r_0, 2r_0, \ldots$ up to a radius comparable to $R/64$, along with a central box of radius $R/16$ centered at a lattice point nearest to $\mvm/2$. For sufficiently large $n$, these sets are pairwise disjoint.

Retain the $\ell$ heaviest vertices in each set, breaking ties deterministically. From each endpoint, choose successive vertices by minimizing the outgoing noise; join the terminal vertices through the central candidate minimizing the two-noise sum. Conditional on all vertex weights and the preceding noise history, each outgoing minimum uses fresh independent noises and has a fixed finite mean. The central minimum likewise uses $2\ell$ fresh noises. These observations justify the following estimates despite the adaptive choices.

	Let $\cA$ be the event that the vertex weights of both endpoints and all selected $\ell$-th order statistics exceed $a_0$. Then
	\begin{align*}
		\pr(\cA^c) \le 2\pr(V \le a_0) + Ce^{-cr_0^d}.
	\end{align*}
	For consecutive annuli with radii comparable to $s$, taking the conditional expectation over the noises and applying~\eqref{eq:bd-max-moment} yields
	\begin{align*}
		\E(W_{\mvx_i,\mvx_{i+1}}\ind_{\cA}) \le C\cost(s)\prod_{j=i}^{i+1} \E\big((M_j^{(\ell)})^{-1}\ind\{M_j^{(\ell)}>a_0\}\big) \le Ch(s),
	\end{align*}
	where $\mvx_i$ denotes the selected vertex and $M_i^{(\ell)}$ the corresponding order statistic. Use $\cA\subseteq\{M_i^{(\ell)},M_{i+1}^{(\ell)}>a_0\}$ and independence of the two annular order statistics for the factorization. The central connection cost is bounded by
	\begin{align*}
		\frac{C\cost(R)}{M_{\rm C}^{(\ell)}} \biggl(\frac{1}{M_{\rm L}^{(\ell)}} + \frac{1}{M_{\rm R}^{(\ell)}}\biggr) \min_{j\le\ell}(\go_{\mvu,\mvz_j} + \go_{\mvz_j,\mvv}).
	\end{align*}
	Since the three order statistics originate from disjoint sets, the expected cost of this central connection on $\cA$ is at most $Ch(R)$. The two initial edges have a bounded expected cost on $\cA$, depending solely on $a_0$ and $r_0$. Thus, the total cost $S_n$ of the constructed path satisfies
	\begin{align*}
		\E(S_n\ind_{\cA}) \le C_{a_0,r_0} \biggl(1 + \sum_{k=1}^{\lceil\log_2(2+n)\rceil} h(2^k)\biggr).
	\end{align*}
	Since $T_n \le S_n$, choosing $a_0$ sufficiently small and $r_0$ sufficiently large, and applying Markov's inequality yields~\eqref{eq:bd-hub-chain}.

	To construct an infinite path, apply the same selection procedure across all dyadic annuli centered at a fixed vertex. By~\eqref{eq:bd-max-moment} and the Borel--Cantelli lemma, $M_i^{(\ell)} \le a_0$ occurs for only finitely many annuli almost surely. The expected sum of the hop costs restricted to $M_i^{(\ell)}, M_{i+1}^{(\ell)} > a_0$ is bounded by $C\sum_k h(2^k)$, which is finite under~\eqref{eq:bd-hub-summable}. The finitely many remaining hops incur a finite cost almost surely. Because the annuli are disjoint, the resulting path is self-avoiding. Taking a countable intersection over all starting vertices completes the proof.
\end{proof}

The conclusion~\eqref{eq:bd-hub-chain} holds in probability; an unconditional first-moment bound requires an integrability assumption on the lower tail of $V$.

\begin{lem}\label{lem:bd-hub-positive}
	Assume~\eqref{eq:bd-cost},~\eqref{eq:log-tail-assumptions}, $\ga\gc=2d$, and $\gc<2\theta$. Then $\cJ<\infty$ and, almost surely,
	\begin{align*}
		\inf_{\mvy\ne\mvx}T(\mvx,\mvy)
		\ge\inf_{\mvy\ne\mvx}W_{\mvx,\mvy}>0
		\text{ for every }\mvx\in\dZ^d.
	\end{align*}
	In particular, $\tau_\infty>0$ a.s. If, in addition, either~\eqref{eq:bd-V-rv} or~\eqref{eq:bd-reference-tail} holds, $h$ is defined with the corresponding scale,~\eqref{eq:bd-hub-summable} holds, and $\E(\go^\gz)<\infty$ for some $\gz>0$, then $T_n=\Theta_{\pr}(1)$ and $0<\tau_\infty<\infty$ a.s.
\end{lem}
\begin{proof}
	Choose $\eta\in(\gc/2,\gc\wedge\theta)$. Then
	$\E(V^\eta)<\infty$, $\pr(\go\le u)\le Cu^\eta$ for $u>0$, and
	$\ga\eta>d$. Hence
	\begin{align*}
		\cJ\le C\E(V^\eta)
		\sum_{\mvz\ne\mvzero}\cost(\norm{\mvz})^{-\eta}<\infty.
	\end{align*}
	The sum is finite by~\eqref{eq:bd-power-comparison}. Apply Lemma~\ref{lem:bd-incident} and use the first edge of each nonempty path. For times below the incident-edge infimum at the origin, $\vB_t=\{\mvzero\}$. The last assertion follows from Proposition~\ref{prop:bd-hub-chain}.
\end{proof}

\begin{cor}[Logarithmic corrections at $\ga\gc=2d$]
	\label{cor:bd-hub-critical}
	Suppose $\ga\gc=2d$, $\gc<2\theta$, and~\eqref{eq:log-tail-assumptions} holds. Assume also $\E(\go^\gz)<\infty$ for some $\gz>0$.  For $b,u\in\dR$, assume
	\begin{align*}
		L_{\mathrm c}(r)\asymp(\log r)^b,\quad
		\pr(V>v)\asymp v^{-\gc}(\log v)^u.
	\end{align*}
	Set $\gs:=b-2u/\gc$. Then
	\begin{align}\label{eq:bd-hub-log-orders}
		T_n=
		\begin{cases}
			O_{\pr}((\log n)^{1+\gs}), & \gs>-1, \\
			O_{\pr}(\log\log n),       & \gs=-1, \\
			\Theta_{\pr}(1),           & \gs<-1.
		\end{cases}
	\end{align}
	If $\gs<-1$, then $0<\tau_\infty<\infty$ almost surely.
	In particular, $L_{\mathrm c}\equiv1$ and $\pr(V>v)\asymp v^{-\gc}$ give $T_n=O_{\pr}(\log n)$.
\end{cor}
\begin{proof}
Use the reference-tail alternative of Lemma~\ref{lem:bd-maxima} with
$\overline F_*(v)=v^{-\gc}(\log v)^u$ for large $v$. Then
\begin{align*}
 \fa(R)\asymp R^{d/\gc}(\log R)^{u/\gc},\qquad
 h(2^k)\asymp k^{\gs},
\end{align*}
with constants independent of $R,k$. Thus the sum in
Proposition~\ref{prop:bd-hub-chain} is of order at most
$(\log n)^{1+\gs}$ for $\gs>-1$, $\log\log n$ for $\gs=-1$,
and one for $\gs<-1$. Constants may depend on the fixed $b,u$,
but not on $n$. In the last case the full series is summable,
so the proposition gives a finite explosion time, while
Lemma~\ref{lem:bd-hub-positive} gives its positivity and the
order-one lower bound. Regular variation is used only for the
reference tail; the actual tail need only satisfy the stated comparison.
\end{proof}

These estimates cover the boundaries II--$\mathrm{IV}_{\mathrm H}$ and II--III, including $\gc=\theta$.

\subsection{Escape below $\ga\gc=2d$}

Assume $\E(\go^\gz)<\infty$ for some $\gz>0$ throughout this subsection. The following result applies on $\ga\gc=d$ and on the part of $\ga\theta=d$ where $\gc<2\theta$. In this regime, the hub-chain costs are summable, and the incident-edge criterion determines whether the metric collapses to zero or satisfies $T_n=\Theta_{\pr}(1)$. To construct a path between two fixed endpoints, the proof partitions the vertex set to isolate large weights and manage the subsequent connections independently.

\begin{thm}[Criteria for $\ga\gc<2d$]\label{thm:bd-escape}
	Assume~\eqref{eq:bd-V-rv}, $\ga\gc<2d$ and  $\E(\go^\gz)<\infty$ for some $\gz>0$. Then
	\begin{align*}
		\cJ=\infty & \quad\Longrightarrow \quad
		T(\mvx,\mvy)=0\text{ for all lattice pairs almost surely}, \\
		\cJ<\infty & \quad\Longrightarrow \quad
		T_n=\Theta_{\pr}(1),\quad
		0<\tau_\infty<\infty\text{ almost surely.}
	\end{align*}
\end{thm}
\begin{proof}
	The index $\ga-2d/\gc$ of $h$ is negative, so~\eqref{eq:bd-hub-summable} holds and
	\begin{align*}
		H(R):=\sup_{r\ge R}\sum_{k\ge0}h(2^kr)\to0.
	\end{align*}
	The case $\cJ<\infty$ follows from Lemma~\ref{lem:bd-incident} and Proposition~\ref{prop:bd-hub-chain}. Suppose $\cJ=\infty$. Fix distinct $\mvx,\mvy$, $\eps>0$, $a_0>0$ with $p_0:=\pr(V>a_0)>0$, and an integer $\ell>1/\gz$. Use deterministic orderings to resolve all choices. Partition $\dZ^d\setminus\{\mvx,\mvy\}$ into five classes
	\begin{align*}
		\Lambda_i:=\{\mvz:z_1\equiv i-1\pmod5\} \setminus\{\mvx,\mvy\},\quad 1\le i\le5.
	\end{align*}

	Let $\mvu\in\Lambda_1$ have $V_{\mvu}\ge a_0$ and lie in the concentric half of a box $Q$ of radius $R$. In $\Lambda_2\cap Q$, use dyadic annuli about $\mvu$ from a fixed radius $r_0$ to a radius comparable to $R/4$. Retain the $\ell$ largest weights in each annulus and minimize the successive connecting noises. Let $S_Q$ be the resulting cost and $\mvz_Q$ its terminal vertex. Conditioned on the first retained order statistic exceeding $A\ge\fa(r_0)$, the expected cost, restricted to the event that all subsequent retained order statistics exceed $a_0$, is bounded by
	\begin{align*}
		C\cdot \cost(r_0)/(a_0A)+C\cdot H(r_0).
	\end{align*}
	By Lemma~\ref{lem:bd-maxima}, the restriction fails with probability at most $Ce^{-cr_0^d}$. The terminal order statistic is independent of the first annulus and exceeds $b_\eps\fa(R)$ with probability arbitrarily close to one for small $b_\eps>0$, uniformly for large $R$. Choose $r_0$ large, then $A$ large, and $b_\eps$ small. The conditioning event has positive probability, uniformly over periodic residue classes. Markov's inequality yields
	\begin{align*}
		\pr(S_Q\le\eps,\ V_{\mvz_Q}\ge b_\eps\fa(R) \mid V_{\mvu})\ge p_\eps>0.
	\end{align*}

	Monotonicity of $v\mapsto\pr(\go\le v/s)$ implies
	\begin{align}\label{eq:bd-favorable-entry}
		\pr(V>a_0,\ V\ge s\go)\ge p_0\pr(V\ge s\go),\quad s>0.
	\end{align}
	For the endpoint $\mvx$, define disjoint deterministic boxes $Q_j$ of radius $R_j:=8^j$ at a distance comparable to $R_j$ from $\mvx$. In the concentric half of each box, select the first vertex in $\Lambda_1$ with weight above $a_0$ joined to $\mvx$ by an edge of cost at most $\eps$, provided one exists. Apply the local construction in $\Lambda_2\cap Q_j$. Its weights and noises are independent of the entry data. The event $\cE_j$ that both steps succeed satisfies
	\begin{align*}
		\pr(\cE_j\mid V_{\mvx}) \ge cp_\eps\min\Big\{1, R_j^d\pr\Big(V\ge\frac{C\cost(R_j)}{\eps V_{\mvx}}\go\Big)\Big\}.
	\end{align*}
	The sum over $j$ diverges by~\eqref{eq:bd-incident-series}. These events are independent conditional on $V_{\mvx}$. The Borel--Cantelli lemma ensures infinitely many vertices of weight at least $b_\eps\fa(R_j)$ are reachable at a cost of at most $2\eps$. The identical probability-one conclusion holds for $\mvy$.

	Define the $\sigma$-algebra $\cG$ generated by the weights in $\Lambda_1\cup\Lambda_2\cup\{\mvx,\mvy\}$ and all noises with both endpoints in this set. For each endpoint, select a successful vertex with an associated dyadic scale of at least $R$, using only $\cG$. If they coincide, the total cost is bounded by $4\eps$. Otherwise, continue from them through annuli in $\Lambda_3$ and $\Lambda_4$, respectively, from their associated scales to a common $\cG$-measurable dyadic scale $N$ strictly larger than both scales and their separation. Join the terminal vertices through one of the $\ell$ largest weights in the intersection of $\Lambda_5$ with a box of volume comparable to $N^d$ within distance $CN$ of both terminal annuli, minimizing the sum of the two joining noises.

	Conditional on $\cG$, the three new classes retain their independent laws, and the candidate noises remain unexamined. For a starting scale $S\ge R$, the first additional hop has an expected cost, restricted to $M_S^{(\ell)}>a_0$, bounded by
	\begin{align*}
		\frac{C\cost(S)}{b_\eps\fa(S)} \E\big((M_S^{(\ell)})^{-1}\ind\{M_S^{(\ell)}>a_0\}\big) \le C_\eps h(S).
	\end{align*}
	Apply Proposition~\ref{prop:bd-hub-chain} to the subsequent hops and the central connection. Let $\cF$ be the event that all newly retained order statistics exceed $a_0$, and let $S_{\mathrm{add}}$ be the additional cost. Then,
	\begin{align*}
		\pr(\cF^c\mid\cG)\le Ce^{-cR^d},\quad \E(S_{\mathrm{add}}\ind_{\cF}\mid\cG)\le C_\eps H(R).
	\end{align*}
	All constructed paths are finite, and loop erasure does not increase the cost. Hence, for $\gd>0$,
	\begin{align*}
		\pr(T(\mvx,\mvy)>4\eps+\gd) \le Ce^{-cR^d}+C_\eps H(R)/\gd.
	\end{align*}
	Taking $R\to\infty$, followed by $\eps,\gd\downarrow0$, and intersecting over all lattice pairs establishes the claim.
\end{proof}

\begin{cor}[The edge escape boundary below $\gc=2\theta$]
	\label{cor:bd-edge-escape}
	Assume~\eqref{eq:bd-V-rv},~\eqref{eq:bd-noise-rv}, $\ga\theta=d$, and $\theta<\gc<2\theta$. Define
	\begin{align}\label{eq:bd-IE}
		\fb_{\mathrm E}:=\int_2^\infty L_{\mathrm c}(r)^{-\theta}L_{\go}(\cost(r))\,\frac{dr}{r}.
	\end{align}
	If $\fb_{\mathrm E}=\infty$, the metric is identically zero almost surely. If $\fb_{\mathrm E}<\infty$, then $T_n=\Theta_{\pr}(1)$ and $0<\tau_\infty<\infty$ almost surely.
\end{cor}
\begin{proof}
	A moment $\E(V^{\theta+\eta})$ is finite for some $\eta>0$. By~\eqref{eq:bd-product-tail}, $\pr(V\ge z\go)\sim\E(V^\theta)z^{-\theta}L_{\go}(z)$. Thus, $\cJ$ and $\fb_{\mathrm E}$ share the same convergence behavior. Since $\ga\gc<2d$, apply Theorem~\ref{thm:bd-escape}.
\end{proof}

\begin{cor}[Coincident escape exponents]\label{cor:bd-escape-tie}
	Suppose $\gc=\theta$, $\ga\gc=d$, $\pr(V>v)=v^{-\gc}$ for $v\ge1$, and $\pr(\go\le u)\sim c_{\go}u^\gc$. The conclusions of Theorem~\ref{thm:bd-escape} depend on the convergence or divergence of
	\begin{align}\label{eq:bd-tie-integral}
		\int_2^\infty L_{\mathrm c}(r)^{-\gc}\log r\,\frac{dr}{r}.
	\end{align}
	In particular, for $L_{\mathrm c}(r)\asymp(\log r)^b$, the metric is identically zero when $b\gc\le2$, and is positive and tight when $b\gc>2$.
\end{cor}
\begin{proof}
	Integrating against the Pareto density yields
	\begin{align*}
		\pr(V\ge z\go) = \int_1^\infty\pr(\go\le v/z)\gc v^{-\gc-1}\,dv \sim c_{\go}\gc z^{-\gc}\log z.
	\end{align*}
	With $u=v/z$, the integral equals $\gc z^{-\gc}\int_{1/z}^\infty\pr(\go\le u)u^{-\gc-1}\,du$. The integrand is asymptotic to $c_{\go}/u$ at zero and integrable on $[\delta,\infty)$ for every $\delta>0$. Since $\log\cost(r)\sim\ga\log r$, $\cJ$ converges if and only if~\eqref{eq:bd-tie-integral} is finite. Apply Theorem~\ref{thm:bd-escape}.
\end{proof}

\subsection{Lower bounds from a summable Laplace kernel}

Let $V,V'$ be independent copies, and define
$\psi(s):=\E e^{-s\go}$,
\begin{align}\label{eq:bd-A2}
	K_\gl(\mvz)    & :=
	\left(\E\left(\psi\left(
		        \frac{\gl\cdot \cost(\norm{\mvz})}{VV'}\right)^2\right)\right)^{1/2} \text{ for }
	\mvz\ne\mvzero,\quad
	K_\gl(\mvzero)  :=0,\quad
	A_2(\gl):=\sum_{\mvz}K_\gl(\mvz).
\end{align}

For comparison, consider
\begin{align*}
	A_1(\gl):=\E\sum_{\mvz\ne\mvzero}
	e^{-\gl W_{\mvzero,\mvz}}.
\end{align*}
This is the expected one-step partition sum at inverse temperature $\gl$. It weights all possible first steps by their costs and controls the minimum incident-edge cost through
\begin{align*}
	\pr\Big(\inf_{\mvz\ne\mvzero}W_{\mvzero,\mvz}\le t\Big)
	\le e^{\gl t}A_1(\gl),\quad t\ge0.
\end{align*}
With independent edge weights, the one-edge Laplace transforms would also factor along a fixed path.

In the present model, consecutive edges share a vertex weight. For a fixed self-avoiding path $\mvpi=(\mvx_0,\ldots,\mvx_m)$, first averaging the independent edge noises gives
\begin{align*}
	\E e^{-\gl W(\mvpi)}
	=  \E\prod_{i=1}^{m}
	\psi\Big(
	\frac{\gl\cost(\norm{\mvx_i-\mvx_{i-1}})}
	{V_{\mvx_{i-1}}V_{\mvx_i}}
	\Big)
	\le \prod_{i=1}^{m}K_\gl(\mvx_i-\mvx_{i-1}).
\end{align*}
The inequality follows by applying Cauchy--Schwarz to the products over odd and even indices: within each product, the factors depend on disjoint vertex weights and are independent.
Thus $K_\gl$ is the $L^2$-norm of the conditional one-edge Laplace transform, taken over the endpoint weights, and $A_2(\gl)$ is its spatial sum.

\begin{prop}[Laplace-kernel criterion]\label{prop:bd-A2}
	If $A_2(\gl)<1$ for some $\gl>0$, then all finite-time balls are finite and passage time infima between distinct endpoints are positive and attained, almost surely. If in addition $K_\gl(\mvz)\le C(1+\norm{\mvz})^{-a_0}$ for some $a_0>0$, then, for $\mvx\ne\mvzero$ and $t\ge0$,
	\begin{align}\label{eq:bd-A2-point}
		\pr(T(\mvzero,\mvx)\le t) \le Ce^{\gl(t+1)}(1+\norm{\mvx})^{-a_0}.
	\end{align}
	Consequently, $\pr(T_n\ge c_0\log n)\to1$ for some $c_0>0$.
\end{prop}
\begin{proof}
	For a fixed simple path $\mvpi$, separating odd and even edges and applying the Cauchy--Schwarz inequality yields
$\E e^{-\gl W(\mvpi)}\le\prod_{e\in\mvpi}K_\gl(e)$. Bounding the sum over simple paths by the sum over all walks, the expected number of paths from a root with cost at most $t$ is bounded by $e^{\gl t}\sum_{k\ge1}A_2(\gl)^k<\infty$. Thus, simultaneously for every root and every integer time level, there are almost surely only finitely many self-avoiding paths of cost below that level. For any pair of endpoints, take an integer above the direct-edge cost; the resulting finite, nonempty family of candidate paths has a positive minimum. This proves positivity and attainment, and finite balls follow by counting their geodesics. Monotonicity extends the conclusion to all finite times.

	An approximate minimizing path gives
	\begin{align*}
		\pr(T(\mvzero,\mvx)\le t) \le e^{\gl(t+1)}\sum_{k\ge1}K_\gl^{*k}(\mvx).
	\end{align*}
	Let $R:=\norm{\mvx}\ge1$. At least one of the $k$ increments summing to $\mvx$ has a norm of at least $R/k$. Bounding this increment pointwise and summing over the remaining $k-1$ increments yields
	\begin{align*}
		K_\gl^{*k}(\mvx) \le Ck^{a_0+1}R^{-a_0}A_2(\gl)^{k-1}.
	\end{align*}
	Summing over $k$ proves~\eqref{eq:bd-A2-point}. Taking $t=c_0\log n$ with $\gl c_0<a_0$ gives the final assertion.
\end{proof}

\begin{cor}[The boundary $\ga\theta=d$]
	\label{cor:bd-edge-escape-log}
	Assume $\ga\theta=d$,~\eqref{eq:bd-noise-rv}, and $\E(V^{2\theta+\eta})<\infty$ for some $\eta>0$. If $\fb_{\mathrm E}<\infty$, Proposition~\ref{prop:bd-A2} applies. If additionally $\E(\go^\zeta)<\infty$ for some $\zeta>0$, then
	\begin{align}\label{eq:bd-log-exponent}
		\frac{\log T_n}{\log\log n} \xrightarrow{\pr}1.
	\end{align}
	If $\fb_{\mathrm E}=\infty$, then $\vD_t=\infty$ almost surely for every $t>0$.
\end{cor}

\begin{proof}
    By~\eqref{eq:bd-product-tail}, $\pr(V\ge z\go)\sim\E(V^\theta)z^{-\theta}L_{\go}(z)$. Summing over lattice shells and using $\ga\theta=d$ gives $\cJ=\infty$ when $\fb_{\mathrm E}=\infty$. In this case Lemma~\ref{lem:bd-incident} gives $\vD_t=\infty$ for all $t>0$ almost surely. Suppose henceforth that $\fb_{\mathrm E}<\infty$.
	Laplace integration gives $\psi(s)\sim\Gamma(1+\theta)s^{-\theta}L_{\go}(s)$. Applying~\eqref{eq:bd-product-tail} with $a=2\theta$, $Y=VV'$ and an independent $X$ satisfying $\pr(X>s)=\psi(s)^2$ for $s\ge0$ gives, for each fixed $\gl>0$,
	\begin{align}\label{eq:bd-A2-edge-asymptotic}
		K_\gl(\mvz)\asymp_\gl \cost(r)^{-\theta}L_{\go}(\cost(r)),\quad r=\norm{\mvz}\to\infty.
	\end{align}
	Thus $A_2(\gl)<\infty$ when $\fb_{\mathrm E}<\infty$. Since $K_\gl$ decreases to zero pointwise as $\gl\to\infty$, dominated convergence gives $A_2(\gl)<1$ for large $\gl$. The radial term in~\eqref{eq:bd-A2-edge-asymptotic} is regularly varying with index $-d$, and is hence bounded by $Cr^{-a_0}$ for any $a_0<d$. This gives the logarithmic lower bound.

For the upper bound, fix $\eps>0$ and choose $\widehat\ga>\ga$ such that $d<\widehat\ga\theta<2d$ and $\gD(\widehat\ga\theta)<1+\eps/2$. By~\eqref{eq:bd-power-comparison}, $\cost(r)\le Cr^{\widehat\ga}$. Let $\widehat T_n$ be the passage time with spatial cost $r^{\widehat\ga}$ and the same vertex weights and noises. Then $T_n\le C\widehat T_n$. The noise assumption~\eqref{eq:bd-noise-rv} gives logarithmic lower-tail exponent $\theta$, so~\cite[Theorem~3.3 and Remark~3.4]{CDK26upper} yields
\begin{align*}
\pr\bigl(\widehat T_n\le C_\eps(\log n)^{\gD(\widehat\ga\theta)+\eps/4}\bigr)\to1.
\end{align*}
The remaining exponent margin absorbs the constants and gives $\pr(T_n\le(\log n)^{1+\eps})\to1$. Together with the lower bound, this proves~\eqref{eq:bd-log-exponent}.
\end{proof}

\begin{prop}[Two nonexplosion criteria at $\ga\gc=2d$]
	\label{prop:bd-hub-nonexplosion}
	Suppose $\ga\gc=2d$ and $\gc<2\theta$.
	\begin{enumeratei}
		\item Suppose~\eqref{eq:bd-noise-rv} holds and
		$\pr(VV'>v)\sim v^{-\gc}L_2(v)$, with $L_2$ slowly varying. If
		\begin{align}\label{eq:bd-hub-A2-integral}
			\int_2^\infty
			L_{\mathrm c}(r)^{-\gc/2}L_2(\cost(r))^{1/2}\,\frac{dr}{r}<\infty,
		\end{align}
		then Proposition~\ref{prop:bd-A2} applies, including its logarithmic lower bound.
		\item Suppose $\inf_{r\ge1}L_{\mathrm c}(r)>0$, $\pr(\go\le t)\le C(1\wedge t^\theta)$, and $\E(V^\gc)<\infty$.
		Then all finite-time balls are finite and passage time infima between distinct endpoints are positive and attained, almost surely.
	\end{enumeratei}
\end{prop}

\begin{proof}
	To prove (i), let $S$ be the sum of two independent copies of $\go$, independent of $VV'$. By~\eqref{eq:bd-noise-rv} and $\gc<2\theta$, the bound $\pr(S\le t)\le\pr(\go\le t)^2$ implies $\E(S^{-\gc-\eta})<\infty$ for some $\eta>0$. For $r=\norm{\mvz}\to\infty$ and fixed $\gl>0$,
	\eqref{eq:bd-product-tail} and dominated convergence yield
	\begin{align*}
		K_\gl(\mvz)^2
		 & =\int_0^\infty e^{-s}
		\pr(VV'/S>\gl\cost(r)/s)\,ds                	\asymp_\gl \cost(r)^{-\gc}L_2(\cost(r)).
	\end{align*}
	Thus~\eqref{eq:bd-hub-A2-integral} implies $A_2(\gl)<\infty$. Since $K_\gl$ decreases to zero pointwise as $\gl\to\infty$, dominated convergence gives $A_2(\gl)<1$ for sufficiently large $\gl$.
	The radial bound for $K_\gl$ is regularly varying with index $-d$, so $K_\gl(\mvz)\le C(1+\norm{\mvz})^{-a_0}$ for any $a_0\in(0,d)$. Proposition~\ref{prop:bd-A2} then establishes (i).

	For (ii), a cost comparison and the replacement of $V$ by $V\vee1$ reduce matters to power costs and $V\ge1$. Set $a:=d/\ga=\gc/2<\theta$. Equation~\eqref{eq:III-spatial-laplace} and the labelled-increment calculation in the proof of Lemma~\ref{lem:III-cheap-paths}, now also averaging the endpoint weights, give
	\begin{align*}
		\E N_{t,k}(\mvzero)
		  \le e^{\gl t}(C\gl^{-a})^k(\E V^a)^2(\E V^{2a})^{k-1}
		\le e^{\gl t}\big[C\gl^{-a}\E(V^{2a})\big]^k,
	\end{align*}
	where $N_{t,k}$ counts self-avoiding $k$-edge paths of cost at most $t$ from the origin. The spatial calculation only requires $a<\theta$, and $\E(V^{2a})=\E(V^\gc)<\infty$ is assumed here. Choose $\gl$ so that the bracket is at most $1/2$ and sum over $k$. The countable-root and integer-time finite-path argument in the proof of Proposition~\ref{prop:finite-geodesics} then gives finite balls, positivity, and attainment. These conclusions transfer to the original, larger passage costs.
\end{proof}

\subsection{The boundary $\ga\gc=2d$}
\label{ssec:bd-hub-lower}

The Laplace-kernel criterion does not cover pure-power costs and vertex weights at $\ga\gc=2d$. We evaluate this boundary via stochastic domination by an auxiliary random graph. Conditional on the passage costs, retaining each edge independently with probability $e^{-\gl W_e}$ bounds the survival probability of a path. Establishing a polynomial bound on the radius of the auxiliary component yields a logarithmic passage time lower bound. To control the dependencies introduced by unbounded heavy-tailed vertex weights, the spatial estimate employs the path decomposition of Gracar, L\"uchtrath, and M\"orters~\cite[Section~2]{GLM2021}, which extracts a structural skeleton of record weights.

\begin{lem}\label{lem:bd-hub-radius}
	Fix $\gd>1$. Let $(Y_{\mvx})_{\mvx\in\dZ^d}$ be independent random variables with $\pr(Y_{\mvx}>u)=u^{-2}$ for $u\ge1$. Conditional on these weights, join distinct vertices independently with probabilities
	\begin{align}\label{eq:bd-hub-graph-kernel}
		f_b(u,v;\mvz):=1\wedge(buv\norm{\mvz}^{-d})^\gd
		\quad(\mvz\ne\mvzero),\quad f_b(u,v;\mvzero):=0.
	\end{align}
	Let $G_b$ denote this graph and $\cC_b$ the component containing $\mvzero$. There are constants $b_0,C,\eta>0$, depending only on $d,\gd$, such that
	\begin{align}\label{eq:bd-hub-radius}
		\pr\big(\exists~\mvx\in\cC_b:\norm{\mvx}\ge R\big)
		\le CR^{-\eta},\quad 0<b\le b_0,\quad R\ge2.
	\end{align}
\end{lem}
\begin{proof}
	Write $\mu(du):=2u^{-3}\,du$ on $[1,\infty)$ and $\xi:=d(\gd-1)$. Constants below depend solely on $d,\gd$. Lattice summation gives
	\begin{align}\label{eq:bd-hub-kernel-sums}
		\sum_{\mvz}f_b(u,v;\mvz)\le Cbuv,\quad
		\sum_{\norm{\mvz}\ge r}f_b(u,v;\mvz)\le C(buv)^\gd r^{-\xi} \quad (r>0).
	\end{align}
	The first bound follows by splitting the sum at radius $(buv)^{1/d}$ and the second uses the power bound. Assume $u\ge v$ by symmetry. For $r:=\norm{\mvx}$ with $r^d>buv$, at least one of $\norm{\mvz}$ and $\norm{\mvx-\mvz}$ is at least $r/2$. Apply the power bound to that factor and the first spatial-sum bound to the other. The final inequality below uses $\gd>1$ and
	\begin{align*}
		\int_1^v w^{\gd-2}\,dw
		\le\frac{v^{\gd-1}}{\gd-1},\qquad
		uv^{2\gd-1}\le u^\gd v^\gd.
	\end{align*}
	Consequently,
	\begin{align}\label{eq:bd-hub-connector}
	 \begin{split}
		\int_1^{u\wedge v}\sum_{\mvz}f_b(u,w;\mvz)f_b(w,v;\mvx-\mvz)\,\mu(dw)
		 & \le Cb^{\gd+1}r^{-d\gd} \int_1^v (u^\gd v+uv^\gd)w^{\gd-2}\,dw \\
		 & \le Cb f_b(u,v;\mvx).
		 \end{split}
	\end{align}

	First restrict paths to a finite deterministic box and realize each edge by an independent uniform variable, independently of the vertex weights. After any specified endpoint weights are pinned, the unpinned vertex weights and edge uniforms still form a product space. We use the BKR inequality for general measurable events in such a space~\cite{AGH2018}. After each bound, enlarge the box to the lattice by monotone convergence. Any open path with the fewest edges between its endpoints is self-avoiding and satisfies
	\begin{align}\label{eq:bd-hub-path-separation}
		\norm{\mvx_i-\mvx_j}^d>bY_{\mvx_i}Y_{\mvx_j},\quad |i-j|\ge2.
	\end{align}
	Otherwise, a nonconsecutive pair is joined with probability one, yielding an open path with fewer edges.

	Given endpoint weights $u,v$ pinned at $\mvzero,\mvx$, let $D_k(u,v;\mvx)$ be the probability of a self-avoiding open path of $k$ edges satisfying~\eqref{eq:bd-hub-path-separation}, with internal weights strictly bounded by $u\wedge v$. Set $D_k(u,v;\mvzero):=0$. Thus $D_1=f_b$. For $k\ge2$, one has $D_k(u,v;\mvx)=0$ if $\norm{\mvx}^d\le buv$.

 	Fix the location $\mvz$ and index $i$ of the maximal internal weight and integrate its value $w$ against $\mu(dw)$; uniqueness holds almost surely. For each fixed $w$, pin the three endpoint weights $u,v,w$ and initially require each subpath to avoid the opposite endpoint of the full path. A certificate for either subpath reveals its internal vertex weights and its traversed edge uniforms. These coordinates certify openness, the bound on the internal weights, and the path-separation inequalities within that subpath. The two certificates have disjoint unpinned coordinates because the witnessing path is self-avoiding. The BKR inequality therefore bounds their disjoint occurrence by the product of their probabilities. Each restricted event ignores the avoided endpoint weight, so restoring its original law leaves that probability unchanged; dropping avoidance can only increase it. Since all other internal weights are below $w$, summing over $\mvz,i$ and integrating $w$ gives
	\begin{align}\label{eq:bd-hub-D-recursion}
		D_k(u,v;\mvx)
		\le\sum_{i=1}^{k-1}\int_1^{u\wedge v}\sum_{\mvz}
		D_i(u,w;\mvz)D_{k-i}(w,v;\mvx-\mvz)\,\mu(dw).
	\end{align}
Let $(c_j)$ denote the Catalan numbers. Combining~\eqref{eq:bd-hub-connector} and~\eqref{eq:bd-hub-D-recursion} inductively gives
\begin{align*}
 D_k(u,v;\mvx)\le c_{k-1}(Cb)^{k-1}f_b(u,v;\mvx).
\end{align*}
Using $c_j\le4^j$, choose $b_0$ sufficiently small that
	\begin{align}\label{eq:bd-hub-D-sum}
		\sum_{k\ge1}D_k(u,v;\mvx)\le 2f_b(u,v;\mvx).
	\end{align}
	For a path satisfying~\eqref{eq:bd-hub-path-separation}, retain successive record weights from both endpoints up to the maximum. The retained weights $u_0,\ldots,u_m$ increase up to one maximum and then decrease, and every discarded weight is below the smaller endpoint weight of its retained segment. Fix the retained locations and pin all their weights. Require each segment to avoid every other retained vertex. Its internal vertex weights and traversed edge uniforms form a certificate of the same type as above. The original self-avoiding path supplies pairwise disjoint certificates; separation conditions between different segments may be dropped. Apply the multiple-event BKR inequality to these certificates, restore the original laws at the avoided vertices, and drop avoidance. Summing over the possible segment lengths and using~\eqref{eq:bd-hub-D-sum} bounds the probability of these disjoint segment witnesses by $2^m\prod_{i=1}^m f_b(u_{i-1},u_i;\mvx_i-\mvx_{i-1})$.

	Let $M_b:=\sup_{\mvx\in\cC_b}Y_{\mvx}$. On $\{M_b>L,\,Y_{\mvzero}\le L\}$, a path with the fewest edges to a vertex of weight exceeding $L$, truncated at the first such vertex, has strictly increasing record weights. Summing over spatial increments via~\eqref{eq:bd-hub-kernel-sums} and integrating the weights gives
	\begin{align}\label{eq:bd-hub-large-weight}
		\pr(M_b>L)
		\le L^{-2}+\sum_{m\ge1}(Cb)^m\int_L^\infty z^{-2}\frac{(\log z)^{m-1}}{(m-1)!}\,dz
		\le CL^{-1/2},\quad L\ge1.
	\end{align}
	Here the increasing-record integral can be seen directly from the factors left by spatial summation. For a terminal record $z$, its density and the preceding record factors satisfy
	\begin{align*}
		&\left(\int_{1\le u_0<\cdots<u_{m-1}<z}
		u_0\prod_{i=1}^{m-1}u_i^2\prod_{i=0}^{m-1}\mu(du_i)\right)z\mu(dz)\le 2^{m+1}z^{-2}
		\frac{(\log z)^{m-1}}{(m-1)!}\,dz.
	\end{align*}
	Indeed, the root integral is bounded by $2\int_1^z u_0^{-2}\,du_0\le2$, and each internal record contributes $2\,du_i/u_i$ on an ordered logarithmic simplex. Absorb $2^{m+1}$ into $(Cb)^m$. Summing the series in~\eqref{eq:bd-hub-large-weight} then leaves at most
	\begin{align*}
		Cb\int_L^\infty z^{-2+Cb}\,dz
		=\frac{Cb}{1-Cb}L^{-1+Cb}.
	\end{align*}
	Decreasing $b_0$ so that $Cb_0\le1/2$ proves the terminal bound.

	Let $\cU_m(L)$ be the set of sequences in $[1,L]^{m+1}$ that increase up to one maximum and then decrease. Integrating the vertex factors over $\cU_m(L)$ yields
	\begin{align}\label{eq:bd-hub-skeleton-integral}
		I_m(L):=\int_{\cU_m(L)} u_0u_m\prod_{i=1}^{m-1}u_i^2\prod_{i=0}^m\mu(du_i)
		\le 8^m\frac{(\log L)^{m-1}}{(m-1)!},\quad m\ge1.
	\end{align}
	To justify~\eqref{eq:bd-hub-skeleton-integral}, take $T=\log L$ and $s_i=\log u_i$. The integrand and measures become $2^{m+1}e^{-s_0-s_m}\,ds_0\cdots ds_m$. For $m\ge2$, the internal sequence $(s_1,\ldots,s_{m-1})$ is unimodal. Among its $(m-1)!$ strict rank orderings, $2^{m-2}$ are unimodal. Each rank below the maximum can lie to its left or right, and its order on each side is forced. Thus the internal volume is at most $2^{m-2}T^{m-1}/(m-1)!$. Integrating the endpoint exponential factors gives at most one each, so $I_m(L)\le2^{2m-1}T^{m-1}/(m-1)!$, which implies the displayed bound. The case $m=1$ follows directly from $I_1(L)\le4$.

	On $\{M_b\le L\}$, a retained path of $m$ edges reaching distance $R$ contains an increment of length at least $R/m$. Applying the second estimate in~\eqref{eq:bd-hub-kernel-sums} for this increment and the first for the others yields
	\begin{align*}
		\pr\big(M_b\le L,\ \exists~\mvx\in\cC_b:\norm{\mvx}\ge R\big)
		 & \le Cb^{\gd-1}R^{-\xi}L^{2(\gd-1)} \sum_{m\ge1}m^{\xi+1}(Cb)^m I_m(L) \\
		 & \le CR^{-\xi}L^{2(\gd-1)+C_1b}.
	\end{align*}
	Setting $L=R^{d/4}$ and reducing $b_0$ such that $C_1b_0\le\gd-1$, combined with~\eqref{eq:bd-hub-large-weight}, gives $\pr(\exists~\mvx\in\cC_b:\norm{\mvx}\ge R) \le CR^{-d/8}+CR^{-\xi/4}$. This completes the proof.
\end{proof}

\begin{thm}[Hub-critical lower bound]\label{thm:bd-hub-critical-lower}
	Assume~\eqref{eq:V-as}--\eqref{eq:go-as}, $\inf_{r\ge1}L_{\mathrm c}(r)>0$, $\ga\gc=2d$, and $\gc<2\theta$. There exist constants $C,\gl,\eta>0$ such that for $R\ge2$ and $t\ge0$,
	\begin{align}\label{eq:bd-hub-critical-tail}
		\pr\big(\exists~\mvx\in\dZ^d:\norm{\mvx}\ge R, T(\mvzero,\mvx)\le t\big) \le Ce^{\gl t}R^{-\eta}.
	\end{align}
	Consequently, for some deterministic $c_0>0$, almost surely,
	\begin{align}\label{eq:bd-hub-critical-lower}
		T(\mvzero,\mvx)\ge c_0\log(2+\norm{\mvx})
	\end{align}
	for every sufficiently distant $\mvx$. All finite-time balls are finite, and passage time infima between distinct vertices are positive and attained, almost surely.
\end{thm}
\begin{proof}
	For $\gl>0$, define an auxiliary graph $H_\gl$ by retaining each edge independently with probability $e^{-\gl W_e}$, conditional on the edge costs $W$. For a nonempty deterministic set $D\subset\dZ^d\setminus\{\mvzero\}$, define $\tau_D:=\inf_{\mvy\in D}T(\mvzero,\mvy)$. A finite path $\mvpi$ survives with conditional probability $e^{-\gl W(\mvpi)}$. The conditional connection probability is therefore at least $\sup_{\mvpi:\mvzero\to D}e^{-\gl W(\mvpi)}=e^{-\gl\tau_D}$. On $\{\tau_D\le t\}$, this is at least $e^{-\gl t}$; averaging yields
	\begin{align}\label{eq:bd-laplace-comparison}
		\pr(\tau_D\le t) \le e^{\gl t}\pr(\mvzero\leftrightarrow D\text{ in }H_\gl).
	\end{align}
	This holds without assuming attainment of $\tau_D$.

	Define $a:=d/\ga=\gc/2$ and $\gd:=\theta/a>1$. By~\eqref{eq:V-as}, use an independent monotone quantile coupling at each vertex so that $V_{\mvx}\le c_VY_{\mvx}^{1/a}$, where $\pr(Y_{\mvx}>u)=u^{-2}$ for $u\ge1$ and $V_{\mvx}$ is a measurable function of $Y_{\mvx}$. Conditional on $Y$, the edges of $H_\gl$ are independent. Since $\psi(s)\le1\wedge Cs^{-\theta}$ and $\cost(r)\ge c r^\ga$, their marginal probabilities satisfy
	\begin{align*}
		\pr(e\in H_\gl \mid Y) \le \psi\Big(\frac{\gl\cost(\norm{\mvx-\mvy})} {V_{\mvx}V_{\mvy}}\Big)
		\le1\wedge\big(bY_{\mvx}Y_{\mvy}\norm{\mvx-\mvy}^{-d}\big)^\gd, \quad b:=C\gl^{-a}.
	\end{align*}
	Thus, $H_\gl$ is stochastically dominated by the graph $G_b$ of Lemma~\ref{lem:bd-hub-radius}. Fix $\gl$ sufficiently large such that $b\le b_0$, and apply~\eqref{eq:bd-laplace-comparison} with $D=\{\mvx:\norm{\mvx}\ge R\}$. The component-radius estimate yields~\eqref{eq:bd-hub-critical-tail}. Setting $R=2^j$ and $t=c\log R$ for $c<\eta/\gl$, the Borel--Cantelli lemma and dyadic interpolation establish~\eqref{eq:bd-hub-critical-lower}.

	Letting $R\to\infty$ in~\eqref{eq:bd-hub-critical-tail}, then taking a countable intersection over integer time levels and translated roots, shows that every finite-time ball is finite almost surely. For any distinct vertices, fix an integer strictly above their direct edge cost. Every simple path with cost below this integer is confined to a finite ball, ensuring the family of such paths is nonempty and finite. Their minimum is strictly positive and attains the unrestricted passage time.
\end{proof}

\begin{cor}[Matching hub-critical order]\label{cor:bd-hub-critical-match}
	Assume~\eqref{eq:go-as}, $L_{\mathrm c}\equiv1$, $\pr(V>v)\asymp v^{-\gc}$, and $\E(\go^{\gz})<\infty$ for some $\gz>0$. If $\ga\gc=2d$ and $\gc<2\theta$, then
	\begin{align}\label{eq:bd-hub-critical-match}
		T_n=\Theta_{\pr}(\log n).
	\end{align}
\end{cor}
\begin{proof}
	The lower bound follows from Theorem~\ref{thm:bd-hub-critical-lower}. For the upper bound, apply~\eqref{eq:bd-reference-tail} with $\overline F_*(v)=v^{-\gc}$ and $\fa(R)=R^{d/\gc}$. Since $\ga\gc=2d$ and $L_{\mathrm c}\equiv1$, we have $h(R)=1$. The reference-tail form of Proposition~\ref{prop:bd-hub-chain} therefore gives $T_n=O_{\pr}(\log n)$.
\end{proof}

No positive moment of $\go$ is required for the lower bound. The matching statement imposes this moment condition to utilize the hub-chain construction. The lower-bound theorem assumes an upper power bound on the vertex tail and a lower power bound on the spatial cost. It does not extend to arbitrary slowly varying corrections. Corollary~\ref{cor:bd-hub-critical} details the different growth orders that arise when such factors are present. The corner case $\gc=2\theta$ is excluded, as it gives $\gd=1$ in Lemma~\ref{lem:bd-hub-radius}.

\begin{rem}[Pareto vertex weights]\label{rem:bd-corner}
	Assume $\ga\gc=2d$, $\gc<2\theta$,~\eqref{eq:bd-noise-rv}, and $\E(\go^\gz)<\infty$ for some $\gz>0$. For Pareto vertex weights of exponent $\gc$,
	\begin{align*}
		\pr(VV'>v)=v^{-\gc}(1+\gc\log v),\quad v\ge1.
	\end{align*}
	If $L_{\mathrm c}(r)\asymp(\log r)^b$, the integral in~\eqref{eq:bd-hub-A2-integral} is finite if and only if $b>3/\gc$. For these values of $b$, Proposition~\ref{prop:bd-hub-nonexplosion} yields the lower bound $\pr(T_n\ge c_0\log n)\to1$. More broadly, under~\eqref{eq:go-as}, Theorem~\ref{thm:bd-hub-critical-lower} establishes this logarithmic lower bound for all $b\ge0$. Furthermore, Corollary~\ref{cor:bd-hub-critical} provides the upper bound $T_n=O_{\pr}((\log n)^{1+b})$. Consequently, the upper and lower bounds match at the $\log n$ scale when $b=0$.
	For $b<-1$, Corollary~\ref{cor:bd-hub-critical} yields $T_n=\Theta_{\pr}(1)$ and $0<\tau_\infty<\infty$ almost surely. In all evaluated cases, Lemma~\ref{lem:bd-hub-positive} excludes identically zero passage times.
\end{rem}

\subsection{The boundary $\ga\theta=2d$}
\label{ssec:bd-edge-2d}

The endpoint-conditioned argument of Section~\ref{sec:III-LB} also
controls the edge-critical boundary. The key additional step is to
track its constants as $p\uparrow2d$. Keeping the bridge exponent $h$
fixed preserves a positive spatial decay exponent in this limit.

\begin{lem}[Uniform critical profile estimate]
	\label{lem:bd-critical-profile-uniform}
	Assume~\eqref{eq:V-as}--\eqref{eq:go-as}, $V\ge1$,
	$\cost(r)=r^\ga$, $\ga\theta=2d$, and $\gc>\theta$.
	There are constants $C,\eta>0$ such that, for $t\ge1$ and $R\ge2$,
	\begin{align}\label{eq:bd-critical-spatial}
		\pr\bigl(\exists~\mvx:\norm{\mvx}\ge R,
		T(\mvzero,\mvx)\le t\bigr)
		\le Ce^{-t}+C(1+\log R)^2
		\exp\{C\log^2(e+t)\}R^{-\eta}.
	\end{align}
\end{lem}

\begin{proof}
Fix $\theta/2<h<\min\{\theta,\gc-\theta/2\}$. For
$p(q):=2d\,2^{-q}$, choose $q_0\in(0,1)$ small enough that
\eqref{eq:III-p-q} holds, $p(q)$ stays bounded away from $d$, and
\eqref{eq:III-h} holds with fixed positive margins for $0<q\le q_0$.
All constants below are independent of
$q,n,N,w,w'$ and the profile coefficient. Put
$\beta:=d/\ga=\theta/2$, $c_q:=2^{-q}$, and write $\Phi_t^A$
for~\eqref{eq:III-phi-def} with $\varphi(t)=At^q$ and $p=p(q)$.
Since $\E(V^{2\beta})=\E(V^\theta)<\infty$, the cheap-path estimate
has constants $K_0\ge1,c_0>0$ independent of $q$, with
$\Gamma_n(w,w')\le K_0(ww')^\beta e^{c_0n}$.
We prove that some fixed $D$ satisfies
\begin{align}\label{eq:bd-critical-Gamma-uniform}
 \Gamma_n(w,w')\le e^{\Phi_n^{D/q^2}(w,w')},\quad n\ge1, w,w'\ge1.
\end{align}
The profile bounds and~\eqref{eq:III-coefficient-scaling} give
\begin{align*}
 \Phi_n^A&\ge An^q, \quad
 \beta\log(ww')\le c_q\Phi_n^A,\quad
 \Phi_{n+1}^A\le(1+1/n)^q\Phi_n^A, \quad
 \Phi_n^{\rho A}\ge\rho\Phi_n^A\quad(0<\rho\le1).
\end{align*}

Fix $N$. If $\Gamma_j\le e^{\Phi_j^A}$ for $1\le j\le N$ and all
endpoint weights, take $k_n=\lceil C_1(1+n)\rceil$ with
$C_1\log2\ge c_0+1$. The cheap-path and self-bounding estimates yield
\begin{align}\label{eq:bd-critical-recursion-uniform}
 \Gamma_n(w,w')&\le K(ww')^\beta e^{-n}+K(1+n)^M(1+\Phi_{n+1}^A)^2e^{c_q\Phi_{n+1}^A},
 \quad 1\le n\le N,
\end{align}
with fixed $K,M$; any integer $M\ge1+d/\ga+d$ suffices.
The hypotheses use times at most $n$, even though the profile is
evaluated at $n+1$.

Set $\rho_q:=2^{-q/2}$, choose $n_0$ with
$\log(1+1/n_0)\le(\log2)/4$, and put
$c_*:=(\log2)2^{-q_0}/4$. Elementary exponential bounds give
\begin{align*}
 \rho_q-c_q(1+1/n_0)^q\ge c_*q,\qquad \rho_q-c_q\ge c_*q.
\end{align*}
For $n\ge n_0$, write $z=\Phi_n^A\ge An^q$, so
$\Phi_{n+1}^A\le2z$. Using
$\sup_{n\ge1}\log(1+n)/n^q\le C/q$ and the decrease of
$u\mapsto\log(1+2u)/u$, for $A\ge D/q^2$ the logarithmic prefactor
in twice the second term of~\eqref{eq:bd-critical-recursion-uniform}
satisfies
\begin{align*}
 \frac{\log(2K)+M\log(1+n)+2\log(1+2z)}z
 &\le\frac C{Aq}+\frac{2\log(1+2A)}A\\
 &\le\frac qD\bigl[C+2q_0\log(1+2D)+4/e\bigr].
\end{align*}
Here $q\log(1+2D/q^2)\le q_0\log(1+2D)+2/e$.
Choose $D\ge1$ once so that the bracket divided by $D$ is at most
$c_*/2$ and
\begin{align*}
 c_*D/q_0\ge\max\{\log(2K),\log K_0+c_0n_0\}.
\end{align*}
Such a choice is possible since $\log D/D\to0$. The contraction gap
then bounds the second term by $\frac12e^{\rho_q\Phi_n^A}$.
The first term has the same bound because
\begin{align*}
 \rho_q\Phi_n^A-\beta\log(ww')\ge c_*qAn^q\ge c_*D/q_0.
\end{align*}
For $n<n_0$, this gap and the initial exponential bound give
$\Gamma_n\le e^{\rho_q\Phi_n^A}$ directly. Thus, throughout
$1\le n\le N$, the bounds with coefficient $A$ imply those with
$\rho_q A$ whenever $A\ge D/q^2$.

The initial estimate and $\Phi_n^A-\beta\log(ww')\ge(1-c_q)An^q$
allow the starting coefficient
\begin{align*}
 A_{\mathrm{init}}(q,N):=
 \max\left\{D/q^2,\frac{\log K_0+c_0N}{1-2^{-q}}\right\}.
\end{align*}
Iterate the reduction until the coefficient is at most $D/q^2$,
then use monotonicity in $A$. Since $D$ is independent of $N$,
letting $N\to\infty$ proves~\eqref{eq:bd-critical-Gamma-uniform}.

For $n=\lceil t\rceil$, average the cheap-path estimate and
\eqref{eq:III-point} with $k_n$ and this coefficient over the
endpoint weights, using~\eqref{eq:III-phi-bounds}. The latter has factor $(ww')^h$ and a fixed
polynomial degree at most $1+h+\ga h$ in $1+n$. Since
$\E(V^h)<\infty$ and $\eta:=\ga h-d>0$, spatial summation gives
\begin{align*}
 \pr\bigl(\exists~\mvx:\norm{\mvx}\ge R,
                  T(\mvzero,\mvx)\le t\bigr)
 \le Ce^{-t}+C(1+\log R)^2
       e^{Cq^{-2}(1+t)^q}R^{-\eta}.
\end{align*}
The polynomial time factor is absorbed using
$\log(1+n)\le Cq^{-1}(1+n)^q$. Finally take
$q=\min\{q_0,1/\log(e+t)\}$, so $(1+t)^q\le e$ and
$q^{-2}\le C\log^2(e+t)$, proving~\eqref{eq:bd-critical-spatial}.
\end{proof}

\begin{prop}[Edge-critical lower bound]
	\label{prop:bd-edge-critical-lower}
	Assume~\eqref{eq:V-as}--\eqref{eq:go-as},
	$\inf_{r\ge1}L_{\mathrm c}(r)>0$,
	$\ga\theta=2d$, and $\gc>\theta$.
	For some deterministic $c_0>0$, almost surely,
	\begin{align}\label{eq:bd-critical-lower}
		T(\mvzero,\mvx)\ge
		\exp\bigl(c_0\sqrt{\log(2+\norm{\mvx})}\bigr)
	\end{align}
	for every sufficiently distant $\mvx$.
\end{prop}

\begin{proof}
	A deterministic cost comparison and the replacement $V$ by $V\vee1$
	reduce the proof to the hypotheses of
	Lemma~\ref{lem:bd-critical-profile-uniform}. Set
	$t_R:=\exp(c_1\sqrt{\log R})$ with $c_1>0$ small enough.
	Equation~\eqref{eq:bd-critical-spatial} bounds the probability of
	reaching distance $R$ by time $t_R$ by $CR^{-\eta/2}$ for all large
	$R$, after decreasing $c_1$ if necessary. Apply Borel--Cantelli at
	$R=2^j$ and interpolate between consecutive dyadic radii.
	Decreasing the constant once more absorbs this interpolation and
	the deterministic cost comparison, and proves
	\eqref{eq:bd-critical-lower}.
\end{proof}

\begin{prop}[$\ga\theta=2d$ upper bound]\label{prop:bd-edge-2d-upper}
	Assume $\ga\theta=2d$ and $\E(\go^{\gz})<\infty$ for some $\gz>0$. Suppose that, for some $B\ge0$ and positive constants,
	\begin{align}\label{eq:bd-critical-upper-input}
		L_{\mathrm c}(r)\le C(\log(e+r))^B,\quad \pr(\go\le t)\ge c\,t^\theta(\log(e/t))^{-B}
	\end{align}
	for large $r$ and small $t$. Then some $C_0<\infty$ satisfies
	\begin{align}\label{eq:bd-critical-upper}
		\pr\big(T_n\le\exp(C_0\sqrt{\log n})\big)\to1.
	\end{align}
\end{prop}
\begin{proof}
	Define $\mvm:=\lceil n\mvx\rceil$, $N:=\norm{\mvm}$, $\phi_N:=\exp(\sqrt{\log N})$, $R_i:=N\phi_N^{-i}$, and $k:=\max\{i:R_i\ge\phi_N\}$. Then $\phi_N\le R_k<\phi_N^2$ and $k=\sqrt{\log N}+O(1)$. Fix $a_0>0$ with $\pr(V>a_0)>0$, and apply the binary construction from~\cite[Section~5.2]{CDK26upper} to these favorable vertices.

	A binomial tail bound and a union bound define an event depending solely on the vertex weights, with a failure probability of at most $CN^d(k+1)e^{-cR_k^d}=o(1)$. On this event, every shell $B_\infty(\mvz,R_i)\setminus B_\infty(\mvz,R_i/2)$, $1\le i\le k$, $\norm{\mvz}\le C_*N$, contains at least $cR_i^d$ favorable vertices. Choose $C_*$ sufficiently large to cover all centers utilized by the construction and its local completions. Conditional on these vertex weights,~\cite[Section~5.2, equation~(57), and Lemma~5.6]{CDK26upper} provides at least $cR_{i+1}^{2d}$ unexamined candidate edges for each level-$i$ bridge, with lengths comparable to $R_i$.

	Choose $A$ satisfying $A\theta-B>1$, and set $s_i:=R_{i+1}^{-2d/\theta}(\log N)^A$. Uniformly over $i<k$, $s_i\to0$ and $\log(e/s_i)\le C\log N$. By~\eqref{eq:bd-critical-upper-input}, conditional on the vertex weights and the edge noises at levels $j<i$, each level-$i$ noise minimum exceeds $s_i$ with probability at most $\exp(-c(\log N)^{A\theta-B})$. The union bound over the fewer than $2^k$ bridges tends to zero. 
On the complementary event, the total cost is bounded by
	\begin{align*}
		C\sum_{i<k}2^iR_i^\ga(\log N)^Bs_i \le C2^k\phi_N^\ga(\log N)^{A+B} =\exp(O(\sqrt{\log N})).
	\end{align*}

	There exist at most $2^k$ nonempty terminal gaps, each of length at most $CR_k$. Their endpoints are favorable, with the possible exception of $\mvzero$ and $\mvm$. For large $N$, at least one bridge has been inserted, so no terminal gap contains both original endpoints. Furthermore,
	\begin{align*}
		\pr\big(\min\{V_{\mvzero},V_{\mvm}\}<\phi_N^{-1}\big) \le2\pr(V<\phi_N^{-1})\to0.
	\end{align*}
	Let $\cV_N$ be the intersection of the favorable-shell event above and $\{\min(V_{\mvzero},V_{\mvm})\ge\phi_N^{-1}\}$. This event depends only on vertex weights and has probability tending to one. On $\cV_N$, choose an integer $\ell>1/\gz$ and connect each gap $(\mvu,\mvv)$ through one of $\ell$ distinct favorable vertices in $B_\infty(\mvu,R_k)\setminus\{\mvu,\mvv\}$, minimizing the sum of the two joining noises. These edges have lengths at most $CR_k$, whereas previously examined bridge edges have lengths at least $cR_{k-1}$. Since $R_{k-1}/R_k=\phi_N\to\infty$, these local noises are independent of the bridge data, conditional on the vertex weights. For each gap, the $2\ell$ candidate noises are independent, and their two-edge minimum has a finite mean by~\cite[Lemma~4.4]{CDK26upper}. Different gaps need not use disjoint edges, since only linearity of conditional expectation is needed. Each local edge has inverse vertex-weight factor at most $C\phi_N$ on $\cV_N$.

	Let $\cH_N$ be the $\sigma$-algebra generated by the bridge data and all vertex weights. Denote the total local cost, counted with multiplicity, by $S_N$, setting $S_N=0$ off $\cV_N$. Thus
	\begin{align*}
		\E(S_N\mid\cH_N)
		\le C2^k\phi_N\cost(R_k)\ind_{\cV_N}.
	\end{align*}
	Markov's inequality bounds $S_N$ by $2^k\phi_N^2\cost(R_k)=\exp(O(\sqrt{\log N}))$ except on an event of probability at most $C\phi_N^{-1}$. Combining this with $\pr(\cV_N^c)=o(1)$ and the bridge truncation estimate, concatenating the paths, and erasing loops proves the result.
\end{proof}

\begin{cor}\label{cor:bd-edge-2d-match}
	Assume $\ga\theta=2d,
		\E(V^p)<\infty$ for some $p>\theta$, and $\E(\go^\gz)<\infty$ for some $\gz>0$.
	Suppose also that, for some $B\ge0$ and positive constants,
	\begin{align}\label{eq:bd-edge-2d-matching}
		c_1 \le L_{\mathrm c}(r)\le C_1(\log(e+r))^B,\text{ and }
		c_2t^\theta(\log(e/t))^{-B}
		    \le\pr(\go\le t)\le C_2t^\theta
	\end{align}
	for large $r$ and small $t$. Then, for some $0<c_0<C_0<\infty$,
	\begin{align}\label{eq:bd-edge-2d-window}
		\pr\left( e^{c_0\sqrt{\log n}}\le T_n \le e^{C_0\sqrt{\log n}}\right)\to1.
	\end{align}
	The corresponding diameter satisfies, for some $0<c_3<C_3<\infty$,
	\begin{align}\label{eq:bd-edge-2d-diameter}
		\pr\left( e^{c_3(\log t)^2}\le\vD_t \le e^{C_3(\log t)^2}\right)\to1.
	\end{align}
\end{cor}
\begin{proof}
	Markov's inequality implies $\pr(V>v)\le\E(V^p)v^{-p}$ for $v\ge1$. Thus,~\eqref{eq:V-as} holds with a vertex-tail exponent of $p$. Since lattice edge lengths are positive integers, the lower bound on $L_{\mathrm c}$ extends to all relevant distances after reducing $c_1$. Apply Proposition~\ref{prop:bd-edge-critical-lower} with this exponent and Proposition~\ref{prop:bd-edge-2d-upper}. For the diameter upper bound, invert the spatially uniform almost-sure lower bound using the radius--diameter comparison. For the lower bound, apply Proposition~\ref{prop:bd-edge-2d-upper} in the direction $\mve_1$, taking the deterministic endpoint $\lceil\exp(c_3(\log t)^2)\rceil\mve_1$ with $C_0\sqrt{c_3}<1$.
\end{proof}

\bibliographystyle{alpha}
\bibliography{sflrfpp}
\end{document}